\documentclass[11pt,a4paper]{article}
\RequirePackage[hmargin=1.25in,vmargin=1in]{geometry} 
\RequirePackage{graphicx}
\RequirePackage{xcolor}
\RequirePackage{listings}
\RequirePackage{amsmath}
\RequirePackage{amsfonts}
\RequirePackage{amssymb}
\RequirePackage{amsthm}
\RequirePackage{bm}
\RequirePackage{diagbox}
\RequirePackage{multirow}
\RequirePackage{booktabs}
\usepackage{mathtools}
\RequirePackage{hyperref}
\newtheorem{dfn}{Definition}[section]
\newtheorem{pbm}{Problem}
\newtheorem{asn}{Assumption}
\newtheorem{thm}{Theorem}[section]
\newtheorem{prp}{Proposition}[section]
\newtheorem{cor}{Corollary}[section]
\newtheorem{lmm}{Lemma}[section]
\newtheorem{rmk}{Remark}[section]

\title{Well-Posedness and Propagation of Chaos for Fully Coupled Graphon-Aggregated FBSDEs with Common Noise and Applications\thanks{This work is financially supported by National Key R$\&$D Program of China (2022YFA1006104), National Natural Science Foundations of China (12471419, 12271304), and Shandong Provincial Natural Science Foundation (ZR2024ZD35).}}

\author{\normalsize
	Weijia Chen\thanks{\textit{School of Mathematics, Shandong University, Jinan 250100, P.R. China, E-mail: 202520301@mail.sdu.edu.cn}},
	\ Jingtao Shi\thanks{\textit{Corresponding author, School of Mathematics, Shandong University, Jinan 250100, P.R. China, E-mail: shijingtao@sdu.edu.cn}}}

\date{\today}

\begin{document}

	\maketitle

	\begin{abstract}
		This paper studies fully coupled graphon-aggregated forward-backward stochastic differential equations (FBSDEs) with common noise and initial-terminal coupling, in which interactions among a continuum of players enter the coefficients through a graphon operator. Based on the continuation method, we formulate the corresponding classical monotonicity conditions and nonlinear domination-monotonicity conditions, and establish the existence and uniqueness of solutions, together with $L^2$ estimates, within this framework. In the linear case, we further use the spectral decomposition of the graphon operator to derive sufficient criteria for the monotonicity conditions that can be verified directly in terms of the graphon eigenvalues and coefficient matrices. We then study the propagation of chaos from finite $N$-player forward-backward systems to their graphon limits and derive convergence rates for the aggregation terms. As applications of the equation theory, we consider linear-quadratic graphon mean field control (LQ-GMFC) and graphon mean field game (LQ-GMFG) problems with common noise. Using a duality method, we establish the existence and uniqueness of optimal controls and Nash equilibria and derive their explicit representations. We also construct decentralized approximately optimal controls and approximate Nash equilibria for finite network games.
		
		\textbf{Keywords:} Graphon-aggregated FBSDEs; nonlinear domination-monotonicity conditions; initial-terminal coupling; graphon mean field games.
	\end{abstract}

	\tableofcontents
	
	\section{Introduction}
	\label{Sec:01}
	
	Mean field games were introduced by Lasry and Lions\cite{lasryJeuxChampMoyen2006,lasryJeuxChampMoyen2006a,lasryMeanFieldGames2007} and Huang et al.~\cite{huangLargePopulationStochastic2006}, providing a powerful framework for studying large-population games with homogeneous interactions. To describe graph-based interactions among players, Caines and Huang combined graph limit theory \cite{lovaszLargeNetworksGraph2012} with mean field game theory and introduced \textit{graphon mean field games} (GMFGs) \cite{cainesGraphonMeanField2018,cainesGraphonMeanField2019,cainesGraphonMeanField2021} to study large populations with heterogeneous interactions. For studies of GMFGs, we refer to \cite{aurellStochasticGraphonGames2022,xuLinearquadraticGraphonMean2025a,chenRisksensitiveLinearquadraticGaussianGraphon2026,foguen-tchuendomInfiniteHorizonLQG2024,aminiStochasticGraphonGames2025,plankPolicyOptimizationContinuoustime2025}. GMFGs have found applications in mathematical finance \cite{tangpiOptimalInvestmentLarge2024}, epidemic modeling \cite{aurellFiniteStateGraphon2022}, rumor propagation \cite{liuModelingRumorPropagation2025}, and other fields. The social optimum associated with GMFGs was studied in \cite{xuSocialOptimaLinear2024}, where all players cooperate to optimize a common social cost functional. Such problems are also referred to as \textit{graphon mean field control} (GMFC) problems. A maximum principle for distribution-dependent GMFC problems was established in \cite{caoProbabilisticAnalysisGraphon2025a}.
	
	The study of the solvability of classical \textit{forward-backward stochastic differential equations} (FBSDEs) mainly relies on the contraction mapping method \cite{antonelliBackwardforwardStochasticDifferential1993}, the four-step scheme \cite{maSolvingForwardbackwardStochastic1994,delarueExistenceUniquenessSolutions2002,zhangWellposednessFBSDEs2006a}, and the continuation method \cite{huSolutionForwardbackwardStochastic1995,yongFindingAdaptedSolutions1997,pengFullyCoupledForwardBackward1999}. The continuation method was introduced by Hu and Peng \cite{huSolutionForwardbackwardStochastic1995}. Building on this method, \cite{yongFindingAdaptedSolutions1997,pengFullyCoupledForwardBackward1999} proposed a class of monotonicity conditions and established global solvability over arbitrary time intervals. These conditions are convenient to verify and can be applied to a broad range of generalized control problems. FBSDEs with initial-terminal coupling were studied in \cite{yongForwardbackwardStochasticDifferential2009}. Linear domination-monotonicity conditions were introduced in \cite{liForwardbackwardStochasticDifferential2018,yuForwardbackwardStochasticDifferential2022}, where the continuation method was employed to establish the existence and uniqueness of solutions to FBSDEs with initial-terminal coupling. Their results include the case of the classical monotonicity conditions. More recently, \cite{liuFBSDEsNonlinearDominationmonotonicity2026} introduced more general nonlinear domination-monotonicity conditions, extending the linear domination-monotonicity framework.
	
	In GMFG and GMFC problems, applying a duality method or the maximum principle typically leads to graphon-aggregated FBSDEs. In the presence of common noise, their general form can be written as
	\begin{equation}\label{Eq:07}
		\begin{cases}
			\mathrm{d}X_t^u=b_t^u(X_t^u,Y_t^u,Z_t^u,\tilde{Z}_t^u,GX_t^u,GY_t^u,GZ_t^u,G\tilde{Z}_t^u)\mathrm{d}t\\
			\qquad\qquad +\sigma_t^u(X_t^u,Y_t^u,Z_t^u,\tilde{Z}_t^u,GX_t^u,GY_t^u,GZ_t^u,G\tilde{Z}_t^u)\mathrm{d}W_t^u\\
			\qquad\qquad +\tilde{\sigma}_t^u(X_t^u,Y_t^u,Z_t^u,\tilde{Z}_t^u,GX_t^u,GY_t^u,GZ_t^u,G\tilde{Z}_t^u)\mathrm{d}\tilde{W}_t,\\
			\mathrm{d}Y_t^u=g_t^u(X_t^u,Y_t^u,Z_t^u,\tilde{Z}_t^u,GX_t^u,GY_t^u,GZ_t^u,G\tilde{Z}_t^u)\mathrm{d}t\\
			\qquad\qquad +Z_t^u\mathrm{d}W_t^u+\tilde{Z}_t^u\mathrm{d}\tilde{W}_t,\\
			X_0^u=r^u(Y_0^u,GY_0^u),\quad Y_T^u=l^u(X_T^u,GX_T^u),
		\end{cases}
	\end{equation}
	where $(I,\mathcal{I},\lambda)$ denotes the player space, $u\in I$ denotes a player, $W^u$ represents the idiosyncratic noise of player $u$, and $\tilde{W}$ denotes the common noise. The graphon aggregation is defined by
	\begin{equation*}
		GX_t^u:=\int_I G(u,v)X_t^v\lambda(\mathrm{d}v),
	\end{equation*}
	and $GY,GZ,G\tilde{Z}$ are defined analogously. The existence and uniqueness of solutions to such equations are generally difficult to establish. In \cite{bayraktarPropagationChaosForward2023}, graphon-aggregated FBSDEs involving distribution terms were studied, and the existence and uniqueness of solutions, as well as propagation of chaos, were established. However, the equations considered there do not include complex diffusion structures, initial-terminal coupling, or graphon aggregation of the backward variables. In the linear-quadratic setting, the approaches used in \cite{aurellStochasticGraphonGames2022,xuLinearquadraticGraphonMean2025a} typically first apply graphon aggregation once again to the forward-backward system and then use the spectral decomposition of the graphon operator to solve a family of linear FBSDEs. Under this approach, owing to the essential pairwise independence of the idiosyncratic Brownian motions, the integrated system generally contains neither the idiosyncratic noise terms nor the $GZ$ term. Consequently, this approach may fail when the equations involve more complex diffusion structures and terms involving $GZ$.
	
	This paper studies the existence and uniqueness of solutions to general graphon-aggregated FBSDEs. Following the underlying principle of the continuation method, we formulate the corresponding classical monotonicity conditions and nonlinear domination-monotonicity conditions, and establish the existence and uniqueness of solutions, together with $L^2$ estimates, within the domination-monotonicity framework. Furthermore, under monotonicity conditions, we study the propagation of chaos from finite $N$-player forward-backward systems to their graphon limits and derive estimates for the rates at which the aggregation terms of the finite systems converge to those of the limiting systems. As applications of the equation theory, we consider two classes of general control and game problems, namely, LQ-GMFC and LQ-GMFG problems with common noise. Our results cover many existing LQ-GMFC and LQ-GMFG models. To the best of our knowledge, LQ-GMFC problems with common noise have not yet been systematically studied.
	
	The main contributions of this paper are as follows:
	\begin{enumerate}
		\item We formulate the classical monotonicity conditions and nonlinear domination-monotonicity conditions corresponding to general graphon-aggregated FBSDEs of the form (\ref{Eq:07}). Under the nonlinear domination-monotonicity conditions, we establish the existence and uniqueness of solutions, together with $L^2$ estimates. These results recover, as special cases, the classical FBSDE well-posedness results of \cite{pengFullyCoupledForwardBackward1999} when the forward and backward state variables have the same dimension, and those of \cite{liuFBSDEsNonlinearDominationmonotonicity2026} in terms of the $L^2$ norm of stochastic processes.
		
		\item For linear equations, we use the spectral decomposition of the graphon operator to derive a sufficient criterion for unique solvability that can be verified directly in terms of the graphon eigenvalues and the coefficient matrices of the equations.
		
		\item Under monotonicity conditions, we establish propagation of chaos from finite $N$-player forward-backward systems to their graphon limits and derive estimates for the convergence rates of the corresponding aggregation terms.
		
		\item As applications of the equation theory, we consider general LQ-GMFC and LQ-GMFG problems with common noise, establish the existence and uniqueness of optimal controls and Nash equilibria, respectively, and derive their explicit representations. We also construct decentralized approximately optimal controls and approximate Nash equilibria for finite network games. The results encompass most existing results in this setting.
	\end{enumerate}
	
	The remainder of this paper is organized as follows. Section~\ref{Sec:02} presents the preliminaries required for the analysis. Section~\ref{Sec:03} introduces the classical monotonicity conditions and nonlinear domination-monotonicity conditions for graphon-aggregated FBSDEs, and establishes the existence and uniqueness of solutions, together with $L^2$ estimates, under the nonlinear domination-monotonicity conditions. For linear equations, it further uses the spectral decomposition of the graphon operator to derive sufficient criteria for unique solvability. Section~\ref{Sec:04} establishes propagation of chaos, connecting the finite systems with their graphon limits. Section~\ref{Sec:05} presents applications of the equation theory to GMFC and GMFG problems. Section~\ref{Sec:06} concludes the paper.
	
	\section{Preliminaries}
	\label{Sec:02}
	
	This section introduces the preliminaries required for the analysis.
	
	\subsection{Rich Fubini extensions}
	
	In the limiting problems of GMFGs, there is a continuum of players. The player index space is denoted by $I=[0,1]$, with $(I,\mathcal{B}(I),\lambda_I)$ denoting the unit measure space on $I$, where $\mathcal{B}(I)$ is the Borel $\sigma$-algebra and $\lambda_I$ is the Lebesgue measure. Let $(\varOmega,\mathcal{F},P)$ be a probability space. A natural question in this construction is whether one can construct, on a probability space, a family of essentially pairwise independent Brownian motions that is measurable with respect to the product $\sigma$-algebra $\mathcal{F}\otimes\mathcal{B}(I)$, and whether an appropriate law of large numbers holds for a family of essentially pairwise independent random variables. In \cite{aurellStochasticGraphonGames2022}, the framework of rich Fubini extensions was introduced to analyze GMFGs. It was pointed out that, when the player space is the usual unit measure space $(I,\mathcal{B}(I),\lambda_I)$, no probability space supports a jointly measurable family of essentially pairwise independent Brownian motions. However, there exist an extension space $(I,\mathcal{I},\lambda)$ and a probability space $(\varOmega,\mathcal{F},P)$ admitting a rich Fubini extension $(\varOmega\times I,\mathcal{F}\boxtimes\mathcal{I},P\boxtimes\lambda)$. On this rich Fubini extension, there exists a jointly measurable family of essentially pairwise independent Brownian motions $\{W^u\}_{u\in I}$. Moreover, the corresponding exact law of large numbers and conditional exact law of large numbers hold for families satisfying the respective independence conditions. The precise statement of the result needed below is given as follows. Detailed proofs can be found in \cite{sunExactLawLarge2006,qiaoConditionalExactLaw2016,aurellStochasticGraphonGames2022,sunIndividualRiskLebesgue2009,podczeckExistenceRichFubini2010,carmonaProbabilisticTheoryMean2018}.
	
	\begin{prp}\label{Prp:2.2}
		There exist an extension $(I,\mathcal{I},\lambda)$ of $(I,\mathcal{B}(I),\lambda_I)$, a probability space $(\varOmega,\mathcal{F},P)$, and an extension $(\varOmega\times I,\mathcal{F}\boxtimes\mathcal{I},P\boxtimes\lambda)$ of the usual product space $(\varOmega\times I,\mathcal{F}\otimes\mathcal{I},P\otimes\lambda)$ such that the following properties hold:
		
		(1) $(\varOmega\times I,\mathcal{F}\boxtimes\mathcal{I},P\boxtimes\lambda)$ satisfies the classical Fubini theorem.
		
		(2) A random variable $X$ on $(\varOmega\times I,\mathcal{F}\boxtimes\mathcal{I},P\boxtimes\lambda)$ is said to be essentially pairwise independent if, for $\lambda\text{-}a.e.\;u\in I$ and $\lambda\text{-}a.e.\;v\in I$, $X^u$ and $X^v$ are independent as random variables on $(\varOmega,\mathcal{F},P)$. Essential pairwise conditional independence for random variables, as well as essential pairwise independence and essential pairwise conditional independence for stochastic processes, can be defined analogously. Under this definition, let $E$ be a Polish space, let $\mathcal{P}(E)$ denote the set of all probability measures on $E$, and let $\varphi:I\to\mathcal{P}(E)$ be measurable. Then there exists a random variable $X$ on $(\varOmega\times I,\mathcal{F}\boxtimes\mathcal{I},P\boxtimes\lambda)$ such that $X$ is essentially pairwise independent and, for every $u\in I$, the probability distribution of $X^u$ is $\varphi^u$.
		
		(3) There exists a stochastic process $W$ on $(\varOmega\times I,\mathcal{F}\boxtimes\mathcal{I},P\boxtimes\lambda)$ such that $W$ is essentially pairwise independent and, for every $u\in I$, $W^u$ is a $1$-dimensional standard Brownian motion.
		
		(4) For any countably generated sub-$\sigma$-algebra $\mathcal{C}\subset\mathcal{F}$ and any integrable random variable $X$ on $(\varOmega\times I,\mathcal{F}\boxtimes\mathcal{I},P\boxtimes\lambda)$ that is essentially pairwise conditionally independent given $\mathcal{C}$, the following conditional exact law of large numbers \textnormal{(CELLN)} holds:
		\begin{equation*}
			\int_I X^u\lambda(\mathrm{d}u)=\int_I \mathbb{E}[X^u|\mathcal{C}]\lambda(\mathrm{d}u),\quad P\text{-}a.s..
		\end{equation*}
		In particular, for an integrable random variable $X$ that is essentially pairwise independent, the following exact law of large numbers \textnormal{(ELLN)} holds:
		\begin{equation*}
			\int_I X^u\lambda(\mathrm{d}u)=\int_I \mathbb{E}[X^u]\lambda(\mathrm{d}u),\quad P\text{-}a.s..
		\end{equation*}
	\end{prp}
	
	\begin{rmk}
		Properties (1)--(4) hold for a general rich Fubini extension. Unless otherwise specified, the measure spaces $(I,\mathcal{I},\lambda)$, $(\varOmega,\mathcal{F},P)$, and $(\varOmega\times I,\mathcal{F}\boxtimes\mathcal{I},P\boxtimes\lambda)$ mentioned below are those introduced in Proposition~\ref{Prp:2.2}. We use $\mathbb{E}$ to denote expectation on the probability space $(\varOmega,\mathcal{F},P)$ and $\mathbb{E}^\boxtimes$ to denote expectation on $(\varOmega\times I,\mathcal{F}\boxtimes\mathcal{I},P\boxtimes\lambda)$.
	\end{rmk}
	
	\subsection{Graphon theory}
	
	For graphon theory, we refer to the monograph \cite{lovaszLargeNetworksGraph2012}. Throughout this subsection, $(I,\mathcal{I},\lambda)$ denotes the extension space in Proposition~\ref{Prp:2.2}. A graphon is a bounded, symmetric, measurable real-valued function on $I\times I$. In this paper, graphons are assumed to take values in $[0,1]$, and the collection of all such graphons is denoted by $\mathcal{W}_0$. Let $L_{\mathcal{I}}^1(\mathbb{R}^n)$ denote the set of all measurable $\mathbb{R}^n$-valued functions $X$ on $I$ satisfying $\int_I |X^u|\lambda(\mathrm{d}u)<\infty$, let $L_{\mathcal{I}}^2(\mathbb{R}^n)$ denote the set of all measurable $\mathbb{R}^n$-valued functions $X$ on $I$ satisfying $\int_I |X^u|^2\lambda(\mathrm{d}u)<\infty$, and let $L_\mathcal{I}^\infty(\mathbb{R}^n)$ denote the set of all bounded $\mathbb{R}^n$-valued functions on $I$.
	
	\begin{dfn}
		For any $G\in\mathcal{W}_0$, define the bounded linear operator induced by $G$ from $L^1_{\mathcal{I}}(\mathbb{R}^n)$ to $L_\mathcal{I}^\infty(\mathbb{R}^n)$ by
		\begin{equation*}
			GX^u=\int_I G(u,v)X^v\lambda(\mathrm{d}v),\quad u\in I,\quad X\in L^1_{\mathcal{I}}(\mathbb{R}^n).
		\end{equation*}
	\end{dfn}
	
	\begin{rmk}
		A graphon can be interpreted as a weighted operator that describes the mutual influence among a continuum of players.
	\end{rmk}
	
	The bounded linear operator induced by a graphon, hereafter referred to as the graphon operator, has the following properties.
	
	\begin{prp}\label{Prp:2.1}
		For any $G\in\mathcal{W}_0$, the graphon operator $G$ defined above has the following properties:
		
		(1) For any $X\in L_{\mathcal{I}}^1(\mathbb{R}^n)$, we have $GX\in L_{\mathcal{I}}^\infty(\mathbb{R}^n)$ and
		\begin{equation*}
			\sup_{u\in I}|GX^u|\le \sup_{u,v\in I}G(u,v)\int_I |X^u|\lambda(\mathrm{d}u)\le \int_I |X^u|\lambda(\mathrm{d}u).
		\end{equation*}
		
		(2) If the domain of the graphon operator $G$ is restricted to $L_{\mathcal{I}}^2(\mathbb{R}^n)$, then $G:L_{\mathcal{I}}^2(\mathbb{R}^n)\to L_{\mathcal{I}}^2(\mathbb{R}^n)$ is a compact self-adjoint operator. There exists a sequence of eigenfunctions $\{e_i\}_{i=1}^{\infty}\subset L_{\mathcal{I}}^2(\mathbb{R})$ of $G$. Denoting the corresponding eigenvalues by $\{\lambda_i\}_{i=1}^\infty$, we have the spectral decomposition
		\begin{equation*}
			GX=\sum_{i=1}^\infty \lambda_iX^{(i)}e_i,\quad X\in L^2_{\mathcal{I}}(\mathbb{R}^n),
		\end{equation*}
		where
		\begin{equation*}
			X=\begin{pmatrix}
				X^1 \\ \cdots \\ X^n
			\end{pmatrix},\quad X^{(i)}=\begin{pmatrix}
				\langle X^1,e_i\rangle_I\\
				\cdots\\
				\langle X^n,e_i\rangle_I
			\end{pmatrix},\quad \langle \xi,e_i \rangle_I:=\int_I \xi^{u\top}e_i^u\lambda(\mathrm{d}u).
		\end{equation*}
	\end{prp}
	
	\begin{proof}
		The estimate follows directly from the definition of the graphon operator. For the spectral decomposition theorem for graphon operators, we refer to \cite{lovaszLargeNetworksGraph2012,aurellStochasticGraphonGames2022}; for the spectral decomposition properties of compact self-adjoint operators, see \cite{conwayCourseFunctionalAnalysis1990}.
	\end{proof}
	
	\subsection{Notation}
	
	Let $A^\top$ denote the transpose of a matrix $A$, let $\mathcal{S}^n$ denote the set of all $n$-dimensional symmetric matrices, let $\mathcal{S}_+^n$ denote the set of all $n$-dimensional positive semidefinite matrices, and let $\hat{\mathcal{S}}_+^n$ denote the set of all $n$-dimensional positive definite matrices. For $Q\in\mathcal{S}^n$ and $x\in\mathbb{R}^n$, define $\|x\|_Q^2:=x^\top Qx$. When $Q\in\hat{\mathcal{S}}^n_+$, $\|x\|_Q$ is a norm on $\mathbb{R}^n$.
	
	Let $(\varOmega,\mathcal{F},P),(I,\mathcal{I},\lambda),(\varOmega\times I,\mathcal{F}\boxtimes\mathcal{I},P\boxtimes\lambda)$ be the spaces introduced in Proposition~\ref{Prp:2.2}. Let $T>0$, let $W=(W_t^u)_{t\in[0,T],u\in I}$ be a family of essentially pairwise independent Brownian motions, and let $\tilde{W}$ be a Brownian motion independent of $\{W^u\}_{u\in I}$. Let $\mathcal{N}$ denote the collection of all $P$-null sets, and define $\mathcal{F}_t^u=\sigma(W_s^u,\tilde{W}_s,0\le s\le t)\lor\mathcal{N}$ and $\tilde{\mathcal{F}}_t=\sigma(\tilde{W}_s,0\le s\le t)\lor\mathcal{N}$.
	
	For a $\sigma$-algebra $\mathcal{G}\subset\mathcal{F}$, let $L_{\mathcal{G}}^2(\mathbb{R}^n)$ denote the set of all square-integrable $\mathcal{G}$-measurable random variables, and let $L_{\boxtimes_T^0}^2(\mathbb{R}^n)$ denote the set of all $\mathcal{F}\boxtimes\mathcal{I}$-measurable random variables $X$ such that, for every $u\in I$, $X^u\in L_{\mathcal{F}_T^u}^2(\mathbb{R}^n)$. Let $L_{\tilde{\mathcal{F}}}^0(0,T;\mathbb{R}^n)$ denote the set of all $\mathbb{R}^n$-valued progressively measurable processes on $[0,T]$ with respect to $\{\tilde{\mathcal{F}}_t\}_{0\le t\le T}$. Let $L_{\boxtimes^0}^0(0,T;\mathbb{R}^n)$ denote the set of all $\mathbb{R}^n$-valued $\mathcal{F}\boxtimes\mathcal{I}$-measurable processes $X$ on $[0,T]$ such that, for every $u\in I$, $X^u$ is progressively measurable with respect to $\{\mathcal{F}_t^u\}_{0\le t\le T}$. Let $L_{\tilde{\mathcal{F}}}^\infty(0,T;\mathbb{R}^n)$ denote the set of all bounded processes in $L_{\tilde{\mathcal{F}}}^0(0,T;\mathbb{R}^n)$. Define the following spaces:
	\begin{gather*}
		\mathbb{H}_{\boxtimes^0}^2(\mathbb{R}^n):=\biggl\{ X\in L_{\boxtimes^0}^0(0,T;\mathbb{R}^n):\|X\|_{\mathbb{H}_{\boxtimes^0}^2}^2:=\mathbb{E}^\boxtimes\biggl[ \int_0^T |X_t|^2\mathrm{d}t \biggr]<\infty \biggr\},\\
		\mathbb{S}_{\boxtimes^0}^2(\mathbb{R}^n):=\biggl\{ X\in L_{\boxtimes^0}^0(0,T;\mathbb{R}^n):\|X\|_{\mathbb{S}_{\boxtimes^0}^2}^2:=\mathbb{E}^\boxtimes\biggl[ \sup_{0\le t\le T}|X_t|^2 \biggr]<\infty \biggr\},\\
		\mathbb{H}_{\boxtimes^0}^{\infty,2}(\mathbb{R}^n):=\biggl\{ X\in \mathbb{H}_{\boxtimes^0}^{2}(\mathbb{R}^n):\|X\|_{\mathbb{H}_{\boxtimes^0}^{\infty,2}}^2:=\mathrm{ess}\sup_{u\in I}\mathbb{E}\biggl[ \int_0^T |X_t^u|^2\mathrm{d}t \biggr]<\infty \biggr\},\\
		\bar{\mathbb{H}}_{\boxtimes^0}^{\infty,2}(\mathbb{R}^n):=\biggl\{ X\in\mathbb{H}_{\boxtimes^0}^{\infty,2}(\mathbb{R}^n): X^u\in L_{\tilde{\mathcal{F}}}^0(0,T;\mathbb{R}^n),\quad \lambda\text{-}a.e.\;u\in I \biggr\},\\
		\mathbb{H}_{\boxtimes^0}^{\infty}(\mathbb{R}^n):=\big\{ X\in\mathbb{H}_{\boxtimes^0}^2(\mathbb{R}^n):\exists M>0,\; |X^u|\le M,\quad \mathrm{d}t\times P\text{-}a.s.,\;u\in I \big\},\\
		L_{\boxtimes_T^0}^{\infty,2}:=\biggl\{ X\in L_{\boxtimes_T^0}^2(\mathbb{R}^n):\|X\|_{L_{\boxtimes_T^0}^{\infty,2}}^2:=\mathrm{ess}\sup_{u\in I}\mathbb{E}[|X^u|^2]<\infty \biggr\}.
	\end{gather*}
	
	\section{Fully coupled graphon-aggregated FBSDEs with common noise}
	\label{Sec:03}
	
	\subsection{Main results}
	
	We consider the general nonlinear graphon-aggregated FBSDE (\ref{Eq:07}) with random coefficients and study the existence and uniqueness of solutions to the following equation with arbitrary inhomogeneous terms $(\hat{r},\hat{b},\hat{\sigma},\hat{\tilde{\sigma}},\hat{g},\hat{l})$:
	\begin{equation}\label{Eq:03}
		\begin{cases}
			\mathrm{d}X_t^u=\big\{b_t^u(X_t^u,Y_t^u,Z_t^u,\tilde{Z}_t^u,GX_t^u,GY_t^u,GZ_t^u,G\tilde{Z}_t^u)+\hat{b}_t^u\big\}\mathrm{d}t\\
			\qquad\qquad +\big\{\sigma_t^u(X_t^u,Y_t^u,Z_t^u,\tilde{Z}_t^u,GX_t^u,GY_t^u,GZ_t^u,G\tilde{Z}_t^u)+\hat{\sigma}_t^{u}\big\}\mathrm{d}W_t^u\\
			\qquad\qquad +\big\{\tilde{\sigma}_t^u(X_t^u,Y_t^u,Z_t^u,\tilde{Z}_t^u,GX_t^u,GY_t^u,GZ_t^u,G\tilde{Z}_t^u)+\hat{\tilde{\sigma}}_t^u\big\}\mathrm{d}\tilde{W}_t,\\
			\mathrm{d}Y_t^u=\big\{g_t^u(X_t^u,Y_t^u,Z_t^u,\tilde{Z}_t^u,GX_t^u,GY_t^u,GZ_t^u,G\tilde{Z}_t^u)+\hat{g}_t^u\big\}\mathrm{d}t\\
			\qquad\qquad +Z_t^u\mathrm{d}W_t^u+\tilde{Z}_t^u\mathrm{d}\tilde{W}_t,\\
			X_0^u=r^u(Y_0^u,GY_0^u)+\hat{r}^u,\quad Y_T^u=l^u(X_T^u,GX_T^u)+\hat{l}^u.
		\end{cases}
	\end{equation}

	For notational convenience, let $\varTheta:=(X,Y,Z,\tilde{Z})$ and $G\varTheta=(GX,GY,GZ,G\tilde{Z})$. Define the solution space for equation (\ref{Eq:03}) and its norm by
	\begin{gather*}
		\mathcal{M}^2=\mathbb{S}_{\boxtimes^0}^2(\mathbb{R}^n)\times\mathbb{S}_{\boxtimes^0}^{2}(\mathbb{R}^n)\times\mathbb{H}_{\boxtimes^0}^{2}(\mathbb{R}^n)\times\mathbb{H}_{\boxtimes^0}^2(\mathbb{R}^n),\\
		\|\varTheta\|_2^2:=\|(X,Y)\|_{\mathbb{S}_{\boxtimes^0}^2}^2+\|(Z,\tilde{Z})\|_{\mathbb{H}_{\boxtimes^0}^2}^2,\quad \varTheta\in\mathcal{M}^2,
	\end{gather*}
	the norms of the forward and backward variables frequently used in the estimates by
	\begin{equation*}
		\|X\|_F^2:=\|X\|_{\mathbb{H}_{\boxtimes^0}^2}^2+\|X_T\|_{L_{\boxtimes_T^0}^2}^2,\quad \|(Y,Z,\tilde{Z})\|_B^2:=\|Y_0\|_{L_{\mathcal{I}}^2}^2+\|(Y,Z,\tilde{Z})\|_{\mathbb{H}_{\boxtimes^0}}^2,
	\end{equation*}
	and the space for the inhomogeneous terms and its norm by
	\begin{gather*}
		\mathcal{T}^2:=L_{\mathcal{I}}^2(\mathbb{R}^n)\times\mathbb{H}_{\boxtimes^0}^2(\mathbb{R}^{n})\times\mathbb{H}_{\boxtimes^0}^2(\mathbb{R}^{n})\times\mathbb{H}_{\boxtimes^0}^2(\mathbb{R}^{n})\times\mathbb{H}_{\boxtimes^0}^2(\mathbb{R}^{n})\times L_{\boxtimes_T^0}^2(\mathbb{R}^n),\\
		\|(\hat{r},\hat{b},\hat{\sigma},\hat{\tilde{\sigma}},\hat{g},\hat{l})\|_{2}^2:=\|\hat{r}\|_{L^2_{\mathcal{I}}}^2+\|(\hat{b},\hat{\sigma},\hat{\tilde{\sigma}},\hat{g})\|_{\mathbb{H}_{\boxtimes^0}^2}^2+\|\hat{l}\|_{L_{\boxtimes_T^0}^2}^2,\quad (\hat{r},\hat{b},\hat{\sigma},\hat{\tilde{\sigma}},\hat{g},\hat{l})\in\mathcal{T}^2.
	\end{gather*}
	
	\begin{prp}
		For any $X\in\mathbb{H}_{\boxtimes^0}^2(\mathbb{R}^n)$, we have $GX\in\bar{\mathbb{H}}_{\boxtimes^0}^{\infty,2}(\mathbb{R}^n)$ and $\|GX\|_{\mathbb{H}_{\boxtimes^0}^{\infty,2}}^2\le \|X\|_{\mathbb{H}_{\boxtimes^0}^2}^2$.
	\end{prp}
	
	\begin{proof}
		The proof is similar to that in \cite{chenGeneralLeaderfollowerLinearquadratic2026}. By the CELLN, for any $u\in I$, we have
		\begin{equation*}
			GX_t^u=\int_I G(u,v)\mathbb{E}[X^v|\tilde{\mathcal{F}}_t]\lambda(\mathrm{d}v)\in\tilde{\mathcal{F}}_t,
		\end{equation*}
		so $GX_t^u\in\bar{\mathbb{H}}_{\boxtimes^0}^{\infty,2}(\mathbb{R}^n)$. Since $G$ takes values in $[0,1]$, Proposition~\ref{Prp:2.1} yields $\|GX\|_{\mathbb{H}_{\boxtimes^0}^{\infty,2}}^2\le \|X\|_{\mathbb{H}_{\boxtimes^0}^2}^2$.
	\end{proof}
	
	We impose the following assumptions.
	
	\begin{asn}\label{Ass:01}
		Let $G\in\mathcal{W}_0$. The map $r:I\times\mathbb{R}^{2n}\to\mathbb{R}^n$ is measurable and satisfies $r(\mathbf{0})\in L_{\mathcal{I}}^2(\mathbb{R}^n)$. The maps $b,\sigma,\tilde{\sigma},g:[0,T]\times I\times\varOmega\times\mathbb{R}^{8n}\to\mathbb{R}^n$ are measurable, and for any $u\in I$ and $\theta\in\mathbb{R}^{8n}$, the stochastic processes $(b^u,\sigma^u,\tilde{\sigma}^u,g^u)(\theta)$ are progressively measurable with respect to the filtration $\{\mathcal{F}_t^u\}_{0\le t\le T}$. The map $l:I\times\varOmega\times\mathbb{R}^{2n}\to\mathbb{R}^n$ is measurable, and for any $u\in I$ and $\theta\in\mathbb{R}^{2n}$, the random variable $l^u(\theta)$ is $\mathcal{F}_T^u$-measurable.
	\end{asn}
	
	\begin{asn}\label{Ass:02}
		For any $u\in I$ and $\theta\in\mathbb{R}^{2n}$, $r^u(\theta)$ is uniformly Lipschitz continuous in $\theta$. For any $t\in [0,T]$, $u\in I$, and $\theta\in\mathbb{R}^{8n}$, $(b_t^u,\sigma_t^u,\tilde{\sigma}_t^u,g_t^u)(\theta)$ is uniformly Lipschitz continuous in $\theta$, with a Lipschitz constant uniform in $(t,\omega)$. For any $u\in I$ and $\theta\in\mathbb{R}^{2n}$, $l^u(\theta)$ is uniformly Lipschitz continuous in $\theta$, with a Lipschitz constant uniform in $\omega$. Denote the common Lipschitz constant by $L$. The family of random variables $(b_t^u,\sigma_t^u,\tilde{\sigma}_t^u,g_t^u)(\mathbf{0}),l^u(\mathbf{0})$ is square-integrable and uniformly bounded in $(t,u)$.
	\end{asn}
	
	Set
	\begin{equation*}
		\varGamma_t^u(\theta,G\theta):=\begin{pmatrix}
			g_t^u(\theta,G\theta)\\
			b_t^u(\theta,G\theta)\\
			\sigma_t^u(\theta,G\theta)\\
			\tilde{\sigma}_t^u(\theta,G\theta)
		\end{pmatrix},\quad \theta,G\theta\in\mathbb{R}^{4n}.
	\end{equation*}
	
	\begin{asn}\label{Ass:06}
		There exist constants $M_1>0$ and $M_2>0$, matrices $H\in L_{\mathcal{I}}^{\infty}(\mathbb{R}^{n\times m})$ and $B,D,\tilde{D}\in L_{\boxtimes^0}^\infty(0,T;\mathbb{R}^{n\times k})$, and measurable maps $h^0:I\times\mathbb{R}^m\to\mathbb{R}^m$ and $h:[0,T]\times\varOmega\times\mathbb{R}^k\to\mathbb{R}^k$ such that the following conditions hold.
		
		(1) Auxiliary functions: $h(0)\in \mathbb{H}_{\boxtimes^0}^2(\mathbb{R}^k)$, and for any $v_1,v_2\in L_{\mathcal{I}}^2(\mathbb{R}^m)$ and $u_1,u_2\in L_{\mathcal{I}}^2(\mathbb{R}^k)$,
		\begin{gather*}
			\int_I |h^{0,u}(v_1^u)-h^{0,u}(v_2^u)|\lambda(\mathrm{d}u)\le M_1\int_I |v_1^u-v_2^u|\lambda(\mathrm{d}u),\\
			\int_I (v_1^u-v_2^u)^\top\big(h^{0,u}(v_1^u)-h^{0,u}(v_2^u)\big)\lambda(\mathrm{d}u)\le -M_2\int_I |h^{0,u}(v_1^u)-h^{0,u}(v_2^u)|^2\lambda(\mathrm{d}u),\\
			\int_I |h_t^u(u_1^u)-h_t^u(u_2^u)|\lambda(\mathrm{d}u)\le M_1\int_I |u_1^u-u_2^u|\lambda(\mathrm{d}u),\quad \mathrm{d}t\times P\text{-}a.e.,\\
			\int_I (u_1^u-u_2^u)^\top\big( h_t^u(u_1^u)-h_t^u(u_2^u) \big)\lambda(\mathrm{d}u)\le -M_2\int_I |h_t^u(u_1^u)-h_t^u(u_2^u)|^2\lambda(\mathrm{d}u),\quad \mathrm{d}t\times P\text{-}a.e..
		\end{gather*}
		
		(2) Domination condition: for any $x\in L_{\mathcal{I}}^2(\mathbb{R}^n)$, $\theta_1=(x,y_1,z_1,\tilde{z}_1),\theta_2=(x,y_2,z_2,\tilde{z}_2)\in L_{\mathcal{I}}^2(\mathbb{R}^{4n})$, and $\varphi\in\{b,\sigma,\tilde{\sigma}\}$,
			\begin{equation*}\begin{aligned}
				&\int_I |r^u(y_1^u,Gy_1^u)-r^u(y_2^u,Gy_2^u)|\lambda(\mathrm{d}u)\\
				&\qquad \le M_1\int_I |h^{0,u}(H^{u\top} y_1^u)-h^{0,u}(H^{u\top}y_2^u)|\lambda(\mathrm{d}u),\quad P\text{-}a.s.,\\
				&\int_I |\varphi_t^u(\theta_1^u,G\theta_1^u)-\varphi_t^u(\theta_2^u,G\theta_2^u)|\lambda(\mathrm{d}u)\\
				&\qquad \le M_1\int_I |h_t^u(B_t^{u\top}y_1^u+D_t^{u\top}z_1^u+\tilde{D}_t^{u\top}\tilde{z}_1^u)\\
                &\qquad\qquad -h_t^u(B_t^{u\top}y_2^u+D_t^{u\top}z_2^u+\tilde{D}_t^{u\top}\tilde{z}_2^u)|,\quad \mathrm{d}t\times P\text{-}a.e..
		    \end{aligned}\end{equation*}
		
		(3) Monotonicity condition: for any $\theta_1=(x_1,y_1,z_1,\tilde{z}_1),\theta_2=(x_2,y_2,z_2,\tilde{z}_2)\in L_{\mathcal{I}}^2(\mathbb{R}^{4n})$,
		\begin{equation*}\begin{aligned}
			&\int_I (y_1^u-y_2^u)^\top\big( r^u(y_1^u,Gy_1^u)-r^u(y_2^u,Gy_2^u) \big)\lambda(\mathrm{d}u)\\
			&\qquad \le -M_2\int_I |h^{0,u}(H^{u\top}y_1^u)-h^{0,u}(H^{u\top}y_2^u)|^2\lambda(\mathrm{d}u),\\
			&\int_I(x_1^u-x_2^u)^\top\big( l^u(x_1^u,Gx_1^u)-l^u(x_2^u,Gx_2^u) \big)\lambda(\mathrm{d}u)\ge 0,\quad P\text{-}a.s.,\\
			&\int_I (\theta_1^u-\theta_2^u)^\top\big( \varGamma_t^u(\theta_1^u,G\theta_1^u)-\varGamma_t^u(\theta_2^u,G\theta_2^u) \big)\lambda(\mathrm{d}u)\\
			&\qquad \le -M_2\int_I |h_t^u(B_t^{u\top}y_1^u+D_t^{u\top}z_1^u+\tilde{D}_t^{u\top}\tilde{z}_1^u)\\
            &\qquad\qquad -h_t^u(B_t^{u\top}y_2^u+D_t^{u\top}z_2^u+\tilde{D}_t^{u\top}\tilde{z}_2^u)|^2\lambda(\mathrm{d}u),\quad \mathrm{d}t\times P\text{-}a.e..
		\end{aligned}\end{equation*}
	\end{asn}
	
	\begin{asn}\label{Ass:10}
		There exist constants $M_1>0$ and $M_2>0$, matrices $H\in L_{\boxtimes_T^0}^{\infty}(\mathbb{R}^{n\times m})$ and $B\in L_{\boxtimes^0}^\infty(0,T;\mathbb{R}^{n\times k})$, and measurable maps $h^T:I\times\varOmega\times\mathbb{R}^m\to\mathbb{R}^m$ and $h:[0,T]\times\varOmega\times\mathbb{R}^k\to\mathbb{R}^k$ such that the following conditions hold.
		
		(1) Auxiliary functions: $h^T(0)\in L_{\boxtimes_T^0}^2(\mathbb{R}^m)$ and $h(0)\in \mathbb{H}_{\boxtimes^0}^2(\mathbb{R}^k)$, and for any $v_1,v_2\in L_{\mathcal{I}}^2(\mathbb{R}^m)$ and $u_1,u_2\in L_{\mathcal{I}}^2(\mathbb{R}^k)$,
		\begin{gather*}
			\int_I |h^{T,u}(v_1^u)-h^{T,u}(v_2^u)|\lambda(\mathrm{d}u)\le M_1\int_I |v_1^u-v_2^u|\lambda(\mathrm{d}u),\quad P\text{-}a.s.,\\
			\int_I (v_1^u-v_2^u)^\top\big(h^{T,u}(v_1^u)-h^{T,u}(v_2^u)\big)\lambda(\mathrm{d}u)\ge M_2\int_I |h^{T,u}(v_1^u)-h^{T,u}(v_2^u)|^2\lambda(\mathrm{d}u),\quad P\text{-}a.s.,\\
			\int_I |h_t^u(u_1^u)-h_t^u(u_2^u)|\lambda(\mathrm{d}u)\le M_1\int_I |u_1^u-u_2^u|\lambda(\mathrm{d}u),\quad \mathrm{d}t\times P\text{-}a.e.,\\
			\int_I (u_1^u-u_2^u)^\top\big( h_t^u(u_1^u)-h_t^u(u_2^u) \big)\lambda(\mathrm{d}u)\le -M_2\int_I |h_t^u(u_1^u)-h_t^u(u_2^u)|^2\lambda(\mathrm{d}u),\quad \mathrm{d}t\times P\text{-}a.e..
		\end{gather*}
		
		(2) Domination condition: for any $x\in L_{\mathcal{I}}^2(\mathbb{R}^n)$ and $\theta_1=(x_1,y,z,\tilde{z}),\theta_2=(x_2,y,z,\tilde{z})\in L_{\mathcal{I}}^2(\mathbb{R}^{4n})$,
		\begin{gather*}
			\begin{multlined}[b][0.75\displaywidth]
				\int_I |l^u(x_1^u,Gx_1^u)-l^u(x_2^u,Gx_2^u)|\lambda(\mathrm{d}u)\\
				\le M_1\int_I |h^{T,u}(H^{u\top}x_1^u)-h^{T,u}(H^{u\top}x_2^u)|\lambda(\mathrm{d}u),\quad P\text{-}a.s.,
			\end{multlined}\\
			\begin{multlined}[b][0.75\displaywidth]
				\int_I |g_t^u(\theta_1^u,G\theta_1^u)-g_t^u(\theta_2^u,G\theta_2^u)|\lambda(\mathrm{d}u)\\
				\le M_1\int_I |h_t^u(B_t^{u\top}x_1^u)-h_t^u(B_t^{u\top}x_2^u)|,\quad \mathrm{d}t\times P\text{-}a.e..
			\end{multlined}
		\end{gather*}
		
		(3) Monotonicity condition: for any $\theta_1=(x_1,y_1,z_1,\tilde{z}_1),\theta_2=(x_2,y_2,z_2,\tilde{z}_2)\in L_{\mathcal{I}}^2(\mathbb{R}^{4n})$,
		\begin{gather*}
			\int_I (y_1^u-y_2^u)^\top\big( r^u(y_1^u,Gy_1^u)-r^u(y_2^u,Gy_2^u) \big)\lambda(\mathrm{d}u)\le 0,\\
			\begin{multlined}[b][0.75\displaywidth]
				\int_I(x_1^u-x_2^u)^\top\big( l^u(x_1^u,Gx_1^u)-l^u(x_2^u,Gx_2^u) \big)\lambda(\mathrm{d}u)\\
				\ge M_2\int_I |h^{T,u}(H^{u\top}x_1^u)-h^{T,u}(H^{u\top}x_2^u)|^2\lambda(\mathrm{d}u),
			\end{multlined}\\
			\begin{multlined}[b][0.75\displaywidth]
				\int_I (\theta_1^u-\theta_2^u)^\top\big( \varGamma_t^u(\theta_1^u,G\theta_1^u)-\varGamma_t^u(\theta_2^u,G\theta_2^u) \big)\lambda(\mathrm{d}u)\\
				\le -M_2\int_I |h_t^u(B_t^{u\top}x_1^u)-h_t^u(B_t^{u\top}x_2^u)|^2\lambda(\mathrm{d}u),\quad \mathrm{d}t\times P\text{-}a.e..
			\end{multlined}
		\end{gather*}
	\end{asn}
	
	\begin{rmk}
		Assumptions~\ref{Ass:06} and \ref{Ass:10} are called nonlinear domination-monotonicity conditions. If two sets of coefficients for equation (\ref{Eq:03}) both satisfy Assumption~\ref{Ass:06} or both satisfy Assumption~\ref{Ass:10}, and have the same $M_1,M_2,H,B,D$ and auxiliary functions, then they are said to have the same monotonicity constants.
	\end{rmk}
	
	We first state the main result of this paper; its proof will be given in the subsequent subsections.
	
	\begin{thm}[Main result]\label{Thm:02}
		Suppose that Assumptions~\ref{Ass:01} and \ref{Ass:02} hold, and that either Assumption~\ref{Ass:06} or Assumption~\ref{Ass:10} holds. For any $(\hat{r},\hat{b},\hat{\sigma},\hat{\tilde{\sigma}},\hat{g},\hat{l})\in\mathcal{T}^2$, equation (\ref{Eq:03}) admits a unique solution $\varTheta\in\mathcal{M}^2$, which satisfies the following $L^2$ estimate:
		\begin{equation}\label{Eq:08}
			\|\varTheta\|_2^2\le K_{n,T,L,M_1,M_2}\big( \|(r(\mathbf{0}),b(\mathbf{0}),\sigma(\mathbf{0}),\tilde{\sigma}(\mathbf{0}),g(\mathbf{0}),l(\mathbf{0}))\|_{2}^2+\|(\hat{r},\hat{b},\hat{\sigma},\hat{\tilde{\sigma}},\hat{g},\hat{l})\|_2^2 \big).
		\end{equation}
		Here, $K_{n,T,L,M_1,M_2}$ denotes a constant depending only on $n,T,L,M_1,M_2$.
	\end{thm}
	
	\begin{rmk}
		Unless otherwise specified, subscripts on constants in estimates indicate the quantities on which they depend.
	\end{rmk}
	
	\subsection{Estimates for the forward and backward equations}
	
	We first establish the existence and uniqueness of solutions to the forward and backward equations, together with $L^2$ estimates.
	
	\begin{lmm}\label{Lem:01}
		Let $d$ be a nonnegative real-valued function of two variables. If the map $f$ satisfies, for any $t\in[0,T]$ and any functions $X^1,X^2$ on $[0,T]$,
		\begin{equation*}
			\sup_{r\in[0,t]}d\big( f(X_r^1),f(X_r^2) \big)\le K_0\int_0^t d(X_r^1,X_r^2)\mathrm{d}r,
		\end{equation*}
		then, for any $t\in[0,T]$ and any functions $X^1,X^2$ on $[0,T]$,
		\begin{equation*}
			\sup_{r\in[0,t]}d\big( f^{(k)}(X_r^1),f^{(k)}(X_r^2) \big)\le K_0^{k}\frac{t^{k-1}}{(k-1)!}\int_0^t d(X_r^1,X_r^2)\mathrm{d}r,
		\end{equation*}
		where $f^{(k)}$ denotes the $k$-fold iterate of the map $f$.
	\end{lmm}
	
	\begin{proof}
		The assertion holds for $k=1$. Suppose that it holds for $k$. Then, for $k+1$,
		\begin{equation*}\begin{aligned}
			&\sup_{r\in[0,t]}d\big( f^{(k+1)}(X_r^1),f^{(k+1)}(X_r^2) \big)\le K_0\int_0^t d\big( f^{(k)}(X_r^1),f^{(k)}(X_r^2) \big)\mathrm{d}r\\
			&\le K_0\int_0^t \sup_{l\in[0,r]}d\big( f^{(k)}(X_l^1),f^{(k)}(X_l^2) \big)\mathrm{d}r\le K_0\int_0^t K_0^{k}\frac{r^{k-1}}{(k-1)!}\int_0^r d(X_l^1,X_l^2)\mathrm{d}l\mathrm{d}r\\
			&=K_0^{k+1}\int_0^t\int_l^t \frac{r^{k-1}}{(k-1)!}d(X_l^1,X_l^2)\mathrm{d}r\mathrm{d}l\le K_0^{k+1}\int_0^t\int_0^t\frac{r^{k-1}}{(k-1)!}d(X_l^1,X_l^2)\mathrm{d}r\mathrm{d}l\\
			&\le K_0^{k+1}\frac{t^{k}}{k!}\int_0^t d(X_l^1,X_l^2)\mathrm{d}l,
		\end{aligned}\end{equation*}
		and the assertion follows by induction.
	\end{proof}
	
	\begin{prp}\label{Prp:01}
		Suppose that Assumptions~\ref{Ass:01} and \ref{Ass:02} hold, and let $(Y,Z,\tilde{Z})\in\mathbb{S}_{\boxtimes^0}^{2}(\mathbb{R}^n)\times\mathbb{H}_{\boxtimes^0}^{2}(\mathbb{R}^n)\times\mathbb{H}_{\boxtimes^0}^{2}(\mathbb{R}^n)$ be given processes. Then the equation
		\begin{equation*}
			\begin{cases}
				\mathrm{d}X_t^u=b_t^u(X_t^u,Y_t^u,Z_t^u,\tilde{Z}_t^u,GX_t^u,GY_t^u,GZ_t^u,G\tilde{Z}_t^u)\mathrm{d}t\\
				\qquad\qquad +\sigma_t^u(X_t^u,Y_t^u,Z_t^u,\tilde{Z}_t^u,GX_t^u,GY_t^u,GZ_t^u,G\tilde{Z}_t^u)\mathrm{d}W_t^u\\
				\qquad\qquad +\tilde{\sigma}_t^u(X_t^u,Y_t^u,Z_t^u,\tilde{Z}_t^u,GX_t^u,GY_t^u,GZ_t^u,G\tilde{Z}_t^u)\mathrm{d}\tilde{W}_t,\\
				X_0^u=r^u(Y_0^u,GY_0^u),
			\end{cases}
		\end{equation*}
		admits a unique solution $X\in\mathbb{S}_{\boxtimes^0}^{2}(\mathbb{R}^n)$, and the following estimate holds:
		\begin{equation*}
			\|X\|_{\mathbb{S}_{\boxtimes^0}^2}^2\le K_{n,T,L}\big\{  \|(r(\mathbf{0}),b(\mathbf{0}),\sigma(\mathbf{0}),\tilde{\sigma}(\mathbf{0}),0,0)\|_2^2+\|(Y,Z,\tilde{Z})\|_B^2 \big\}.
		\end{equation*}
	\end{prp}
	
	\begin{proof}
		For any $\mathcal{G}^1\in\mathbb{H}_{\boxtimes^0}^{2}(\mathbb{R}^n)$, the classical SDE result (see \cite{zhangBackwardStochasticDifferential2017}) ensures that the equation
		\begin{equation}\label{Eq:09}
			\begin{cases}
				\mathrm{d}X_t^u=b_t^u(X_t^u,Y_t^u,Z_t^u,\tilde{Z}_t^u,\mathcal{G}_t^{1,u},GY_t^u,GZ_t^u,G\tilde{Z}_t^u)\mathrm{d}t\\
				\qquad\qquad +\sigma_t^u(X_t^u,Y_t^u,Z_t^u,\tilde{Z}_t^u,\mathcal{G}_t^{1,u},GY_t^u,GZ_t^u,G\tilde{Z}_t^u)\mathrm{d}W_t^u\\
				\qquad\qquad +\tilde{\sigma}_t^u(X_t^u,Y_t^u,Z_t^u,\tilde{Z}_t^u,\mathcal{G}_t^{1,u},GY_t^u,GZ_t^u,G\tilde{Z}_t^u)\mathrm{d}\tilde{W}_t,\\
				X_0^u=r^u(Y_0^u,GY_0^u),
			\end{cases}
		\end{equation}
		admits a unique solution $X\in\mathbb{S}_{\boxtimes^0}^{2}(\mathbb{R}^n)$. Define the map $\varPhi^1(\mathcal{G}^1)=GX$. For $\mathcal{G}^{1,1},\mathcal{G}^{1,2}\in\mathbb{H}_{\boxtimes^0}^{2}(\mathbb{R}^n)$, let $X^1,X^2$ denote the solutions to the corresponding equations (\ref{Eq:09}), and set $\varDelta\mathcal{G}^1=\mathcal{G}^{1,1}-\mathcal{G}^{1,2}$ and $\varDelta X=X^1-X^2$. Then, by the classical SDE estimate, for any $t\in[0,T]$,
		\begin{multline*}
			\sup_{0\le s\le t}\mathbb{E}^\boxtimes[|G\varDelta X_s^u|^2]\le\sup_{0\le s\le t}\mathbb{E}^\boxtimes[|\varDelta X_s^u|^2]\\
			\le \mathbb{E}^\boxtimes\biggl[ \sup_{0\le s\le t}|\varDelta X_s^u|^2 \biggr]\le K_{n,T,L}\mathbb{E}^\boxtimes\biggl[ \int_0^t |\varDelta\mathcal{G}_s^{1,u}|^2\mathrm{d}s \biggr]\le K_{n,T,L}\int_0^t \mathbb{E}^\boxtimes[|\varDelta\mathcal{G}_s^{1,u}|^2]\mathrm{d}s.
		\end{multline*}
		
		Let $\varPhi^{1,(k)}$ denote the $k$-fold iterate of the map $\varPhi^1$. By Lemma~\ref{Lem:01}, for any $t\in[0,T]$ and positive integer $k$,
		\begin{equation*}
			\sup_{0\le s\le t}\mathbb{E}^\boxtimes[|\varPhi^{1,(k)}(\mathcal{G}^{1,1})_s^u-\varPhi^{1,(k)}(\mathcal{G}^{1,2})_s^u|^2]\le K^{k}\frac{t^{k-1}}{(k-1)!}\int_0^t \mathbb{E}^\boxtimes[|\varDelta\mathcal{G}_s^{1,u}|^2]\mathrm{d}s.
		\end{equation*}
		For a sufficiently large positive integer $k$, $\varPhi^{1,(k)}$ is a contraction. Hence, the map $\varPhi^1$ has a unique fixed point, and the equation admits a unique solution. Moreover, since, for any $t\in [0,T]$,
		\begin{equation*}
			\mathbb{E}^\boxtimes\biggl[ \int_0^t |GX_s^u|\mathrm{d}s \biggr]\le \mathbb{E}^\boxtimes\biggl[ \int_0^t |X_s^u|\mathrm{d}s \biggr],
		\end{equation*}
		the desired estimate follows from the classical SDE estimation method.
	\end{proof}
	
	\begin{prp}\label{Prp:02}
		Suppose that Assumptions~\ref{Ass:01} and \ref{Ass:02} hold, and let $X\in\mathbb{S}_{\boxtimes^0}^{2}(\mathbb{R}^n)$ be a given process. Then the backward equation
		\begin{equation*}
			\begin{cases}
				\mathrm{d}Y_t^u=g_t^u(X_t^u,Y_t^u,Z_t^u,\tilde{Z}_t^u,GX_t^u,GY_t^u,GZ_t^u,G\tilde{Z}_t^u)\mathrm{d}t\\
				\qquad\qquad+Z_t^u\mathrm{d}W_t^u+\tilde{Z}_t^u\mathrm{d}\tilde{W}_t,\\
				Y_T^u=l^u(X_T^u,GX_T^u),
			\end{cases}
		\end{equation*}
		admits a unique solution $(Y,Z,\tilde{Z})\in\mathbb{S}_{\boxtimes^0}^{2}(\mathbb{R}^n)\times\mathbb{H}_{\boxtimes^0}^{2}(\mathbb{R}^n)\times\mathbb{H}_{\boxtimes^0}^{2}(\mathbb{R}^n)$, and the following estimate holds:
		\begin{equation*}
			\|Y\|_{\mathbb{S}_{\boxtimes^0}^2}^2+\|(Z,\tilde{Z})\|_{\mathbb{H}_{\boxtimes^0}^2}^2\le K_{n,T,L}\big\{ \|(0,0,0,0,g(\mathbf{0}),l(\mathbf{0}))\|_2^2+\|X\|_F^2 \big\}.
		\end{equation*}
	\end{prp}
	
	\begin{proof}
		For any $(\mathcal{G}^2,\mathcal{G}^3,\mathcal{G}^4)\in\mathbb{H}_{\boxtimes^0}^{2}(\mathbb{R}^{3n})$, the classical BSDE result (see \cite{zhangBackwardStochasticDifferential2017}) ensures that the backward equation
		\begin{equation*}
			\begin{cases}
				\mathrm{d}Y_t^u=g_t^u(X_t^u,Y_t^u,Z_t^u,\tilde{Z}_t^u,GX_t^u,\mathcal{G}_t^{2,u},\mathcal{G}_t^{3,u},\mathcal{G}_t^{4,u})\mathrm{d}t\\
				\qquad\qquad+Z_t^u\mathrm{d}W_t^u+\tilde{Z}_t^u\mathrm{d}\tilde{W}_t,\\
				Y_T^u=l^u(X_T^u,GX_T^u),
			\end{cases}
		\end{equation*}
		admits a unique solution $(Y,Z,\tilde{Z})\in\mathbb{S}_{\boxtimes^0}^{2}(\mathbb{R}^n)\times\mathbb{H}_{\boxtimes^0}^{2}(\mathbb{R}^n)\times\mathbb{H}_{\boxtimes^0}^{2}(\mathbb{R}^n)$. Define the map $\varPhi^2(\mathcal{G}^2,\mathcal{G}^3,\mathcal{G}^4)=(GY,GZ,G\tilde{Z})$. For $(\mathcal{G}^{2,1},\mathcal{G}^{3,1},\mathcal{G}^{4,1}),(\mathcal{G}^{2,2},\mathcal{G}^{3,2},\mathcal{G}^{4,2})\in\mathbb{H}_{\boxtimes^0}^{\infty,2}(\mathbb{R}^{3n})$, let $(Y^1,Z^1,\tilde{Z}^1),(Y^2,Z^2,\tilde{Z}^2)$ denote the solutions to the corresponding equations, and set $(\varDelta\mathcal{G}^2,\varDelta\mathcal{G}^3,\varDelta\mathcal{G}^4)=(\mathcal{G}^{2,1},\mathcal{G}^{3,1},\mathcal{G}^{4,1})-(\mathcal{G}^{2,2},\mathcal{G}^{3,2},\mathcal{G}^{4,2})$. Then, by the classical BSDE estimate, for any $t\in[0,T]$,
		\begin{equation*}\begin{aligned}
			&\mathbb{E}^\boxtimes\biggl[ \sup_{t\le s\le T}|G\varDelta Y_s^u|^2+\int_t^T\big\{ |G\varDelta Z_s^u|^2+|G\varDelta\tilde{Z}_s^u|^2 \big\}\mathrm{d}s \biggr]\\
			&\le K\mathbb{E}^\boxtimes\biggl[ \int_t^T\big\{ |\varDelta\mathcal{G}_s^{2,u}|^2+|\varDelta\mathcal{G}_s^{3,u}|^2+|\varDelta\mathcal{G}_s^{4,u}|^2 \big\}\mathrm{d}s \biggr].
		\end{aligned}\end{equation*}
		
		Applying It\^o's formula to $e^{\beta t}|\varDelta Y_t^u|^2$ gives
		\begin{equation*}
			-\mathbb{E}[|\varDelta Y_0^u|^2]=\mathbb{E}\biggl[ \int_0^T e^{\beta t}(\beta|\varDelta Y_t^u|^2+2\varDelta Y_t^{u\top}\varDelta g_t^u+|\varDelta Z_t^u|^2+|\varDelta\tilde{Z}_t^u|^2)\mathrm{d}t \biggr],
		\end{equation*}
		where
		\begin{equation*}\begin{aligned}
			\varDelta g_t^u&:=g_t^u(X_t^u,Y_t^{1,u},Z_t^{1,u},\tilde{Z}_t^{1,u},GX_t^u,\mathcal{G}_t^{2,1,u},\mathcal{G}_t^{3,1,u},\mathcal{G}_t^{4,1,u})\\
			&\qquad -g_t^u(X_t^u,Y_t^{2,u},Z_t^{2,u},\tilde{Z}_t^{2,u},GX_t^u,\mathcal{G}_t^{2,2,u},\mathcal{G}_t^{3,2,u},\mathcal{G}_t^{4,2,u}).
		\end{aligned}\end{equation*}
		By Lipschitz continuity,
		\begin{equation*}
			|\varDelta g_t^u|\le L(|\varDelta Y_t^u|+|\varDelta Z_t^u|+|\varDelta\tilde{Z}_t^u|+|\varDelta\mathcal{G}^2|+|\varDelta\mathcal{G}^3|+|\varDelta\mathcal{G}^4|),
		\end{equation*}
		and by Young's inequality,
		\begin{multline*}
			-2\varDelta Y_t^{u\top}\varDelta g_t^u\le 2L|\varDelta Y_t^{u}|(|\varDelta Y_t^u|+|\varDelta Z_t^u|+|\varDelta\tilde{Z}_t^u|+|\varDelta\mathcal{G}^2|+|\varDelta\mathcal{G}^3|+|\varDelta\mathcal{G}^4|)\\
			\le (2L+16L^2)|\varDelta Y_t^u|^2+\frac{1}{2}\big( |\varDelta Z_t^u|^2+|\varDelta\tilde{Z}_t^u|^2 \big)+\frac{1}{4}\big( |\varDelta\mathcal{G}_t^2|^2+|\varDelta\mathcal{G}_t^3|^2+|\varDelta\mathcal{G}_t^4|^2 \big).
		\end{multline*}
		Taking $\beta>2L+16L^2+1$, we obtain
		\begin{equation*}\begin{aligned}
			&\frac{1}{2}\mathbb{E}^\boxtimes\biggl[ \int_0^T e^{\beta t}\big( |\varDelta Y_t^u|^2+|\varDelta Z_t^u|^2+|\varDelta\tilde{Z}_t^u|^2 \big)\mathrm{d}t \biggr]\\
			&\le \frac{1}{4}\mathbb{E}^\boxtimes\biggl[ \int_0^T e^{\beta t}\big( |\varDelta\mathcal{G}_t^{2,u}|^2+|\varDelta\mathcal{G}_t^{3,u}|^2+|\varDelta\mathcal{G}_t^{4,u}|^2 \big)\mathrm{d}t \biggr].
		\end{aligned}\end{equation*}
		Since $\|(\varDelta Y,\varDelta Z,\varDelta\tilde{Z})\|_{\mathbb{H}_{\boxtimes^0}^2}^2$ is equivalent to
		\begin{equation*}
			\mathbb{E}^\boxtimes\biggl[ \int_0^T e^{\beta t}\big( |\varDelta Y_t|^2+|\varDelta Z_t|^2+|\varDelta\tilde{Z}_t|^2 \big) \biggr],
		\end{equation*}
		the contraction mapping principle yields a unique fixed point. As in the proof of Proposition~\ref{Prp:01}, the desired estimate follows from the classical BSDE estimation method.
	\end{proof}
	
	\subsection{Proof of Theorem 3.1}
	
	\begin{prp}[Self-similarity]\label{Prp:4.1}
		Let $(r^1,b^1,\sigma^1,\tilde{\sigma}^1,g^1,l^1),(r^2,b^2,\sigma^2,\tilde{\sigma}^2,g^2,l^2)$ be two sets of coefficients satisfying Assumption~\ref{Ass:06} and having the same monotonicity parameters. Then the following statements hold.
		
		(1) For any $\varTheta=(X,Y,Z,\tilde{Z})\in \mathbb{H}_{\boxtimes^0}^2(\mathbb{R}^{4n})$, define
		\begin{gather*}
			\bar{r}^u(y,Gy):=r^{1,u}(y+Y_0^u,Gy+GY_0^u)-r^{2,u}(Y_0^u,GY_0^u),\\
			\bar{l}^u(x,Gx):=l^{1,u}(x+X_T^u,Gx+GX_T^u)-l^{2,u}(X_T^u,GX_T^u),\\
			(\bar{b},\bar{\sigma},\bar{\tilde{\sigma}},\bar{g})(\theta,G\theta):=(b^1,\sigma^1,\tilde{\sigma}^1,g^1)_t^u(\theta+\varTheta_t^u,G\theta+G\varTheta_t^u)-(b^2,\sigma^2,\tilde{\sigma}^2,g^2)_t^u(\varTheta_t^u,G\varTheta_t^u).
		\end{gather*}
		Then the coefficients $(\bar{r},\bar{b},\bar{\sigma},\bar{\tilde{\sigma}},\bar{g},\bar{l})$ satisfy Assumption~\ref{Ass:06}.
		
		(2) For any $\alpha\in[0,1]$, define
		\begin{equation*}
			(\bar{r}^\alpha,\bar{b}^\alpha,\bar{\sigma}^\alpha,\bar{\tilde{\sigma}}^\alpha,\bar{g}^\alpha,\bar{l}^\alpha):=\alpha (r^1,b^1,\sigma^1,\tilde{\sigma}^1,g^1,l^1)+(1-\alpha)(r^2,b^2,\sigma^2,\tilde{\sigma}^2,g^2,l^2).
		\end{equation*}
		Then the coefficients $(\bar{r}^\alpha,\bar{b}^\alpha,\bar{\sigma}^\alpha,\bar{\tilde{\sigma}}^\alpha,\bar{g}^\alpha,\bar{l}^\alpha)$ satisfy Assumption~\ref{Ass:06} and have the same monotonicity parameters as $(r^1,b^1,\sigma^1,\tilde{\sigma}^1,g^1,l^1),(r^2,b^2,\sigma^2,\tilde{\sigma}^2,g^2,l^2)$.
	\end{prp}
	
	\begin{proof}
		The result follows by direct verification of Assumption~\ref{Ass:06}. The auxiliary functions for $(\bar{r},\bar{b},\bar{\sigma},\bar{\tilde{\sigma}},\bar{g},\bar{l})$ are
		\begin{gather*}
			\bar{h}^{0,u}(\bar{v})=h^{0,u}(\bar{v}+H^{u\top}Y_0^u),\\
			\bar{h}_t^u(\bar{u})=h_t^u(\bar{u}+B_t^{u\top}Y_t^u+D_t^{u\top}Z_t^u+\tilde{D}_t^{u\top}\tilde{Z}_t^u).\qedhere
		\end{gather*}
	\end{proof}
	
	\begin{prp}[A priori estimate]\label{Prp:3.5}
		Suppose that Assumptions~\ref{Ass:01}, \ref{Ass:02}, and \ref{Ass:06} hold. If $\varTheta=(X,Y,Z,\tilde{Z})$ is a solution to the FBSDE (\ref{Eq:03}) with $(\hat{r},\hat{b},\hat{\sigma},\hat{\tilde{\sigma}},\hat{g},\hat{l})=0$, then $\varTheta$ satisfies the following estimate:
		\begin{equation*}
			\|\varTheta\|_2^2\le K_{n,T,L,M_1,M_2}\|(r(\mathbf{0}),b(\mathbf{0}),\sigma(\mathbf{0}),\tilde{\sigma}(\mathbf{0}),g(\mathbf{0}),l(\mathbf{0}))\|_2^2.
		\end{equation*}
	\end{prp}
	
	\begin{proof}
		Let
		\begin{equation*}
			I_1^2=\mathbb{E}^\boxtimes\biggl[ |h^0(H^\top Y_0)-h^0(0)|^2+\int_0^T|h_t(B_t^\top Y_t+D_t^\top Z_t+\tilde{D}_t^\top\tilde{Z}_t)-h_t(0)|^2\mathrm{d}t \biggr].
		\end{equation*}
		
		By Proposition~\ref{Prp:01} and the domination condition in Assumption~\ref{Ass:06},
		\begin{equation}\label{Eq:14}
			\|X\|_{\mathbb{S}_{\boxtimes^0}^2}^2\le K_{n,T,L}\|(r(\mathbf{0}),b(\mathbf{0}),\sigma(\mathbf{0}),\tilde{\sigma}(\mathbf{0}),0,0)\|_2^2+K_{n,T,L,M_1}I_1^2.
		\end{equation}
		
		By Proposition~\ref{Prp:02},
		\begin{equation}\label{Eq:12}
			\|Y\|_{\mathbb{S}_{\boxtimes^0}^2}^2+\|(Z,\tilde{Z})\|_{\mathbb{H}_{\boxtimes^0}^2}^2\le K_{n,T,L}\|(0,0,0,0,g(\mathbf{0}),l(\mathbf{0}))\|_2^2+K_{n,T,L}\|X\|_F^2.
		\end{equation}
		
		Applying It\^o's formula to $X^\top Y$ gives
		\begin{equation*}
			\mathbb{E}^\boxtimes[X_T^\top l(X_T,GX_T)-Y_0^\top r(Y_0,GY_0)]=\mathbb{E}^\boxtimes\biggl[ \int_0^T \varTheta_t^\top\varGamma_t(\varTheta_t,G\varTheta_t)\mathrm{d}t \biggr],
		\end{equation*}
		which, together with the monotonicity condition in Assumption~\ref{Ass:06}, yields
		\begin{equation*}
			\mathbb{E}^\boxtimes[X_T^\top l(\mathbf{0})-Y_0^\top r(\mathbf{0})]\le \mathbb{E}^\boxtimes\biggl[ \int_0^T\varTheta_t^\top\varGamma_t(\mathbf{0})\mathrm{d}t \biggr]-K_{M_2}I_1^2.
		\end{equation*}
		Thus, for any $K_0>0$,
		\begin{equation}\label{Eq:13}
			I_1^2\le K_0\big\{ \|X\|_F^2+\|(Y,Z,\tilde{Z})\|_{B}^2 \big\}+K_{M_2,K_0}\|(r(\mathbf{0}),b(\mathbf{0}),\sigma(\mathbf{0}),\tilde{\sigma}(\mathbf{0}),g(\mathbf{0}),l(\mathbf{0}))\|_2^2.
		\end{equation}
		
		Combining (\ref{Eq:14}), (\ref{Eq:12}), and (\ref{Eq:13}) proves the assertion.
	\end{proof}
	
	\begin{rmk}
		Similarly, if $\varTheta$ is a solution to the FBSDE (\ref{Eq:03}) with inhomogeneous terms $(\hat{r},\hat{b},\hat{\sigma},\hat{\tilde{\sigma}},\hat{g},\hat{l})$, then the following estimate holds:
		\begin{equation*}
			\|\varTheta\|_2^2\le K_{n,T,L,M_1,M_2}\big\{\|(r(\mathbf{0}),b(\mathbf{0}),\sigma(\mathbf{0}),\tilde{\sigma}(\mathbf{0}),g(\mathbf{0}),l(\mathbf{0}))\|_2^2+\|(\hat{r},\hat{b},\hat{\sigma},\hat{\tilde{\sigma}},\hat{g},\hat{l})\|_2^2\big\}.
		\end{equation*}
	\end{rmk}
	
	\begin{prp}[Stability estimate]\label{Prp:03}
		Let $(r^1,b^1,\sigma^1,\tilde{\sigma}^1,g^1,l^1),(r^2,b^2,\sigma^2,\tilde{\sigma}^2,g^2,l^2)$ be two sets of coefficients for equation (\ref{Eq:03}) satisfying Assumptions~\ref{Ass:01}, \ref{Ass:02}, and \ref{Ass:06}, and having the same monotonicity parameters. Let $\varTheta^1=(X^1,Y^1,Z^1,\tilde{Z}^1)$ and $\varTheta^2=(X^2,Y^2,Z^2,\tilde{Z}^2)$ be the corresponding solutions, respectively, and set $\varDelta\varTheta=\varTheta^1-\varTheta^2$. Then the following stability estimate holds:
		\begin{equation*}
			\|\varDelta\varTheta\|_2^2\le K_{n,T,L,M_1,M_2}\|(\varDelta r(Y_0^2,GY_0^2),(\varDelta b,\varDelta\sigma,\varDelta\tilde{\sigma},\varDelta g)(\varTheta^2,G\varTheta^2),\varDelta l(X_T^2,GX_T^2))\|_2^2,
		\end{equation*}
		where $(\varDelta r,\varDelta b,\varDelta\sigma,\varDelta\tilde{\sigma},\varDelta g,\varDelta l)=(r^1,b^1,\sigma^1,\tilde{\sigma}^1,g^1,l^1)-(r^2,b^2,\sigma^2,\tilde{\sigma}^2,g^2,l^2)$.
	\end{prp}
	
	\begin{proof}
		By Proposition \ref{Prp:4.1}, define
		\begin{gather*}
			\bar{r}^u(y,Gy):=r^{1,u}(y+Y_0^{2,u},Gy+GY_0^{2,u})-r^{2,u}(Y_0^{2,u},GY_0^{2,u}),\\
			\bar{l}^u(x,Gx):=l^{1,u}(x+X_T^{2,u},Gx+GX_T^{2,u})-l^{2,u}(X_T^{2,u},GX_T^{2,u}),\\
			(\bar{b},\bar{\sigma},\bar{\tilde{\sigma}},\bar{g})_t^u(\theta,G\theta):=(b^1,\sigma^1,\tilde{\sigma}^1,g^1)_t^u(\theta+\varTheta_t^{2,u})-(b^2,\sigma^2,\tilde{\sigma}^2,g^2)_t^u(\varTheta_t^{2,u}).
		\end{gather*}
		Then the coefficients $(\bar{r},\bar{b},\bar{\sigma},\bar{\tilde{\sigma}},\bar{g},\bar{l})$ satisfy Assumptions~\ref{Ass:01}, \ref{Ass:02}, and \ref{Ass:06}. The process $\varDelta\varTheta$ is a solution to the graphon-aggregated FBSDE (\ref{Eq:03}) with coefficients $(\bar{r},\bar{b},\bar{\sigma},\bar{\tilde{\sigma}},\bar{g},\bar{l})$. The stability estimate therefore follows from Proposition~\ref{Prp:3.5}.
	\end{proof}
	
	\begin{prp}[Uniqueness]\label{Prp:04}
		Suppose that Assumptions~\ref{Ass:01}, \ref{Ass:02}, and \ref{Ass:06} hold. If equation (\ref{Eq:03}) admits a solution, then the solution is unique.
	\end{prp}
	
	\begin{proof}
		This follows directly from the stability estimate in Proposition~\ref{Prp:03}.
	\end{proof}
	
	To define a parameterized forward-backward system, set
	\begin{gather*}
		r^{0,u}(y,Gy):=H^uh^{0,u}(H^{u\top}y),\quad l^{0,u}(x):=0,\\
		b_t^{0,u}(\theta,G\theta):=B_t^uh_t^u(B_t^{u\top} y+D_t^{u\top}z+\tilde{D}_t^{u\top}\tilde{z}),\\
		\sigma_t^{0,u}(\theta,G\theta):=D_t^uh_t^u(B_t^{u\top} y+D_t^{u\top}z+\tilde{D}_t^{u\top}\tilde{z}),\\
		\tilde{\sigma}_t^{0,u}(\theta,G\theta):=\tilde{D}_t^uh_t^u(B_t^{u\top} y+D_t^{u\top}z+\tilde{D}_t^{u\top}\tilde{z}),\quad g_t^{0,u}(\theta,G\theta):=0,\\
		(r^\alpha,b^\alpha,\sigma^\alpha,\tilde{\sigma}^\alpha,g^\alpha,l^\alpha):=\alpha(r,b,\sigma,\tilde{\sigma},g,l)+(1-\alpha)(r^0,b^0,\sigma^0,\tilde{\sigma}^0,g^0,l^0).
	\end{gather*}
	For any $(\hat{r},\hat{b},\hat{\sigma},\hat{\tilde{\sigma}},\hat{g},\hat{l})\in\mathcal{T}^2$, denote the forward-backward system
	\begin{equation*}
		\begin{cases}
			\mathrm{d}X_t^u=\big\{b_t^{\alpha,u}(\varTheta_t^u,G\varTheta_t^u)+\hat{b}_t^u\big\}\mathrm{d}t+\big\{ \sigma_t^{\alpha,u}(\varTheta_t^u,G\varTheta_t^u)+\hat{\sigma}_t^u \big\}\mathrm{d}W_t^u\\
			\qquad\qquad +\big\{ \tilde{\sigma}_t^{\alpha,u}(\varTheta_t^u,G\varTheta_t^u)+\hat{\tilde{\sigma}}_t^u \big\}\mathrm{d}\tilde{W}_t,\\
			\mathrm{d}Y_t^u=\big\{ g_t^{\alpha,u}(\varTheta_t^u,G\varTheta_t^u)+\hat{g}_t^u \big\}\mathrm{d}t+Z_t^u\mathrm{d}W_t^u+\tilde{Z}_t^u\mathrm{d}\tilde{W}_t,\\
			X_0^u=r^{\alpha,u}(Y_0^u,GY_0^u)+\hat{r}^u,\quad Y_T^u=l^{\alpha,u}(X_T^u,GX_T^u)+\hat{l}^u
		\end{cases}
	\end{equation*}
	by $\mathcal{Q}(\alpha;\hat{r},\hat{b},\hat{\sigma},\hat{\tilde{\sigma}},\hat{g},\hat{l})$. The graphon-aggregated FBSDE (\ref{Eq:03}) is precisely $\mathcal{Q}(1;\hat{r},\hat{b},\hat{\sigma},\hat{\tilde{\sigma}},\hat{g},\hat{l})$.
	
	\begin{prp}
		For any $\alpha\in[0,1]$, the coefficients $(r^\alpha,b^\alpha,\sigma^\alpha,\tilde{\sigma}^\alpha,g^\alpha,l^\alpha)$ satisfy Assumption~\ref{Ass:06} and have the same monotonicity parameters.
	\end{prp}
	
	\begin{proof}
		By the boundedness of $H,B,D,\tilde{D}$, it is readily verified that $(r^0,b^0,\sigma^0,\tilde{\sigma}^0,g^0,l^0)$ satisfies Assumption~\ref{Ass:06} and has the same monotonicity parameters as $(r,b,\sigma,\tilde{\sigma},g,l)$. The assertion then follows from Proposition~\ref{Prp:4.1}.
	\end{proof}
	
	\begin{prp}
		For any $(\hat{r},\hat{b},\hat{\sigma},\hat{\tilde{\sigma}},\hat{g},\hat{l})\in\mathcal{T}^2$, $\mathcal{Q}(0;\hat{r},\hat{b},\hat{\sigma},\hat{\tilde{\sigma}},\hat{g},\hat{l})$ admits a unique solution $\varTheta$.
	\end{prp}
	
	\begin{proof}
		By definition, $\mathcal{Q}(0;\hat{r},\hat{b},\hat{\sigma},\hat{\tilde{\sigma}},\hat{g},\hat{l})$ is a decoupled forward-backward system. Its unique solvability follows from Propositions~\ref{Prp:02} and \ref{Prp:01}.
	\end{proof}
	
	\begin{prp}[Continuation method]\label{Prp:05}
		Suppose that, for some $\alpha_0\in[0,1]$ and any $(\hat{r},\hat{b},\hat{\sigma},\hat{\tilde{\sigma}},\hat{g},\hat{l})\in\mathcal{T}^2$, the forward-backward system $\mathcal{Q}(\alpha_0;\hat{r},\hat{b},\hat{\sigma},\hat{\tilde{\sigma}},\hat{g},\hat{l})$ admits a unique solution. Then there exists $\delta_{n,T,L,M_1,M_2}>0$ such that, for any $0\le \delta\le \min\{\delta_{n,T,L,M_1,M_2},\allowbreak 1-\alpha_0\}$ and any $(\hat{r},\hat{b},\hat{\sigma},\hat{\tilde{\sigma}},\hat{g},\hat{l})\in\mathcal{T}^2$, the forward-backward system $\mathcal{Q}(\alpha_0+\delta;\hat{r},\hat{b},\hat{\sigma},\hat{\tilde{\sigma}},\hat{g},\hat{l})$ admits a unique solution.
	\end{prp}
	
	\begin{proof}
		For any $\theta=(x,y,z,\tilde{z})\in \mathbb{H}_{\boxtimes^0}^2(\mathbb{R}^{4n})$, consider the following forward-backward system:
		\begin{equation}\label{Eq:15}
			\begin{cases}
				\mathrm{d}X_t^u=\big\{b_t^{\alpha_0,u}(\varTheta_t^u,G\varTheta_t^u)+\hat{b}_t^{\delta,\theta,u}\big\}\mathrm{d}t+\big\{ \sigma_t^{\alpha_0,u}(\varTheta_t^u,G\varTheta_t^u)+\hat{\sigma}_t^{\delta,\theta,u} \big\}\mathrm{d}W_t^u\\
				\qquad\qquad +\big\{ \tilde{\sigma}_t^{\alpha_0,u}(\varTheta_t^u,G\varTheta_t^u)+\hat{\tilde{\sigma}}_t^{\delta,\theta,u} \big\}\mathrm{d}\tilde{W}_t,\\
				\mathrm{d}Y_t^u=\big\{ g_t^{\alpha_0,u}(\varTheta_t^u,G\varTheta_t^u)+\hat{g}_t^{\delta,\theta,u} \big\}\mathrm{d}t+Z_t^u\mathrm{d}W_t^u+\tilde{Z}_t^u\mathrm{d}\tilde{W}_t,\\
				X_0^u=r^{\alpha_0,u}(Y_0^u,GY_0^u)+\hat{r}^{\delta,\theta,u},\quad Y_T^u=l^{\alpha_0,u}(X_T^u,GX_T^u)+\hat{l}^{\delta,\theta,u},
			\end{cases}
		\end{equation}
		where
		\begin{gather*}
			\hat{r}^{\delta,\theta,u}:=\hat{r}^u+\delta\big( r^u(y_0^u,Gy_0^u)-r^{0,u}(y_0^u,Gy_0^u) \big),\\
			\hat{l}^{\delta,\theta,u}:=\hat{l}^u+\delta\big( l^u(x_T^u,Gx_T^u)-l^{0,u}(x_T^u,Gx_T^u) \big),\\
			(\hat{b}^{\delta,\theta},\hat{\sigma}^{\delta,\theta},\hat{\tilde{\sigma}}^{\delta,\theta},\hat{g}^{\delta,\theta})_t^u:=(\hat{b},\hat{\sigma},\hat{\tilde{\sigma}},\hat{g})_t^u+\delta\big( (b,\sigma,\tilde{\sigma},g)_t^u(\theta_t^u,G\theta_t^u)-(b^0,\sigma^0,\tilde{\sigma}^0,g^0)_t^u(\theta_t^u,G\theta_t^u) \big).
		\end{gather*}
		
		Since equation (\ref{Eq:15}) admits a unique solution $\varTheta$ for any $\theta\in\mathbb{H}_{\boxtimes^0}^2(\mathbb{R}^{4n})$, we can define the map $\varPhi(\theta)=\varTheta$. For any $\theta^1,\theta^2$, let $\varTheta^1=\varPhi(\theta^1)$ and $\varTheta^2=\varPhi(\theta^2)$, and set $\varDelta\theta=\theta^1-\theta^2$ and $\varDelta\varTheta=\varTheta^1-\varTheta^2$.
		
		By the stability estimate in Proposition~\ref{Prp:03},
		\begin{equation*}
			\|\varDelta\varTheta\|_2^2\le K_{n,T,L,M_1,M_2}\|(\varDelta \hat{r}^{\delta,\theta},\varDelta \hat{b}^{\delta,\theta},\varDelta\hat{\sigma}^{\delta,\theta},\varDelta\hat{\tilde{\sigma}}^{\delta,\theta},\varDelta\hat{g}^{\delta,\theta},\varDelta\hat{l}^{\delta,\theta})\|_2^2,
		\end{equation*}
		where
		\begin{equation*}\begin{aligned}
			&(\varDelta \hat{r}^{\delta,\theta},\varDelta \hat{b}^{\delta,\theta},\varDelta\hat{\sigma}^{\delta,\theta},\varDelta\hat{\tilde{\sigma}}^{\delta,\theta},\varDelta\hat{g}^{\delta,\theta},\varDelta\hat{l}^{\delta,\theta})\\
            &:=(r^{\delta,\theta^1},b^{\delta,\theta^1},\sigma^{\delta,\theta^1},\tilde{\sigma}^{\delta,\theta^1},g^{\delta,\theta^1},l^{\delta,\theta^1})
			-(r^{\delta,\theta^2},b^{\delta,\theta^2},\sigma^{\delta,\theta^2},\tilde{\sigma}^{\delta,\theta^2},g^{\delta,\theta^2},l^{\delta,\theta^2}).
		\end{aligned}\end{equation*}
		
		By uniform Lipschitz continuity (Assumption~\ref{Ass:02}),
		\begin{equation*}
			\|\varDelta\varTheta\|_2^2\le K_{n,T,L,M_1,M_2}\delta^2\|\varDelta\theta\|_2^2.
		\end{equation*}
		Thus, for a sufficiently small $\delta_{n,T,L,M_1,M_2}$ depending only on $n,T,L,M_1,M_2$, the map $\varPhi$ is a contraction. By the contraction mapping principle, $\varPhi$ has a unique fixed point $\varTheta^0$, and $\varTheta^0$ is the unique solution to the forward-backward system $\mathcal{Q}(\alpha_0+\delta;\hat{r},\hat{b},\hat{\sigma},\hat{\tilde{\sigma}},\hat{g},\hat{l})$.
	\end{proof}
	
	\begin{proof}[Proof of Theorem~\ref{Thm:02}]
		Suppose that Assumptions~\ref{Ass:01}, \ref{Ass:02}, and \ref{Ass:06} hold. The existence and uniqueness of a solution to equation (\ref{Eq:03}), together with the $L^2$ estimate, follow from Propositions~\ref{Prp:04}, \ref{Prp:05}, and \ref{Prp:3.5}. The same argument applies when Assumptions~\ref{Ass:01}, \ref{Ass:02}, and \ref{Ass:10} hold.
	\end{proof}
	
	\subsection{Classical monotonicity conditions}
	
	When the initial condition is uncoupled, classical monotonicity conditions can be formulated as in \cite{pengFullyCoupledForwardBackward1999}.
	
	\begin{asn}[Global monotonicity conditions]\label{Ass:03}
		Let $r(y,Gy)\equiv x_0$. For any $\theta^1,\theta^2\in L_{\mathcal{I}}^2(\mathbb{R}^{4n})$, define
		\begin{equation*}
			\mathcal{A}_t^u(\theta^1,\theta^2)=\begin{pmatrix}
				g_t^u(\theta^{1,u},G\theta^{1,u})-g_t^u(\theta^{2,u},G\theta^{2,u}) \\
				b_t^u(\theta^{1,u},G\theta^{1,u})-b_t^u(\theta^{2,u},G\theta^{2,u}) \\
				\sigma_t^{u}(\theta^{1,u},G\theta^{1,u})-\sigma_t^u(\theta^{2,u},G\theta^{2,u}) \\
				\tilde{\sigma}_t^u(\theta^{1,u},G\theta^{1,u})-\tilde{\sigma}_t^u(\theta^{2,u},G\theta^{2,u})
			\end{pmatrix}.
		\end{equation*}
		There exists a constant $K_M>0$ such that one of the following two conditions holds:
		
		(1) For any $x_1,x_2\in L_{\mathcal{I}}^2(\mathbb{R}^n)$,
		\begin{equation*}
			\int_I(x_1^u-x_2^u)^\top\big( l^u(x_1^u,Gx_1^u)-l^u(x_2^u,Gx_2^u) \big)\lambda(\mathrm{d}u)\ge K_M\int_I|x_1^u-x_2^u|^2\lambda(\mathrm{d}u),\quad P\text{-}a.s.,
		\end{equation*}
		and for any $\theta^1=(x^1,y^1,z^1,\tilde{z}^1),\theta^2=(x^2,y^2,z^2,\tilde{z}^2)\in L_{\mathcal{I}}^2(\mathbb{R}^{4n})$,
		\begin{equation*}
			\int_I(\theta_t^{1,u}-\theta_t^{2,u})\mathcal{A}_t^u(\theta_t^{1,u},\theta_t^{2,u})\lambda(\mathrm{d}u)\le -K_M\int_I|x_t^{1,u}-x_t^{2,u}|^2\lambda(\mathrm{d}u),\quad \mathrm{d}t\times P\text{-}a.e..
		\end{equation*}
		
		(2) For any $x_1,x_2\in L_{\mathcal{I}}^2(\mathbb{R}^n)$,
		\begin{equation*}
			\int_I(x_1^u-x_2^u)^\top\big( l^u(x_1^u,Gx_1^u)-l^u(x_2^u,Gx_2^u) \big)\lambda(\mathrm{d}u)\ge 0,\quad P\text{-}a.s.,
		\end{equation*}
		and for any $\theta^1=(x^1,y^1,z^1,\tilde{z}^1),\theta^2=(x^2,y^2,z^2,\tilde{z}^2)\in L_{\mathcal{I}}^2(\mathbb{R}^{4n})$,
		\begin{equation*}\begin{aligned}
			&\int_I(\theta_t^{1,u}-\theta_t^{2,u})\mathcal{A}_t^u(\theta_t^{1,u},\theta_t^{2,u})\lambda(\mathrm{d}u)\\
			&\qquad \le -K_M\int_I\big\{|y_t^{1,u}-y_t^{2,u}|^2+|z_t^{1,u}-z_t^{2,u}|^2+|\tilde{z}_t^{1,u}-\tilde{z}_t^{2,u}|^2\big\}\lambda(\mathrm{d}u),\quad \mathrm{d}t\times P\text{-}a.e..
		\end{aligned}\end{equation*}
	\end{asn}
	
	\begin{prp}[Relationship between domination-monotonicity conditions and classical monotonicity conditions]\label{Prp:06}
		Suppose that Assumptions~\ref{Ass:01} and \ref{Ass:02} hold and $r(y,Gy)\equiv x_0$. Then Assumption~\ref{Ass:06} is weaker than Assumption~\ref{Ass:03}(2), while Assumption~\ref{Ass:10} is weaker than Assumption~\ref{Ass:03}(1).
	\end{prp}
	
	\begin{proof}
		Suppose that Assumption~\ref{Ass:03}(2) holds. Taking
		\begin{gather*}
			m=n,\quad H=0,\quad h^0=0,\\
			k=3n,\quad B=(I_n,0,0),\quad D=(0,I_n,0),\quad \tilde{D}=(0,0,I_n),\quad h_t(a)=-a,\\
			M_1\ge \max\{1,2L\},\quad 0<M_2\le \min\{1,K_M\},
		\end{gather*}
		we can verify Assumption~\ref{Ass:06}.
		
		Suppose that Assumption~\ref{Ass:03}(1) holds. Taking
		\begin{gather*}
			m=n,\quad H=I_n,\quad h^T(v)=v,\quad k=n,\quad B=I_n,\quad h_t(a)=-a,\\
			M_1\ge \max\{1,2L\},\quad 0<M_2\le\min\{1,K_M\},
		\end{gather*}
		we can verify Assumption~\ref{Ass:10}.
	\end{proof}
	
	\begin{cor}\label{Thm:01}
		Suppose that Assumptions~\ref{Ass:01}, \ref{Ass:02}, and \ref{Ass:03} hold. For any $(\hat{r},\hat{b},\hat{\sigma},\hat{\tilde{\sigma}},\hat{g},\hat{l})\in\mathcal{T}^2$, equation (\ref{Eq:03}) admits a unique solution $\varTheta\in\mathcal{M}^2$, which satisfies the following $L^2$ estimate:
		\begin{equation*}
			\|\varTheta\|_2^2\le K_{n,T,L,K_M}\big( \|(x_0,b(\mathbf{0}),\sigma(\mathbf{0}),\tilde{\sigma}(\mathbf{0}),g(\mathbf{0}),l(\mathbf{0}))\|_{2}^2+\|(\hat{r},\hat{b},\hat{\sigma},\hat{\tilde{\sigma}},\hat{g},\hat{l})\|_2^2 \big).
		\end{equation*}
	\end{cor}
	
	\begin{proof}
		The result follows from Proposition~\ref{Prp:06} and Theorem~\ref{Thm:02}.
	\end{proof}
	
	\subsection{The linear case}
	
	Building on the conditions for the existence and uniqueness of solutions established above (Theorem~\ref{Thm:02} and Corollary~\ref{Thm:01}), we consider linear equations and simplify the monotonicity conditions using the spectral decomposition of the graphon operator.
	
	\begin{asn}[Linear equations]\label{Ass:07}
		Let $\theta=(x,y,z,\tilde{z},Gx,Gy,Gz,G\tilde{z})$. For any $\varphi\in\{b,\sigma,\tilde{\sigma},g\}$, the coefficients $r,\varphi,l$ are independent of $u$ and have the following linear forms:
		\begin{gather*}
			\varphi_t(\theta)=\varphi_t^{0}+\varphi_t^{1}x+\varphi_t^{2}y+\varphi_t^{3}z+\varphi_t^{4}\tilde{z}+\varphi_t^{5}Gx+\varphi_t^{6}Gy+\varphi_t^{7}Gz+\varphi_t^{8}G\tilde{z},\\
			r(y,Gy)=r^0+r^1y+r^2Gy,\quad l(x,Gx)=l^{0}+l^{1}x+l^{2}Gx,
		\end{gather*}
		where $\varphi^0\in L_{\tilde{\mathcal{F}}}^2(0,T;\mathbb{R}^n)$, $\varphi^1,\varphi^2,\varphi^3,\varphi^4,\varphi^5,\varphi^6,\varphi^7,\varphi^8\in L_{\tilde{\mathcal{F}}}^\infty(0,T;\mathbb{R}^{n\times n})$, $r^0\in\mathbb{R}^n$, $r^1,r^2\in\mathbb{R}^{n\times n}$, $l^0\in L_{\tilde{\mathcal{F}}_T}^2(\mathbb{R}^n)$, and $l^1,l^2\in L_{\tilde{\mathcal{F}}_T}^\infty(\mathbb{R}^{n\times n})$.
	\end{asn}
	
	\begin{asn}\label{Ass:09}
		Let $\{\lambda_i\}_{i=1}^\infty$ denote all the eigenvalues of the graphon operator $G$, and set $\lambda_{\inf}=\inf_{i}\lambda_i\land 0$ and $\lambda_{\sup}=\sup_i\lambda_i\lor 0$. Define the random coefficient matrices
		\begin{equation*}
			\mathcal{A}_t=\begin{pmatrix}
				g_t^{1} & g_t^{2} & g_t^{3} & g_t^{4} \\
				b_t^{1} & b_t^{2} & b_t^{3} & b_t^{4} \\
				\sigma_t^{1} & \sigma_t^{2} & \sigma_t^{3} & \sigma_t^{4} \\
				\tilde{\sigma}_t^{1} & \tilde{\sigma}_t^{2} & \tilde{\sigma}_t^{3} & \tilde{\sigma}_t^{4}
			\end{pmatrix},\quad \mathcal{B}_t=\begin{pmatrix}
				g_t^{5} & g_t^{6} & g_t^{7} & g_t^{8} \\
				b_t^{5} & b_t^{6} & b_t^{7} & b_t^{8} \\
				\sigma_t^{5} & \sigma_t^{6} & \sigma_t^{7} & \sigma_t^{8} \\
				\tilde{\sigma}_t^{5} & \tilde{\sigma}_t^{6} & \tilde{\sigma}_t^{7} & \tilde{\sigma}_t^{8}
			\end{pmatrix}.
		\end{equation*}
		There exists a constant $K_M>0$ such that at least one of the following five conditions holds:
		
		(1) $r^1=r^2=0$, and for any $\theta=(x,y,z,\tilde{z})^\top\in\mathbb{R}^{4n}$ and $\lambda\in\{\lambda_{\inf},\lambda_{\sup}\}$,
		\begin{gather*}
			x^\top(l^1+\lambda l^2)x\ge 0,\quad P\text{-}a.s.,\\
			\theta^\top (\mathcal{A}_t+\lambda\mathcal{B}_t)\theta\le -K_M\big( |y|^2+|z|^2+|\tilde{z}|^2 \big),\quad \mathrm{d}t\times P\text{-}a.e..
		\end{gather*}
		
		(2) For any $\theta=(x,y,z,\tilde{z})^\top\in\mathbb{R}^{4n}$ and $\lambda\in\{\lambda_{\inf},\lambda_{\sup}\}$,
		\begin{gather*}
			y^\top (r^1+\lambda r^2)y\le 0,\\
			x^\top(l^1+\lambda l^2)x\ge K_M |x|^2,\quad P\text{-}a.s.,\\
			\theta^\top(\mathcal{A}_t+\lambda\mathcal{B}_t)\theta\le -K_M |x|^2,\quad \mathrm{d}t\times P\text{-}a.e..
		\end{gather*}
		
		(3) For any $\theta=(x,y,z,\tilde{z})^\top\in\mathbb{R}^{4n}$ and $\lambda\in\{\lambda_{\inf},\lambda_{\sup}\}$,
		\begin{gather*}
			y^\top(r^1+\lambda r^2)y\le -K_M|y|^2,\\
			x^\top(l^1+\lambda l^2)x\ge 0,\quad P\text{-}a.s.,\\
			\theta^\top (\mathcal{A}_t+\lambda\mathcal{B}_t)\theta\le -K_M\big( |y|^2+|z|^2+|\tilde{z}|^2 \big),\quad \mathrm{d}t\times P\text{-}a.e..
		\end{gather*}
		
		(4) There exist $\bar{b}^{(1)},\bar{\sigma}^{(1)},\bar{\tilde{\sigma}}^{(1)},\bar{b}^{(2)},\bar{\sigma}^{(2)},\bar{\tilde{\sigma}}^{(2)},B,D,\tilde{D}\in L_{\tilde{\mathcal{F}}}^\infty(0,T;\mathbb{R}^{n\times n})$ such that, for any $\varphi\in\{b,\sigma,\tilde{\sigma}\}$, $\theta=(x,y,z,\tilde{z})^\top\in\mathbb{R}^{4n}$, and $\lambda\in\{\lambda_{\inf},\lambda_{\sup}\}$,
		\begin{gather*}
			(\varphi_t^2,\varphi_t^3,\varphi_t^4)=\bar{\varphi}^{(1)}(B_t,D_t,\tilde{D}_t),\quad (\varphi_t^6,\varphi_t^7,\varphi_t^8)=\bar{\varphi}^{(2)}(B_t,D_t,\tilde{D}_t),\quad \mathrm{d}t\times P\text{-}a.e.,\\
			y^\top (r^1+\lambda r^2)y\le -K_M|y|^2,\\
			x^\top(l^1+\lambda l^2)x\ge 0,\quad P\text{-}a.s.,\\
			\theta^\top(\mathcal{A}_t+\lambda\mathcal{B}_t)\theta\le -K_M|B_ty+D_tz+\tilde{D}_t\tilde{z}|^2,\quad \mathrm{d}t\times P\text{-}a.e..
		\end{gather*}
		
		(5) $r^1=r^2=0$, and there exist $\bar{b}^{(1)},\bar{\sigma}^{(1)},\bar{\tilde{\sigma}}^{(1)},\bar{b}^{(2)},\bar{\sigma}^{(2)},\bar{\tilde{\sigma}}^{(2)},B,D,\tilde{D}\in L_{\tilde{\mathcal{F}}}^\infty(0,T;\mathbb{R}^{n\times n})$ such that, for any $\varphi\in\{b,\sigma,\tilde{\sigma}\}$, $\theta=(x,y,z,\tilde{z})^\top\in\mathbb{R}^{4n}$, and $\lambda\in\{\lambda_{\inf},\lambda_{\sup}\}$,
		\begin{gather*}
			(\varphi_t^2,\varphi_t^3,\varphi_t^4)=\bar{\varphi}^{(1)}(B_t,D_t,\tilde{D}_t),\quad (\varphi_t^6,\varphi_t^7,\varphi_t^8)=\bar{\varphi}^{(2)}(B_t,D_t,\tilde{D}_t),\quad \mathrm{d}t\times P\text{-}a.e.,\\
			x^\top(l^1+\lambda l^2)x\ge 0,\quad P\text{-}a.s.,\\
			\theta^\top(\mathcal{A}_t+\lambda\mathcal{B}_t)\theta\le -K_M|B_ty+D_tz+\tilde{D}_t\tilde{z}|^2,\quad \mathrm{d}t\times P\text{-}a.e..
		\end{gather*}
	\end{asn}
	
	\begin{rmk}
		Since graphons take values in $[0,1]$, all eigenvalues of the graphon operator lie in $[-1,1]$. Thus, $\lambda_{\inf}$ and $\lambda_{\sup}$ in the assumption are well defined, and $-1\le \lambda_{\inf}\le 0\le \lambda_{\sup}\le 1$. If conditions (1) or (2) hold for $\lambda\in\{-1,1\}$, then Assumption~\ref{Ass:09} holds for any graphon $G$.
	\end{rmk}
	
	\begin{thm}\label{Thm:03}
		Suppose that Assumptions~\ref{Ass:07} and \ref{Ass:09} hold. Then, for any $(\hat{r},\hat{b},\hat{\sigma},\hat{\tilde{\sigma}},\hat{g},\hat{l})\in\mathcal{T}^2$, the linear graphon-aggregated FBSDE (\ref{Eq:03}) admits a unique solution.
	\end{thm}
	
	\begin{rmk}
		Under this criterion, the inhomogeneous terms $(\hat{r},\hat{b},\hat{\sigma},\hat{\tilde{\sigma}},\hat{g},\hat{l})$ may depend on $u$, so the equation still allows for heterogeneity across different $u$.
	\end{rmk}
	
	\begin{proof}
		We give the details for condition (1), showing that it implies Assumption~\ref{Ass:03}.
		
		For each positive integer $i$, let $e_i\in L_{\mathcal{I}}^2(\mathbb{R})$ be a normalized eigenfunction of the graphon operator $G$ corresponding to the eigenvalue $\lambda_i$. For any $x\in L_{\mathcal{I}}^2(\mathbb{R}^n)$, the spectral decomposition gives
		\begin{equation*}
			x=x^0+\sum_{i=1}^\infty x^ie_i,\quad Gx=\sum_{i=1}^\infty \lambda_i x^i e_i,\quad \int_I |x^u|^2\lambda(\mathrm{d}u)=\int_I |x^{0,u}|^2\lambda(\mathrm{d}u)+\sum_{i=1}^\infty |x^i|^2,
		\end{equation*}
		where $x^0\in \ker G\subset L_{\mathcal{I}}^2(\mathbb{R}^n)$, and $\{x^i\}_{i=1}^\infty$ is an $\mathbb{R}^n$-valued sequence in $l^2$; that is,
		\begin{equation*}
			Gx^0=0,\quad \sum_{i=1}^\infty |x^i|^2<\infty.
		\end{equation*}
		
		Similarly, a spectral decomposition holds for any $\theta\in L_{\mathcal{I}}^2(\mathbb{R}^{4n})$.
		
		If condition (1) holds, then, for any $x\in L_{\mathcal{I}}^2(\mathbb{R}^n)$,
		\begin{equation*}
			\int_I x^{u\top}(l^{1}x^u+l^{2}Gx^u)\lambda(\mathrm{d}u)=\int_I x^{0,u\top}l^1 x^{0,u}\lambda(\mathrm{d}u)+\sum_{i=1}^\infty x^{i\top}(l^1+\lambda_il^2)x^i\ge 0,\quad P\text{-}a.s.,
		\end{equation*}
		and for any $\theta=(x,y,z,\tilde{z})^\top\in L_{\mathcal{I}}^2(\mathbb{R}^{4n})$,
		\begin{equation*}\begin{aligned}
			&\int_I \theta^{u\top}(\mathcal{A}_t\theta^u+\mathcal{B}_tG\theta^u)\lambda(\mathrm{d}u)=\int_I \theta^{0,u\top}\mathcal{A}_t\theta^{0,u}\lambda(\mathrm{d}u)+\sum_{i=1}^\infty \theta^{i\top}(\mathcal{A}_t+\lambda_i\mathcal{B}_t)\theta^i\\
			&\le -K_M\int_I \big\{|y^{0,u}|^2+|z^{0,u}|^2+|\tilde{z}^{0,u}|^2\big\}\lambda(\mathrm{d}u)-K_M\sum_{i=1}^\infty\big\{|y^i|^2+|z^i|^2+|\tilde{z}^i|^2\big\}\\
			&=-K_M\int_I \big\{|y^u|^2+|z^u|^2+|\tilde{z}^u|^2\big\}\lambda(\mathrm{d}u),\quad \mathrm{d}t\times P\text{-}a.e..
		\end{aligned}\end{equation*}
		Thus, Assumption~\ref{Ass:03} holds. By Corollary~\ref{Thm:01}, for any $(\hat{r},\hat{b},\hat{\sigma},\hat{\tilde{\sigma}},\hat{g},\hat{l})\in\mathcal{T}^2$, the linear graphon-aggregated FBSDE (\ref{Eq:03}) admits a unique solution satisfying the corresponding $L^2$ estimate.
		
		Using the same spectral decomposition argument as in case (1), we can verify the following statements.
		
		If condition (2) holds, then Assumption~\ref{Ass:10} holds with the following domination-monotonicity parameters:
		\begin{gather*}
			m=n,\quad H=I_n,\quad h^T(\bar{v})=\bar{v},\quad k=n,\quad B=I_n,\quad h_t(\bar{u})=-\bar{u},\\
			M_1\ge \max\{1,2L\},\quad 0<M_2\le\min\{1,K_M\}.
		\end{gather*}

		If condition (3) holds, then Assumption~\ref{Ass:06} holds with the following domination-monotonicity parameters:
		\begin{gather*}
			m=n,\quad H=I_n,\quad h^0(\bar{v})=-\bar{v},\\
			k=3n,\quad B=(I_n,0,0),\quad D=(0,I_n,0),\quad \tilde{D}=(0,0,I_n),\quad h_t(\bar{u})=-\bar{u},\\
			M_1\ge\max\{1,2L\},\quad 0<M_2\le\min\{1,K_M\}.
		\end{gather*}

		If condition (4) holds, then Assumption~\ref{Ass:06} holds with the following domination-monotonicity parameters:
		\begin{gather*}
			m=n,\quad H=I_n,\quad h^0(\bar{v})=-\bar{v},\quad k=n,\quad B^\top,D^\top,\tilde{D}^\top,\quad h_t(\bar{u})=-\bar{u},\\
			M:=\max\biggl\{ \mathrm{ess}\sup_{(t,\omega)}\big( \|\bar{\varphi}^{(1)}\|_2+\|\bar{\varphi}^{(2)}\|_2 \big): \varphi\in\{b,\sigma,\tilde{\sigma}\} \biggr\},\\
			M_1\ge \max\{1,2L,M\},\quad 0<M_2\le\min\{1,K_M\},
		\end{gather*}
		where $\|\bar{b}^{(1)}\|_2$ denotes the matrix $2$-norm.
		
		If condition (5) holds, then Assumption~\ref{Ass:06} holds with the following domination-monotonicity parameters:
		\begin{gather*}
			m=n,\quad H=0,\quad h^{0}(\bar{v})=0,\quad k=n,\quad B^\top,D^\top,\tilde{D}^\top,\quad h_t(\bar{u})=-\bar{u},\\
			M_1\ge \max\{1,2L,M\},\quad 0<M_2\le \min\{1,K_M\},
		\end{gather*}
		where $M,\|\bar{b}^{(1)}\|_2$ are defined as in case (4).
	\end{proof}
	
	\subsection{Examples}
	
	We conclude this section with examples of nonlinear and linear equations.
	
	Fix $T>0$, $\kappa>0$, and $G(u,v)=\min\{u,v\}$. Define
	\begin{gather*}
		\phi(r):=r+\frac{r^3}{12},\quad \psi(x):=\phi^{-1}(x),\quad f(x):=\frac{1}{4}\psi(x)+\frac{3}{8}\psi(x)^3,\\
		\lambda_1:=\frac{4}{\pi^2},\quad m_t^u:=e^{-\kappa\lambda_1t}\sin\frac{\pi u}{2},\quad a_t^u:=\biggl( 1+\frac{\sin^2W_t^u}{4} \biggr)\cos W_t^u.
	\end{gather*}
	A direct calculation gives
	\begin{equation*}
		\psi(x)=4\sinh\biggl( \frac{1}{3}\mathop{\mathrm{arsinh}}\frac{3x}{4} \biggr),\quad f(x)=\frac{9}{2}x-\frac{17}{4}\psi(x).
	\end{equation*}
	Consider the nonlinear coupled graphon-aggregated FBSDE with common noise
	\begin{equation*}
		\begin{cases}
			\mathrm{d}X_t^u=\big\{ -f(Y_t^u-m_t^u\sin\tilde{W}_t)-\frac{1}{2}m_t^u\sin\tilde{W}_t-\kappa GY_t^u \big\}\mathrm{d}t\\
			\qquad\qquad+(2a_t^u-Z_t^u)\mathrm{d}W_t^u+(2m_t^u\cos\tilde{W}_t-\tilde{Z}_t^u)\mathrm{d}\tilde{W}_t,\\
			\mathrm{d}Y_t^u=\big\{-f(X_t^u-m_t^u\sin\tilde{W}_t)-\frac{1}{2}m_t^u\sin\tilde{W}_t-\kappa GX_t^u\big\}\mathrm{d}t+Z_t^u\mathrm{d}W_t^u+\tilde{Z}_t^u\mathrm{d}\tilde{W}_t,\\
			X_0^u=0,\quad Y_T^u=X_T^u.
		\end{cases}
	\end{equation*}
	
	The boundedness of $f'$ and the positive semidefiniteness of the graphon operator can be verified as follows:
	\begin{gather*}
		\frac{1}{4}\le f'(x)<\frac{9}{2},\quad (x_1-x_2)\big( f(x_1)-f(x_2) \big)\ge\frac{1}{4}|x_1-x_2|^2,\quad x,x_1,x_2\in\mathbb{R},\\
		\int_I x^{u\top}Gx^u\lambda(\mathrm{d}u)\ge 0,\quad x\in L_{\mathcal{I}}^2(\mathbb{R}^n).
	\end{gather*}
	The monotonicity conditions are verified by
	\begin{equation*}\begin{aligned}
		&\mathcal{A}_t^u(\theta_1,\theta_2)=\begin{pmatrix}
			-\big( f(x_1^u-m_t^u\sin\tilde{W}_t)-f(x_2^u-m_t^u\sin\tilde{W}_t) \big)-\kappa G\varDelta x^u\\
			-\big( f(y_1^u-m_t^u\sin\tilde{W}_t)-f(y_2^u-m_t^u\sin\tilde{W}_t) \big)-\kappa G\varDelta y^u\\
			-\varDelta z^u \\
			-\varDelta \tilde{z}^u
		\end{pmatrix},\\
		&\int_I \varDelta\theta^{u\top}\mathcal{A}_t^u(\theta_1^u,\theta_2^u)\lambda(\mathrm{d}u)\\
        &\qquad \le -\frac{1}{4}\int_I\big( |\varDelta x^u|^2+|\varDelta y^u|^2+|\varDelta z^u|^2
        +|\varDelta\tilde{z}^u|^2 \big)\lambda(\mathrm{d}u),\quad\mathrm{d}t\times P\text{-}a.e.,\\
		&\int_I \varDelta x^{u\top}\big( l^u(x^{1,u},Gx^{1,u})-l^u(x^{2,u},Gx^{2,u}) \big)\lambda(\mathrm{d}u)=\int_I |\varDelta x^u|^2\lambda(\mathrm{d}u).
	\end{aligned}\end{equation*}
	Thus, the equation satisfies Assumptions~\ref{Ass:01}, \ref{Ass:02}, and \ref{Ass:03}.
	
	An explicit solution to the equation is
	\begin{equation*}
		\begin{cases}
			X_t^u=Y_t^u=\phi(\sin W_t^u)+m_t^u\sin\tilde{W}_t,\\
			Z_t^u=a_t^u,\quad \tilde{Z}_t^u=m_t^u\cos\tilde{W}_t.
		\end{cases}
	\end{equation*}
	
	For the graphon $G(u,v)=\min\{u,v\}$, we have $\lambda_{\inf}=0$ and $\lambda_{\sup}=4\pi^{-2}$. Consider a linear graphon-aggregated FBSDE with coefficient matrices
	\begin{equation*}
		\mathcal{A}=\frac{1}{60}\begin{pmatrix}
			-180 & 30 & -40 & 45 \\
			-30 & -60 & -100 & 12 \\
			40 & -140 & -240 & 144 \\
			-45 & 108 & 96 & -60
		\end{pmatrix},\quad \mathcal{B}=\frac{1}{60}\begin{pmatrix}
			-60 & -20 & 15 & -30 \\
			20 & -30 & -84 & 66 \\
			-15 & -36 & -120 & 80 \\
			30 & -6 & 40 & -30
		\end{pmatrix},
	\end{equation*}
	and initial and terminal functions
	\begin{equation*}
		r(y,Gy)=1-\frac{3}{2}y-\frac{2}{3}Gy,\quad l(x,Gx)=2+\frac{5}{2}x+\frac{3}{4}Gx.
	\end{equation*}
	
	For any $\theta=(x,y,z,\tilde{z})^\top\in\mathbb{R}^{4n}$ and $\lambda\in\{0,4\pi^{-2}\}$,
	\begin{gather*}
		y^\top(r^1+\lambda r^2)y=-\biggl( \frac{3}{2}+\frac{2}{3}\lambda \biggr)|y|^2\le 0,\\
		x^\top(l^1+\lambda l^2)x=\biggl( \frac{5}{2}+\frac{3}{4}\lambda \biggr)|x|^2\ge 2|x|^2,\\
		\theta^\top(\mathcal{A}+\lambda\mathcal{B})\theta=-(3+\lambda)|x|^2-\biggl( 1+\frac{\lambda}{2} \biggr)|y+2z-\tilde{z}|^2\le -2|x|^2.
	\end{gather*}
	Thus, Assumptions~\ref{Ass:07} and \ref{Ass:09}(2) hold with $K_M=2$. Consequently, for any $(\hat{r},\hat{b},\hat{\sigma},\hat{\tilde{\sigma}},\hat{g},\hat{l})\in\mathcal{T}^2$, the corresponding linear graphon-aggregated FBSDE (\ref{Eq:03}) admits a unique solution.
	
	\section{Propagation of chaos}
	\label{Sec:04}
	
	This section establishes propagation of chaos for graphon forward-backward systems.
	
	\subsection{Main propagation of chaos result}
	
	Consider the finite system with $N$ players and its limiting system
	\begin{gather}
		\begin{cases}
			\mathrm{d}X_t^{N,i}=b_t(\varTheta_t^{N,i},\upsilon_t^{N,i})\mathrm{d}t+\sigma_t(\varTheta_t^{N,i},\upsilon_t^{N,i})\mathrm{d}W_t^{N,i}
	        +\tilde{\sigma}_t(\varTheta_t^{N,i},\upsilon_t^{N,i})\mathrm{d}\tilde{W}_t,\\
			\mathrm{d}Y_t^{N,i}=g_t(\varTheta_t^{N,i},\upsilon_t^{N,i})\mathrm{d}t+\sum_{j=1}^N Z_t^{N,i,j}\mathrm{d}W_t^{N,j}+\tilde{Z}_t^{N,i}\mathrm{d}\tilde{W}_t,\\
			X_0^{N,i}=x_0^{N,i},\quad Y_T^{N,i}=l(X_T^{N,i}),
		\end{cases}\label{Eq:FBJOC01}\\
		\begin{cases}
			\mathrm{d}X_t^u=b_t(\varTheta_t^u,G\varTheta_t^u)\mathrm{d}t+\sigma_t(\varTheta_t^u,G\varTheta_t^u)\mathrm{d}W_t^u
            +\tilde{\sigma}_t(\varTheta_t^u,G\varTheta_t^u)\mathrm{d}\tilde{W}_t,\\
			\mathrm{d}Y_t^u=g_t(\varTheta_t^u,G\varTheta_t^u)\mathrm{d}t+Z_t^u\mathrm{d}W_t^u+\tilde{Z}_t^u\mathrm{d}\tilde{W}_t,\\
			X_0^{u}=x_0^u,\quad Y_T^u=l(X_T^u),
		\end{cases}\label{Eq:FBJOC02}
	\end{gather}
	where $\varTheta^{N,i}:=(X^{N,i},Y^{N,i},Z^{N,i,i},\tilde{Z}^{N,i})$ and $\varTheta^u:=(X^u,Y^u,Z^u,\tilde{Z}^u)$. The finite aggregation terms and the graphon aggregation terms are defined by
	\begin{gather*}
		\upsilon_t^{N,i}=(\upsilon_t^{X,N,i},\upsilon_t^{Y,N,i},\upsilon_t^{Z,N,i},\upsilon_t^{\tilde{Z},N,i}):=\frac{1}{N}\sum_{j=1}^N g^{N,i,j}\varTheta_t^{N,j},\\
		G\varTheta_t^u=(GX_t^u,GY_t^u,GZ_t^u,G\tilde{Z}_t^u)=\int_I G(u,v)\varTheta_t^v\lambda(\mathrm{d}v).
	\end{gather*}
	
	Throughout this section, $b,\sigma,\tilde{\sigma},g$ are independent of $u$. The propagation of chaos result states that, under suitable assumptions, the aggregation terms of the finite systems converge to the graphon aggregation terms of the limiting system at a specified rate as $N\to\infty$.
	
	Define
	\begin{gather*}
		\|(X,Y,Z,\tilde{Z})\|_{\mathcal{M}^2}^2:=\mathbb{E}\biggl[\sup_{0\le t\le T}\big\{ |X_t|^2+|Y_t|^2 \big\}+\int_0^T \big\{ |Z_t|^2+|\tilde{Z}_t|^2 \big\}\mathrm{d}t\biggr],\\
		\|(X,Y,Z,\tilde{Z})\|_{\bar{\mathcal{M}}^2}^2:=\mathbb{E}\biggl[|Y_0|^2+|X_T|^2+\int_0^T \big\{ |X_t|^2+|Y_t|^2+|Z_t|^2+|\tilde{Z}_t|^2 \big\}\mathrm{d}t\biggr].
	\end{gather*}
	
	We impose the following assumptions for the propagation of chaos result.
	
	\begin{asn}\label{Ass:FBJOC}
		(1) Let $x_0\in L_{\mathcal{I}}^\infty(\mathbb{R}^n)$ and $x_0^{N,i}\in\mathbb{R}^n$, $i=1,\cdots,N$. For $\varphi\in\{b,\sigma,\tilde{\sigma},g\}$ and any $\theta_1,q_1,\theta_2,q_2\in\mathbb{R}^{4n}$,
		\begin{equation*}
			|\varphi_t(\theta_1,q_1)-\varphi_t(\theta_2,q_2)|\le L\big( |\theta_1-\theta_2|+|q_1-q_2| \big),
		\end{equation*}
		and $\varphi(\mathbf{0})\in L_{\tilde{\mathcal{F}}}^2(0,T;\mathbb{R}^n)$, where $\mathbf{0}$ is the zero vector in $\mathbb{R}^{8n}$. The terminal coefficient $l$ is deterministic and satisfies, for any $x_1,x_2\in\mathbb{R}^n$,
		\begin{equation*}
			|l(x_1)-l(x_2)|\le L|x_1-x_2|.
		\end{equation*}
		
		(2) For any positive integer $N$ and $i=1,\cdots,N$, let $W^{N,i}=W^{\frac{i}{N}}$, and suppose that $\{W^{N,i}\}_{i=1}^N$ are mutually independent. Let $G\in\mathcal{W}_0$. For any $i,j=1,\cdots,N$, assume that $g^{N,i,j}=g^{N,j,i}$ and $0\le g^{N,i,j}\le 1$. Set $I^{N,i}=\left(\frac{i-1}{N},\frac{i}{N}\right]$ and define
		\begin{equation*}
			G^{[N]}(u,v):=\sum_{i,j=1}^N g^{N,i,j}\mathbf{1}_{I^{N,i}}(u)\mathbf{1}_{I^{N,j}}(v),\quad x_0^{[N],u}:=\sum_{i=1}^N x_0^{N,i}\mathbf{1}_{I^{N,i}}(u).
		\end{equation*}
		The graphons and initial conditions satisfy the following convergence condition:
		\begin{gather*}
			\delta_N^G:=\max_{1\le i\le N}N\int_{I^{N,i}}\|G(u,\cdot)-G^{[N]}(u,\cdot)\|_1\lambda(\mathrm{d}u),\\
			\delta_N^0:=\max_{1\le i\le N}N\int_{I^{N,i}}|x_0^u-x_0^{[N],u}|\lambda(\mathrm{d}u),\\
			\lim_{N\to\infty}(\delta_N^G+\delta_N^0)=0.
		\end{gather*}
		
		(3) There exists a constant $M$, independent of $N$, such that the solutions to the finite forward-backward system (\ref{Eq:FBJOC01}) and the limiting forward-backward system (\ref{Eq:FBJOC02}) satisfy
		\begin{gather*}
			\max_{i=1,\cdots,N}\mathbb{E}\biggl[ \sup_{0\le t\le T}\big\{ |X_t^{N,i}|^2+|Y_t^{N,i}|^2 \big\}+\int_0^T\biggl\{ \sum_{j=1}^N|Z_t^{N,i,j}|^2+|\tilde{Z}_t^{N,i}|^2 \biggr\}\mathrm{d}t \biggr]\le M,\\
			\sup_{u\in I}\mathbb{E}\biggl[ \sup_{0\le t\le T}\big\{ |X_t^u|^2+|Y_t^u|^2 \big\}+\int_0^T \big\{ |Z_t^u|^2+|\tilde{Z}_t^u|^2 \big\}\mathrm{d}t \biggr]\le M.
		\end{gather*}
		
		(4) For any $a\in L_{\mathcal{I}}^\infty(\mathbb{R}^n)$ and $Q\in\bar{\mathbb{H}}_{\boxtimes^0}^{\infty,2}(\mathbb{R}^{4n})$, let $\varTheta^{a,Q}$ denote the solution to the forward-backward system
		\begin{equation*}
			\begin{cases}
				\mathrm{d}X_t^u=b_t(\varTheta_t^u,Q_t^u)\mathrm{d}t+\sigma_t(\varTheta_t^u,Q_t^u)\mathrm{d}W_t^u+\tilde{\sigma}_t(\varTheta_t^u,Q_t^u)\mathrm{d}\tilde{W}_t,\\
				\mathrm{d}Y_t^u=g_t(\varTheta_t^u,Q_t^u)\mathrm{d}t+Z_t^u\mathrm{d}W_t^u+\tilde{Z}_t^u\mathrm{d}\tilde{W}_t,\\
				X_0^{u}=a^u,\quad Y_T^u=l(X_T^u),
			\end{cases}
		\end{equation*}
		and suppose that $\varTheta^{a,Q}$ satisfies the following stability estimate: there exists a constant $C$, independent of $N$, such that, for any $a_1,a_2\in L_{\mathcal{I}}^\infty(\mathbb{R}^n)$ and $Q^1,Q^2\in\bar{\mathbb{H}}_{\boxtimes^0}^{\infty,2}(\mathbb{R}^{4n})$,
		\begin{equation*}
			\|\varTheta^{a_1,Q^1,u}-\varTheta^{a_2,Q^2,u}\|_{\mathcal{M}^2}^2\le C\mathbb{E}\biggl[ |a_1^u-a_2^u|^2+\int_0^T|Q_t^{1,u}-Q_t^{2,u}|^2\mathrm{d}t \biggr].
		\end{equation*}
		
		For any $i=1,\cdots,N$ and $h^{b,N,i},h^{\sigma,N,i},h^{\tilde{\sigma},N,i},h^{g,N,i}\in L_{\mathcal{F}^{N}}^2(0,T;\mathbb{R}^n)$, let $\varTheta'$ denote the solution to the forward-backward system
		\begin{equation*}
			\begin{cases}
				\mathrm{d}X_t'^{N,i}=\big\{b_t(\varTheta_t'^{N,i},\upsilon_t'^{N,i})+h_t^{b,N,i}\big\}\mathrm{d}t+\big\{\sigma_t(\varTheta_t'^{N,i},\upsilon_t'^{N,i})+h^{\sigma,N,i}_t\big\}\mathrm{d}W_t^{N,i}\\
				\qquad\qquad +\big\{\tilde{\sigma}_t(\varTheta_t'^{N,i},\upsilon_t'^{N,i})+h^{\tilde{\sigma},N,i}_t\big\}\mathrm{d}\tilde{W}_t,\\
				\mathrm{d}Y_t'^{N,i}=\big\{g_t(\varTheta_t'^{N,i},\upsilon_t'^{N,i})+h_t^{g,N,i}\big\}\mathrm{d}t+\sum_{j=1}^N Z_t'^{N,i,j}\mathrm{d}W_t^{N,j}+\tilde{Z}_t'^{N,i}\mathrm{d}\tilde{W}_t,\\
				X_0'^{N,i}=x_0^{N,i},\quad Y_T'^{N,i}=l(X_T'^{N,i}),
			\end{cases}
		\end{equation*}
		where $\upsilon'$ denotes the finite aggregation terms corresponding to $\varTheta'$. There exists a constant $C$, independent of $N$, such that, for any $h^{b,N,i},h^{\sigma,N,i},\allowbreak h^{\tilde{\sigma},N,i},h^{g,N,i}\in L_{\mathcal{F}^{N}}^2(0,T;\mathbb{R}^n)$,
		\begin{equation*}
			\frac{1}{N}\sum_{i=1}^N\|\varTheta^{N,i}-\varTheta'^{N,i}\|_{\mathcal{M}^2}^2\le\frac{C}{N}\sum_{i=1}^N\mathbb{E}\biggl[ \int_0^T\big\{ |h_t^{b,N,i}|^2+|h_t^{\sigma,N,i}|^2+|h_t^{\tilde{\sigma},N,i}|^2+|h_t^{g,N,i}|^2 \big\}\mathrm{d}t \biggr].
		\end{equation*}
	\end{asn}
	
	\begin{rmk}
		Conditions (3) and (4) can be derived from the equation theory under suitable monotonicity conditions. We assume them here and discuss sufficient conditions for their validity at the end of this section.
	\end{rmk}
	
	\begin{thm}[Main propagation of chaos result]\label{Thm:04}
		Suppose that Assumption~\ref{Ass:FBJOC} holds. Then the aggregation terms of the solutions to the finite forward-backward system (\ref{Eq:FBJOC01}) and the graphon forward-backward system (\ref{Eq:FBJOC02}) satisfy
		\begin{gather*}
			\max_{i=1,\cdots,N}\|\upsilon^{N,i}-\bar{\varTheta}^{N,i}\|_{\mathcal{M}^2}^2\le K_{n,T,L,M,C}K_N^2,\\
			\lim_{N\to\infty}\max_{i=1,\cdots,N}\|\upsilon^{N,i}-\bar{\varTheta}^{N,i}\|_{\mathcal{M}^2}^2=0,
		\end{gather*}
		where the convergence rate $K_N$ and the block averages $\bar{\varTheta}^{N}$ of the graphon aggregation terms are defined by
		\begin{equation*}
			K_N:=\delta_N^G+\delta_N^0+\frac{1}{\sqrt{N}},\quad \bar{\varTheta}_t^{N,i}=(\bar{X}_t^{N,i},\bar{Y}_t^{N,i},\bar{Z}_t^{N,i},\bar{\tilde{Z}}_t^{N,i}):=N\int_{I^{N,i}}G\varTheta_t^u\lambda(\mathrm{d}u).
		\end{equation*}
	\end{thm}
	
	\subsection{Proof of propagation of chaos}
	
	Set
	\begin{gather*}
		\bar{G}^N(u,v):=\sum_{i=1}^N\mathbf{1}_{I^{N,i}}(u)N\int_{I^{N,i}}G(w,v)\lambda(\mathrm{d}w),\quad \bar{\varTheta}_t^{[N],u}:=\sum_{i=1}^N\bar{\varTheta}_t^{N,i}\mathbf{1}_{I^{N,i}}(u)=\bar{G}^N\varTheta_t^u.
	\end{gather*}
	
	\begin{prp}[Estimates for block averages]\label{Prp:FBJOC01}
		For any $u\in I$, we have
		\begin{gather}
			\|\bar{G}^N(u,\cdot)-G^{[N]}(u,\cdot)\|_1\le K_N,\label{Eq:FBJOC03}\\
			\max_{i=1,\cdots,N}N\int_{I^{N,i}}\|\bar{G}^N(u,\cdot)-G(u,\cdot)\|_1\lambda(\mathrm{d}u)\le 2K_N,\label{Eq:FBJOC04}\\
			\mathbb{E}\biggl[ \int_0^T|\bar{\varTheta}_t^{[N],u}-G\varTheta_t^u|^2\mathrm{d}t \biggr]\le K_{n,T,L,M}\|\bar{G}^N(u,\cdot)-G(u,\cdot)\|_1^2.\label{Eq:FBJOC05}
		\end{gather}
	\end{prp}
	
	\begin{proof}
		For (\ref{Eq:FBJOC03}), observe that, for any $i=1,\cdots,N$ and $u\in I^{N,i}$,
		\begin{equation*}
			\|\bar{G}^N(u,\cdot)-G^{[N]}(u,\cdot)\|_1\le N\int_{I^{N,i}}\|G(w,\cdot)-G^{[N]}(w,\cdot)\|_1\lambda(\mathrm{d}w)\le K_N.
		\end{equation*}
		
		Estimate (\ref{Eq:FBJOC04}) follows directly from the triangle inequality.
		
		For (\ref{Eq:FBJOC05}), we have
		\begin{equation*}\begin{aligned}
			&\mathbb{E}\biggl[ \int_0^T|\bar{\varTheta}_t^{[N],u}-G\varTheta_t^u|^2\mathrm{d}t \biggr]
             \le \|\bar{G}^N(u,\cdot)-G(u,\cdot)\|_1^2\sup_{u\in I}\mathbb{E}\biggl[ \int_0^T|\varTheta_t^u|^2\mathrm{d}t \biggr]\\
			&\le K_{n,T,L,M}\|\bar{G}^N(u,\cdot)-G(u,\cdot)\|_1^2.
		\end{aligned}\end{equation*}
	Thus the proof is complete.
    \end{proof}
	
	We construct the following two auxiliary systems:
	\begin{gather*}
		\begin{cases}
			\mathrm{d}\check{X}_t^{N,i}=b_t(\check{\varTheta}_t^{N,i},\bar{\varTheta}_t^{N,i})\mathrm{d}t
 +\sigma_t(\check{\varTheta}_t^{N,i},\bar{\varTheta}_t^{N,i})\mathrm{d}W_t^{N,i}
 +\tilde{\sigma}_t(\check{\varTheta}_t^{N,i},\bar{\varTheta}_t^{N,i})\mathrm{d}\tilde{W}_t,\\
			\mathrm{d}\check{Y}_t^{N,i}=g_t(\check{\varTheta}_t^{N,i},\bar{\varTheta}_t^{N,i})\mathrm{d}t
 +\check{Z}_t^{N,i}\mathrm{d}W_t^{N,i}+\check{\tilde{Z}}_t^{N,i}\mathrm{d}\tilde{W}_t,\\
			\check{X}_0^{N,i}=x_0^{N,i},\quad \check{Y}_T^{N,i}=l(\check{X}_T^{N,i}),
		\end{cases}\\
		\begin{cases}
			\mathrm{d}\hat{X}_t^u=b_t(\hat{\varTheta}_t^u,G\varTheta_t^u)\mathrm{d}t+\sigma_t(\hat{\varTheta}_t^u,G\varTheta_t^u)\mathrm{d}W_t^{N,i}
			 +\tilde{\sigma}_t(\hat{\varTheta}_t^u,G\varTheta_t^u)\mathrm{d}\tilde{W}_t,\quad u\in I^{N,i},\\
			\mathrm{d}\hat{Y}_t^u=g_t(\hat{\varTheta}_t^u,G\varTheta_t^u)\mathrm{d}t+\hat{Z}_t^u\mathrm{d}W_t^{N,i}+\hat{\tilde{Z}}_t^u\mathrm{d}\tilde{W}_t,\\
			\hat{X}_0^u=x_0^u,\quad \hat{Y}_T^u=l(\hat{X}_T^u),
		\end{cases}
	\end{gather*}
	where $\check{\varTheta}_t^{N,i}:=(\check{X}_t^{N,i},\check{Y}_t^{N,i},\check{Z}_t^{N,i},\check{\tilde{Z}}_t^{N,i})$ and $\hat{\varTheta}_t^u:=(\hat{X}_t^u,\hat{Y}_t^u,\hat{Z}_t^u,\hat{\tilde{Z}}_t^u)$.
	
	Set
	\begin{gather*}
		m_t^u:=\mathbb{E}[\varTheta_t^u|\tilde{\mathcal{F}}_T],\quad \check{m}_t^{N,i}:=\mathbb{E}[\check{\varTheta}_t^{N,i}|\tilde{\mathcal{F}}_T],\\
		\mathcal{T}_t^{1,N,i}:=\frac{1}{N}\sum_{j=1}^N g^{N,i,j}(\varTheta_t^{N,j}-\check{\varTheta}_t^{N,j}),\quad \mathcal{T}_t^{2,N,i}:=\frac{1}{N}\sum_{j=1}^N g^{N,i,j}(\check{\varTheta}_t^{N,j}-\check{m}_t^{N,j}),\\
		\mathcal{T}_t^{3,N,i}:=\frac{1}{N}\sum_{j=1}^N g^{N,i,j}\biggl( \check{m}_t^{N,j}-N\int_{I^{N,j}}m_t^u\lambda(\mathrm{d}u) \biggr),\\
		\mathcal{T}_t^{4,N,i}:=N\int_{I^{N,i}}(G^{[N]}-\bar{G}^N)m_t^u\lambda(\mathrm{d}u).
	\end{gather*}
	By these definitions, the difference between the finite aggregation terms and the block averages admits the decomposition
	\begin{equation*}
		\upsilon^{N,i}-\bar{\varTheta}^{N,i}=\mathcal{T}^{1,N,i}+\mathcal{T}^{2,N,i}+\mathcal{T}^{3,N,i}+\mathcal{T}^{4,N,i}.
	\end{equation*}
	We estimate these terms separately below.
	
	\begin{prp}\label{Prp:FBJOC02}
		The following estimates hold:
		\begin{gather*}
			\max_{i=1,\cdots,N}\mathbb{E}\biggl[ \sup_{0\le t\le T}\big\{ |\check{X}_t^{N,i}|^2+|\check{Y}_t^{N,i}|^2 \big\}+\int_0^T \big\{ |\check{Z}_t^{N,i}|^2+|\check{\tilde{Z}}_t^{N,i}|^2 \big\}\mathrm{d}t \biggr]\le K_{n,T,L,M},\\
			\max_{i=1,\cdots,N}\big\{\|\mathcal{T}^{1,N,i}\|_{\mathcal{M}^2}^2+\|\mathcal{T}^{2,N,i}\|_{\mathcal{M}^2}^2+\|\mathcal{T}^{3,N,i}\|_{\mathcal{M}^2}^2+\|\mathcal{T}^{4,N,i}\|_{\mathcal{M}^2}^2\big\}\le K_{n,T,L,M,C}K_N^2.
		\end{gather*}
	\end{prp}
	
	\begin{proof}
		Applying the classical FBSDE estimate for each fixed $i=1,\cdots,N$ and then taking the maximum over $i$ yields the $L^2$ estimate for the solutions.
		
		The estimate for the first term relies on those for the second through fourth terms. We therefore estimate the latter terms first and then return to the first term.
		
		\textbf{Estimate for the second term.}
		
		Write $\mathcal{T}_t^{2,N,i}=(\mathcal{T}_t^{2,X,N,i},\mathcal{T}_t^{2,Y,N,i},\mathcal{T}_t^{2,Z,N,i},\mathcal{T}_t^{2,\tilde{Z},N,i})$. Then
		\begin{equation*}
			\begin{cases}
				\mathrm{d}\mathcal{T}_t^{2,X,N,i}=\frac{1}{N}\sum_{j=1}^Ng^{N,i,j}\big( b_t(\check{\varTheta}_t^{N,j},\bar{\varTheta}_t^{N,j})-\mathbb{E}[b_t(\check{\varTheta}_t^{N,j},\bar{\varTheta}_t^{N,j})|\tilde{\mathcal{F}}_T] \big)\mathrm{d}t\\
				\qquad\qquad\qquad +\frac{1}{N}\sum_{j=1}^N g^{N,i,j}\sigma_t(\check{\varTheta}_t^{N,j},\bar{\varTheta}_t^{N,j})\mathrm{d}W_t^{N,j}\\
				\qquad\qquad\qquad +\frac{1}{N}\sum_{j=1}^N g^{N,i,j}\big( \tilde{\sigma}_t(\check{\varTheta}_t^{N,j},\bar{\varTheta}_t^{N,j})-\mathbb{E}[\tilde{\sigma}_t(\check{\varTheta}_t^{N,j},\bar{\varTheta}_t^{N,j})|\tilde{\mathcal{F}}_T] \big)\mathrm{d}\tilde{W}_t,\\
				\mathrm{d}\mathcal{T}_t^{2,Y,N,i}=\frac{1}{N}\sum_{j=1}^Ng^{N,i,j}\big( g_t(\check{\varTheta}_t^{N,j},\bar{\varTheta}_t^{N,j})-\mathbb{E}[g_t(\check{\varTheta}_t^{N,j},\bar{\varTheta}_t^{N,j})|\tilde{\mathcal{F}}_T] \big)\mathrm{d}t\\
				\qquad\qquad\qquad +\frac{1}{N}\sum_{j=1}^N g^{N,i,j}\check{Z}_t^{N,j}\mathrm{d}W_t^{N,j}+\mathcal{T}_t^{2,\tilde{Z},N,i}\mathrm{d}\tilde{W}_t,\\
				\mathcal{T}_0^{2,X,N,i}=0,\quad \mathcal{T}_T^{2,Y,N,i}=\frac{1}{N}\sum_{j=1}^N g^{N,i,j} \big(l(\check{X}_T^{N,j})-\mathbb{E}[l(\check{X}_T^{N,j})|\tilde{\mathcal{F}}_T]\big).
			\end{cases}
		\end{equation*}
		Since, for any $i\neq j$, $\check{\varTheta}_t^{N,i}$ and $\check{\varTheta}_t^{N,j}$ are conditionally independent given $\tilde{\mathcal{F}}_T$, we have, for $\varphi\in\{b,\tilde{\sigma},g\}$,
		\begin{multline*}
			\mathbb{E}\biggl[ \int_0^T \bigg| \frac{1}{N}\sum_{j=1}^N g^{N,i,j}\big( \varphi_t(\check{\varTheta}_t^{N,j},\bar{\varTheta}_t^{N,j})-\mathbb{E}[\varphi_t(\check{\varTheta}_t^{N,j},\bar{\varTheta}_t^{N,j})|\tilde{\mathcal{F}}_T] \big) \bigg|^2\mathrm{d}t \biggr]\\
			=\frac{1}{N^2}\sum_{j=1}^N (g^{N,i,j})^2\mathbb{E}\biggl[ \int_0^T \big| \varphi_t(\check{\varTheta}_t^{N,j},\bar{\varTheta}_t^{N,j})-\mathbb{E}[\varphi_t(\check{\varTheta}_t^{N,j},\bar{\varTheta}_t^{N,j})|\tilde{\mathcal{F}}_T] \big|^2\mathrm{d}t \biggr]\\
			\le \frac{1}{N}\max_{i=1,\cdots,N}\mathbb{E}\biggl[ \int_0^T \big| \varphi_t(\check{\varTheta}_t^{N,i},\bar{\varTheta}_t^{N,i})-\mathbb{E}[\varphi_t(\check{\varTheta}_t^{N,i},\bar{\varTheta}_t^{N,i})|\tilde{\mathcal{F}}_T] \big|^2\mathrm{d}t \biggr]\le K_{n,T,L,M}K_N^2,
		\end{multline*}
		\begin{equation*}
			\mathbb{E}\biggl[ \biggl| \frac{1}{N}\sum_{j=1}^Ng^{N,i,j} \big(l(\check{X}_T^{N,j})-\mathbb{E}[l(\check{X}_T^{N,j})|\tilde{\mathcal{F}}_T]\big) \biggr|^2 \biggr]\le K_{n,T,L,M}K_N^2.
		\end{equation*}
		The uniform estimate for the solutions gives
		\begin{equation*}
			\mathbb{E}\biggl[ \int_0^T\frac{1}{N^2}\sum_{j=1}^N(g^{N,i,j})^2|\sigma_t(\check{\varTheta}_t^{N,j},\bar{\varTheta}_t^{N,j})|^2\mathrm{d}t \biggr]\le K_{n,T,L,M}K_N^2.
		\end{equation*}
		By the classical FBSDE estimate,
		\begin{equation*}
			\mathbb{E}\biggl[ \sup_{0\le t\le T}\big\{ |\mathcal{T}_t^{2,X,N,i}|^2+|\mathcal{T}_t^{2,Y,N,i}|^2 \big\}+\int_0^T|\mathcal{T}_t^{2,\tilde{Z},N,i}|^2\mathrm{d}t \biggr]\le K_{n,T,L,M}K_N^2.
		\end{equation*}
		Similarly, conditional independence yields
		\begin{multline*}
			\mathbb{E}\biggl[ \int_0^T |\mathcal{T}_t^{2,Z,N,i}|^2\mathrm{d}t \biggr]=\frac{1}{N^2}\sum_{j=1}^N (g^{N,i,j})^2\mathbb{E}\biggl[ \int_0^T\big| \check{Z}_t^{N,j}-\mathbb{E}[\check{Z}_t^{N,j}|\tilde{\mathcal{F}}_T] \big|^2\mathrm{d}t \biggr]\le K_{n,T,L,M}K_N^2.
		\end{multline*}
		Combining these estimates gives
		\begin{equation*}
			\max_{i=1,\cdots,N}\|\mathcal{T}^{2,N,i}\|_{\mathcal{M}^2}^2\le K_{n,T,L,M}K_N^2.
		\end{equation*}
		
		\textbf{Estimate for the third term.}
		
		Let $u\in I^{N,i}$. By the classical FBSDE estimate,
		\begin{equation*}\begin{aligned}
			\|\check{\varTheta}^{N,i}-\hat{\varTheta}^u\|_{\mathcal{M}^2}^2&\le K_{n,T,L}\mathbb{E}\biggl[ |x_0^{N,i}-x_0^u|^2+\int_0^T |\bar{\varTheta}_t^{N,i}-G\varTheta_t^u|^2\mathrm{d}t \biggr]\\
			&\le K_{n,T,L,M}\big( |x_0^{N,i}-x_0^u|^2+\|\bar{G}^N(u,\cdot)-G(u,\cdot)\|_1^2 \big)\\
			&\le K_{n,T,L,M}\big( |x_0^{N,i}-x_0^u|+\|\bar{G}^N(u,\cdot)-G(u,\cdot)\|_1 \big)^2.
		\end{aligned}\end{equation*}
		\begin{equation*}\begin{aligned}
			&\biggl\| \check{m}^{N,i}-N\int_{I^{N,i}}m^u\lambda(\mathrm{d}u) \biggr\|_{\mathcal{M}^2}\\
			&\le N\int_{I^{N,i}}\| \check{m}^{N,i}-m^u \|_{\mathcal{M}^2}\lambda(\mathrm{d}u)\le N\int_{I^{N,i}}\|\check{\varTheta}^{N,i}-\hat{\varTheta}^u\|_{\mathcal{M}^2}\lambda(\mathrm{d}u)\\
			&\le K_{n,T,L,M}N\int_{I^{N,i}}\big\{ |x_0^{N,i}-x_0^u|+\|\bar{G}^N(u,\cdot)-G(u,\cdot)\|_1 \big\}\lambda(\mathrm{d}u)\le K_{n,T,L,M}K_N,
		\end{aligned}\end{equation*}
		\begin{equation*}
			\max_{i=1,\cdots,N}\|\mathcal{T}^{3,N,i}\|_{\mathcal{M}^2}^2\le \max_{i=1,\cdots,N}\biggl\| \check{m}^{N,i}-N\int_{I^{N,i}}m^u\lambda(\mathrm{d}u) \biggr\|_{\mathcal{M}^2}^2\le K_{n,T,L,M}K_N^2.
		\end{equation*}
		
		\textbf{Estimate for the fourth term.}
		\begin{multline*}
			\|\mathcal{T}^{4,N,i}\|_{\mathcal{M}^2}\le N\int_{I^{N,i}}\|(G^{[N]}-\bar{G}^N)m^u\|_{\mathcal{M}^2}\lambda(\mathrm{d}u)\\
			\le N\int_{I^{N,i}}\|G^{[N]}(u,\cdot)-\bar{G}^N(u,\cdot)\|_1\lambda(\mathrm{d}u)\cdot\sup_{u\in I}\|m^u\|_{\mathcal{M}^2}\le K_{n,T,L,M}K_N.
		\end{multline*}
		Consequently,
		\begin{equation*}
			\max_{i=1,\cdots,N}\|\mathcal{T}^{4,N,i}\|_{\mathcal{M}^2}^2\le K_{n,T,L,M}K_N^2.
		\end{equation*}
		
		\textbf{Estimate for the first term.}
		
		The stability estimate for the finite system gives
		\begin{equation*}
			\frac{1}{N}\sum_{i=1}^N\|\varTheta^{N,i}-\check{\varTheta}^{N,i}\|_{\mathcal{M}^2}^2\le \frac{C}{N}\sum_{i=1}^N\mathbb{E}\biggl[ \int_0^T |\check{\upsilon}_t^{N,i}-\bar{\varTheta}_t^{N,i}|^2\mathrm{d}t \biggr],
		\end{equation*}
		where
		\begin{equation*}
			\check{\upsilon}_t^{N,i}:=\frac{1}{N}\sum_{j=1}^Ng^{N,i,j}\check{\varTheta}_t^{N,j}.
		\end{equation*}
		By definition,
		\begin{equation*}
			\frac{1}{N}\sum_{i=1}^N\|\varTheta^{N,i}-\check{\varTheta}^{N,i}\|_{\mathcal{M}^2}^2\le C\max_{i=1,\cdots,N}\|\mathcal{T}^{2,N,i}+\mathcal{T}^{3,N,i}+\mathcal{T}^{4,N,i}\|_{\mathcal{M}^2}^2\le K_{n,T,L,M,C}K_N^2.
		\end{equation*}
		\begin{equation*}
			\max_{i=1,\cdots,N}\|\mathcal{T}^{1,N,i}\|_{\mathcal{M}^2}^2\le K_{n,T,L,M,C}K_N^2.\qedhere
		\end{equation*}
	\end{proof}
	
	\begin{proof}[Proof of Theorem~\ref{Thm:04}]
		The result follows from $\upsilon^N-\bar{\varTheta}^{N}=\mathcal{T}^{1,N}+\mathcal{T}^{2,N}+\mathcal{T}^{3,N}+\mathcal{T}^{4,N}$.
	\end{proof}
	
	\subsection{Sufficient conditions}
	
	This subsection provides sufficient conditions for Assumption~\ref{Ass:FBJOC}(3)(4) within the monotonicity framework.
	
	\begin{asn}\label{Ass:POC01}
		(1) For every positive integer $N$, the finite forward-backward system (\ref{Eq:FBJOC01}) admits a unique solution.
		
		(2) Assumptions~\ref{Ass:01}, \ref{Ass:02}, and \ref{Ass:03} hold. Moreover, $x_0\in L_{\mathcal{I}}^\infty(\mathbb{R}^n)$, $x_0^{N,i}\in\mathbb{R}^n$, $i=1,\cdots,N$, and $b,\sigma,\tilde{\sigma},g,l$ are deterministic functions independent of $u$.
		
		(3) For any fixed $q\in\mathbb{R}^{4n}$, define
		\begin{equation*}
			\mathcal{A}_t(\theta,q)=\begin{pmatrix}
				g_t(\theta,q) \\ b_t(\theta,q) \\ \sigma_t(\theta,q) \\ \tilde{\sigma}_t(\theta,q)
			\end{pmatrix}.
		\end{equation*}
		Let $L_q$ denote the uniform Lipschitz constant of $\mathcal{A}_t(\theta,q)$ with respect to $q$, and assume that $L_q<L$. There exists $K_M>L_q$ such that, for any $\theta_1=(x_1,y_1,z_1,\tilde{z}_1),\theta_2=(x_2,y_2,z_2,\tilde{z}_2)\in\mathbb{R}^{4n}$ and $t\in[0,T]$,
		\begin{gather*}
			(x_1-x_2)^\top\big( l(x_1)-l(x_2) \big)\ge 0,\\
			(\theta_1-\theta_2)^\top\big( \mathcal{A}_t(\theta_1,q)-\mathcal{A}_t(\theta_2,q) \big)\le -K_M|\theta_1-\theta_2|^2.
		\end{gather*}
	\end{asn}
	
	\begin{prp}
		Assumption~\ref{Ass:POC01} is a sufficient condition for Assumption~\ref{Ass:FBJOC}(3)(4).
	\end{prp}
	
	Set
	\begin{equation*}
		M_N=\max_{i=1,\cdots,N}|x_0^{N,i}|^2+\mathbb{E}\biggl[ \int_0^T\big\{ |b_t(\mathbf{0})|^2+|\sigma_t(\mathbf{0})|^2+|\tilde{\sigma}_t(\mathbf{0})|^2+|g_t(\mathbf{0})|^2 \big\}\mathrm{d}t+|l(\mathbf{0})|^2 \biggr].
	\end{equation*}
	
	\begin{proof}
		\textbf{Uniform boundedness estimates.}
		
		By Assumption~\ref{Ass:POC01}(1), the finite forward-backward system (\ref{Eq:FBJOC01}) admits a unique solution $\varTheta^{N}$. Let $\upsilon^N$ denote the corresponding finite aggregation terms. For any positive integer $N$ and $i=1,\cdots,N$, applying It\^o's formula to $X^{N,i\top}Y^{N,i}$ gives
		\begin{equation*}\begin{aligned}
			&\mathbb{E}[X_T^{N,i\top}l(\mathbf{0})+X_T^{N,i\top}(l(X_T^{N,i})-l(\mathbf{0}))-x_0^{N,i\top}Y_0^{N,i}]\\
            &=\mathbb{E}\biggl[ \int_0^T\varTheta_t^{N,i\top}\mathcal{A}_t(\mathbf{0},\upsilon_t^{N,i})\mathrm{d}t \biggr]
			+\mathbb{E}\biggl[ \int_0^T \varTheta_t^{N,i\top}\big(\mathcal{A}_t(\varTheta_t^{N,i},\upsilon_t^{N,i})
            -\mathcal{A}_t(\mathbf{0},\upsilon_t^{N,i})\big)\mathrm{d}t \biggr].
		\end{aligned}\end{equation*}
		By Assumption~\ref{Ass:POC01}(3),
		\begin{multline*}
			K_M\mathbb{E}\biggl[ \int_0^T|\varTheta_t^{N,i}|^2\mathrm{d}t \biggr]\le \mathbb{E}\biggl[ x_0^{N,i\top}Y_0^{N,i}-X_T^{N,i\top}l(\mathbf{0})+\int_0^T\varTheta_t^{N,i\top}\mathcal{A}_t(\mathbf{0},\upsilon_t^{N,i})\mathrm{d}t \biggr]\\
			\le L_q\max_{i=1,\cdots,N}\mathbb{E}\biggl[ \int_0^T|\varTheta_t^{N,i}|^2\mathrm{d}t \biggr]+\mathbb{E}\biggl[ x_0^{N,i\top}Y_0^{N,i}-X_T^{N,i\top}l(\mathbf{0})+\int_0^T\varTheta_t^{N,i\top}\mathcal{A}_t(\mathbf{0})\mathrm{d}t \biggr].
		\end{multline*}
		Since $K_M>L_q$, applying Young's inequality to the cross terms on the right-hand side shows that, for any $\varepsilon>0$, there exists a constant $K_{K_M,L_q,\varepsilon}$ such that
		\begin{equation*}
			\max_{i=1,\cdots,N}\mathbb{E}\biggl[ \int_0^T|\varTheta_t^{N,i}|^2\mathrm{d}t \biggr]\le \varepsilon\max_{i=1,\cdots,N}\|\varTheta^{N,i}\|_{\bar{\mathcal{M}}^2}^2+K_{K_M,L_q,\varepsilon}M_N.
		\end{equation*}
		
		Applying the classical SDE and BSDE estimates to the finite forward-backward system (\ref{Eq:FBJOC01}), we can bound the finite aggregation terms in the individual forward and backward equations and absorb their contributions using Gronwall's inequality. This gives
		\begin{equation*}\begin{aligned}
			&\max_{i=1,\cdots,N}\mathbb{E}\biggl[ \sup_{0\le t\le T}|X_t^{N,i}|^2 \biggr]\\
			&\qquad \le K_{n,T,L}M_N+K_{n,T,L}\max_{i=1,\cdots,N}\mathbb{E}\biggl[ \int_0^T \big\{ |Y_t^{N,i}|^2+|Z_t^{N,i,i}|^2+|\tilde{Z}_t^{N,i}|^2 \big\}\mathrm{d}t \biggr],\\
			&\max_{i=1,\cdots,N}\mathbb{E}\biggl[ \sup_{0\le t\le T}|Y_t^{N,i}|^2+\int_0^T\biggl(\sum_{j=1}^N |Z_t^{N,i,j}|^2+|\tilde{Z}_t^{N,i}|^2\biggr)\mathrm{d}t \biggr]\\
			&\qquad \le K_{n,T,L}M_N+K_{n,T,L}\max_{i=1,\cdots,N}\mathbb{E}\biggl[ \sup_{0\le t\le T}|X_t^{N,i}|^2 \biggr].
		\end{aligned}\end{equation*}
		Choosing a constant $\varepsilon$ depending only on $n,T,L$, with $\varepsilon$ sufficiently small, yields
		\begin{equation*}
			\max_{i=1,\cdots,N}\|\varTheta^{N,i}\|_{\mathcal{M}^2}^2\le K_{n,T,L,K_M,L_q}M_N.
		\end{equation*}
		
		For the limiting equation, the assumptions first ensure the existence and uniqueness of a solution, and the desired bound then follows from a similar a priori estimate.
		
		\textbf{Stability estimates.}
		
		Set $\varDelta\varTheta^u=\varTheta^{a_1,Q^1,u}-\varTheta^{a_2,Q^2,u}$, $\varDelta a^u=a_1^u-a_2^u$, and $\varDelta Q^u=Q^{1,u}-Q^{2,u}$.
		
		Taking the difference between the two systems and applying the classical SDE estimate gives
		\begin{equation*}
			\|\varDelta\varTheta\|_{\mathcal{M}^2}^2\le K_{n,T,L}\mathbb{E}\biggl[ |\varDelta a^u|^2+\int_0^T \big\{|\varDelta\varTheta_t^u|^2+|\varDelta Q_t^u|^2\big\}\mathrm{d}t \biggr].
		\end{equation*}
		Applying It\^o's formula to $\varDelta X_t^{u\top}\varDelta Y_t^u$ and using the monotonicity condition and the Lipschitz condition with respect to the aggregation terms, we obtain
		\begin{equation*}
			K_M\mathbb{E}\biggl[ \int_0^T|\varDelta\varTheta_t^u|^2\mathrm{d}t \biggr]\le \mathbb{E}[\varDelta a^{u\top}\varDelta Y_0^u]+L_q\mathbb{E}\biggl[ \int_0^T|\varDelta\varTheta_t^u|^2\mathrm{d}t \biggr]^{\frac{1}{2}}\mathbb{E}\biggl[ \int_0^T |\varDelta Q_t^u|^2\mathrm{d}t \biggr]^{\frac{1}{2}}.
		\end{equation*}
		By Young's inequality,
		\begin{equation*}\begin{aligned}
			&K_M\mathbb{E}\biggl[ \int_0^T|\varDelta\varTheta_t^u|^2\mathrm{d}t \biggr]\le \varepsilon\mathbb{E}[|\varDelta Y_0^2|]+C_\varepsilon|\varDelta a^{u}|^2\\
			&\qquad +\frac{K_M}{4}\mathbb{E}\biggl[ \int_0^T |\varDelta\varTheta_t^u|^2\mathrm{d}t \biggr]+\frac{L_q^2}{K_M}\mathbb{E}\biggl[ \int_0^T |\varDelta Q_t^u|^2\mathrm{d}t \biggr].
		\end{aligned}\end{equation*}
		Substituting this into the preceding estimate and choosing $\varepsilon$ sufficiently small, we obtain
		\begin{equation*}
			\|\varTheta^{a_1,Q^1,u}-\varTheta^{a_2,Q^2,u}\|_{\mathcal{M}^2}^2\le K_{n,T,L,K_M,L_q}\mathbb{E}\biggl[ |a_1^u-a_2^u|^2+\int_0^T|Q_t^{1,u}-Q_t^{2,u}|^2\mathrm{d}t \biggr].
		\end{equation*}
		
		\textbf{Stability estimate for the finite system.}
		
		Applying It\^o's formula to $\varDelta X_t^{N,i\top}\varDelta Y_t^{N,i}$ gives
		\begin{equation*}
			0\le -K_M\mathbb{E}\biggl[ \int_0^T |\varDelta\varTheta_t^{N,i}|^2\mathrm{d}t \biggr]+L_q\mathbb{E}\biggl[ \int_0^T|\varDelta\varTheta_t^{N,i}|^2\mathrm{d}t \biggr]^{\frac{1}{2}}\mathbb{E}\biggl[ \int_0^T\big\{|\varDelta\upsilon_t^{N,i}|^2+|h_t^{N,i}|^2\big\}\mathrm{d}t \biggr]^{\frac{1}{2}},
		\end{equation*}
		where $|h_t^{N,i}|^2=|h_t^{b,N,i}|^2+|h_t^{\sigma,N,i}|^2+|h_t^{\tilde{\sigma},N,i}|^2+|h_t^{g,N,i}|^2$. Applying Young's inequality again yields
		\begin{equation*}
			\mathbb{E}\biggl[ \int_0^T|\varDelta\varTheta_t^{N,i}|^2\mathrm{d}t \biggr]\le K_{n,T,L,K_M}\mathbb{E}\biggl[ \int_0^T \big\{|\varDelta\upsilon_t^{N,i}|^2+|h_t^{N,i}|^2\big\}\mathrm{d}t \biggr],
		\end{equation*}
		and the stability estimate for the finite system follows from the classical FBSDE estimate.
	\end{proof}
	
	\section{Applications to stochastic control problems}
	\label{Sec:05}
	
	As applications of the equation theory, this section considers LQ-GMFC and LQ-GMFG problems with common noise. We establish the existence and uniqueness of optimal controls and Nash equilibria, respectively, and examine the relationship between the graphon limits and the finite-player problems.
	
	\subsection{LQ-GMFC with common noise}
	
	We use a duality method to obtain a concise formulation of LQ-GMFC problems with a more general diffusion structure and common noise, extending the settings considered in \cite{caoProbabilisticAnalysisGraphon2025a,xuSocialOptimaLinear2024}.
	
	\begin{pbm}\label{Pbm:01}
		Subject to the state equation
		\begin{equation}\label{Eq:18}
			\begin{cases}
				\mathrm{d}X_t^u=(b_t^{0,u}+b_t^{1,u}X_t^u+b_t^2GX_t^u+b_t^{3,u}\alpha_t^u)\mathrm{d}t\\
				\qquad\qquad +(\sigma_t^{0,u}+\sigma_t^{1,u}X_t^{u}+\sigma_t^2GX_t^u+\sigma_t^{3,u}\alpha_t^u)\mathrm{d}W_t^u\\
				\qquad\qquad +(\tilde{\sigma}_t^{0,u}+\tilde{\sigma}_t^{1,u}X_t^u+\tilde{\sigma}_t^2GX_t^u+\tilde{\sigma}_t^{3,u}\alpha_t^u)\mathrm{d}\tilde{W}_t,\\
				X_0^u=x_0^u,
			\end{cases}
		\end{equation}
		and over the admissible control set $\mathcal{U}=\mathbb{H}_{\boxtimes^0}^2(\mathbb{R}^m)$, minimize the social cost functional
		\begin{equation}\label{Eq:20}
			J(\alpha)=\frac{1}{2}\mathbb{E}^\boxtimes\biggl[ \int_0^T\big\{ \|X_t\|_{Q_t^{1}}^2+X_t^\top Q_t^2GX_t+\|\alpha_t\|_{R_t}^2 \big\}\mathrm{d}t+\|X_T\|_{G^1}^2+X_T^\top G^2GX_T \biggr].
		\end{equation}
	\end{pbm}
	
	\begin{asn}\label{Ass:11}
		For $\varphi\in\{b,\sigma,\tilde{\sigma}\}$, assume that $\varphi^0\in\mathbb{H}_{\boxtimes^0}^2(\mathbb{R}^n)$, $\varphi^1\in\mathbb{H}_{\boxtimes^0}^\infty(\mathbb{R}^{n\times n})$, $\varphi^2\in L_{\tilde{\mathcal{F}}}^\infty(0,T;\mathbb{R}^{n\times n})$, $\varphi^3\in\mathbb{H}_{\boxtimes^0}^\infty(\mathbb{R}^{n\times m})$, $Q^1\in\mathbb{H}_{\boxtimes^0}^\infty(\mathcal{S}^{n}_+)$, $Q^2\in L_{\tilde{\mathcal{F}}}^\infty(0,T;\mathcal{S}_+^n)$, and $R\in\mathbb{H}_{\boxtimes^0}^\infty(\hat{\mathcal{S}}_+^m)$. Moreover, $R$ is continuous in $t$, $Q^1-Q^2\in\mathcal{S}_+^n,\;\mathrm{d}t\times P\text{-}a.e.$, $G^1\in L_{\boxtimes_T^0}^\infty(\mathcal{S}_+^n)$, $G^2\in L_{\tilde{\mathcal{F}}_T}^\infty(\mathcal{S}_+^n)$, and $G^1-G^2\in \mathcal{S}_+^n,\;P\text{-}a.s.$.
	\end{asn}
	
	\begin{prp}[Duality method]
		Suppose that Assumption~\ref{Ass:11} holds. For any $\alpha\in\mathcal{U}$, the state equation and the adjoint equation
		\begin{equation}\label{Eq:10}
			\begin{cases}
				\mathrm{d}Y_t^u=-(b_t^{1,u\top}Y_t^u+\sigma_t^{1,u\top}Z_t^u+\tilde{\sigma}_t^{1,u\top}\tilde{Z}_t^u+Q_t^{1,u}X_t^u\\
				\qquad\qquad +b_t^{2\top}GY_t^u+\sigma_t^{2\top}GZ_t^u+\tilde{\sigma}_t^{2\top}G\tilde{Z}_t^u+Q_t^2GX_t^u)\mathrm{d}t\\
				\qquad\qquad +Z_t^u\mathrm{d}W_t^u+\tilde{Z}_t^u\mathrm{d}\tilde{W}_t,\\
				Y_T^u=G^{1,u}X_T^u+G^2GX_T^u,
			\end{cases}
		\end{equation}
		admit a unique solution $(X,Y,Z,\tilde{Z})\in\mathcal{M}^2$. A control $\alpha^*\in\mathcal{U}$ is optimal for Problem~\ref{Pbm:01} if and only if $\alpha^*$ satisfies
		\begin{equation}\label{Eq:16}
			\alpha_t^{*u}=-(R_t^{u})^{-1}(b_t^{3,u\top}Y_t^u+\sigma_t^{3,u\top}Z_t^u+\tilde{\sigma}_t^{3,u\top}\tilde{Z}_t^u),\quad P\text{-}a.s..
		\end{equation}
	\end{prp}
	
	\begin{proof}
		By Propositions~\ref{Prp:01} and \ref{Prp:02}, the state equation and the adjoint equation admit a unique solution for any $\alpha\in\mathcal{U}$.
		
		Let $\alpha,\beta\in\mathcal{U}$, and consider the corresponding homogeneous system
		\begin{equation}\label{Eq:11}
			\begin{cases}
				\mathrm{d}X_t^{0,u}=(b_t^{1,u}X_t^{0,u}+b_t^2GX_t^{0,u}+b_t^{3,u}\beta_t^u)\mathrm{d}t\\
				\qquad\qquad +(\sigma_t^{1,u}X_t^{0,u}+\sigma_t^2GX_t^{0,u}+\sigma_t^{3,u}\beta_t^u)\mathrm{d}W_t^u\\
				\qquad\qquad +(\tilde{\sigma}_t^{1,u}X_t^{0,u}+\tilde{\sigma}_t^2GX_t^{0,u}+\tilde{\sigma}_t^{3,u}\beta_t^u)\mathrm{d}\tilde{W}_t,\\
				\mathrm{d}Y_t^{0,u}=-(b_t^{1,u\top}Y_t^{0,u}+\sigma_t^{1,u\top}Z_t^{0,u}+\tilde{\sigma}_t^{1,u\top}\tilde{Z}_t^{0,u}+Q_t^{1,u}X_t^{0,u}\\
				\qquad\qquad +b_t^{2\top}GY_t^{0,u}+\sigma_t^{2\top}GZ_t^{0,u}+\tilde{\sigma}_t^{2\top}G\tilde{Z}_t^{0,u}+Q_t^2GX_t^{0,u})\mathrm{d}t\\
				\qquad\qquad +Z_t^{0,u}\mathrm{d}W_t^u+\tilde{Z}_t^{0,u}\mathrm{d}\tilde{W}_t,\\
				X_0^{0,u}=0,\quad Y_T^{0,u}=G^{1,u}X_T^{0,u}+G^2GX_T^{0,u}.
			\end{cases}
		\end{equation}
		Let $\varTheta,\varTheta^0$ denote the solutions to the forward-backward systems (\ref{Eq:10}) and (\ref{Eq:11}) under the controls $\alpha$ and $\beta$, respectively. Then, under the controls $\alpha,\alpha+\varepsilon\beta$, the corresponding state and adjoint variables are $\varTheta,\varTheta+\varepsilon\varTheta^0$, respectively.
		
		For any $u$,
		\begin{equation*}
			J(\alpha+\varepsilon\beta)-J(\alpha)=\frac{1}{2}\varepsilon^2\mathcal{J}^{1}+\varepsilon\mathcal{J}^{2},
		\end{equation*}
		where
		\begin{equation*}\begin{aligned}
			\mathcal{J}^{1}&:=\mathbb{E}^{\boxtimes}\biggl[ \int_0^T\big\{ \|X_t^0\|_{Q_t^1}^2+X_t^{0\top}Q_t^2GX_t^0+\|\beta_t^0\|_{R_t}^2 \big\}\mathrm{d}t+\|X_T^0\|_{G^1}^2+X_T^{0\top}G^2GX_T^0 \biggr]\ge 0,\\
				\mathcal{J}^{2}&:=\mathbb{E}^\boxtimes\biggl[ \int_0^T\big\{ X_t^{0\top}Q_t^1X_t+X_t^{0\top}Q_t^2GX_t+\beta_t^{0\top}R_t\alpha_t \big\}\mathrm{d}t
			 +X_T^{0\top}G^1X_T+X_T^{0\top}G^2GX_T \biggr].
		\end{aligned}\end{equation*}

		A control $\alpha\in\mathcal{U}$ is optimal if and only if $\mathcal{J}^2=0$ for every $\beta\in\mathcal{U}$.
		
		Applying It\^o's formula to $X_t^{0,u\top}Y_t^u$ yields
		\begin{equation}\label{Eq:06}\begin{aligned}
			&\mathbb{E}[X_T^{0,u\top}G^{1,u}X_T^u+X_T^{0,u\top}G^2GX_T^u]\\
            &=-\mathbb{E}\biggl[ \int_0^T\big\{X_t^{0,u\top}Q_t^{1,u}X_t^u+X_t^{0,u\top}Q_t^2GX_t^u\big\}\mathrm{d}t \biggr]\\
			&\quad +\mathbb{E}\biggl[\int_0^T\big\{GX_t^{0,u\top}(b_t^{2\top}Y_t^u+\sigma_t^{2\top}Z_t^u+\tilde{\sigma}_t^{2\top}\tilde{Z}_t^u)\\
            &\qquad\qquad -X_t^{0,u\top}(b_t^{2\top}GY_t^u+\sigma_t^{2\top}GZ_t^u+\tilde{\sigma}_t^{2\top}G\tilde{Z}_t^u)\big\} \biggr]\\
			&\quad +\mathbb{E}\biggl[ \int_0^T\beta_t^{u\top}(b_t^{3,u\top}Y_t^u+\sigma_t^{3,u\top}Z_t^u+\tilde{\sigma}_t^{3,u\top}\tilde{Z}_t^u) \biggr].
		\end{aligned}\end{equation}
		
		By the symmetry of $G$ and an exchange of the order of integration,
		\begin{equation*}\begin{aligned}
			&\int_I GX_t^{0,u\top}b_t^{2\top}Y_t^u\lambda(\mathrm{d}u)=\int_I\int_I G(u,v)X_t^{0,v\top}\lambda(\mathrm{d}v)b_t^{2\top}Y_t^u\lambda(\mathrm{d}u)\\
			&=\int_I X_t^{0,v\top}b_t^{2\top}\int_I G(v,u)Y_t^u\lambda(\mathrm{d}u)\lambda(\mathrm{d}v)=\int_I X_t^{0,v\top}b_t^{2\top}GY_t^v\lambda(\mathrm{d}v).
		\end{aligned}\end{equation*}
		Integrating (\ref{Eq:06}) with respect to $u\in I$ gives
		\begin{equation*}
			\mathcal{J}^2=\mathbb{E}^\boxtimes\biggl[ \int_0^T \beta_t^\top(R_t\alpha_t+b_t^{3\top}Y_t+\sigma_t^{3\top}Z_t+\tilde{\sigma}_t^{3\top}\tilde{Z}_t)\mathrm{d}t \biggr].
		\end{equation*}
		Therefore, $\alpha^*\in\mathcal{U}$ is optimal if and only if (\ref{Eq:16}) holds.
	\end{proof}
	
	Substituting the optimal control (\ref{Eq:16}) into the Hamiltonian system (\ref{Eq:18}), (\ref{Eq:10}) yields a linear graphon-aggregated FBSDE. The corresponding random matrix in Theorem~\ref{Thm:03} is
	\begin{multline*}
		\mathcal{A}_t^u+\lambda\mathcal{B}_t=\\
		\begin{pmatrix}
			-Q_t^{1,u}-\lambda Q_t^2 & -b_t^{1,u\top}-\lambda b_t^{2\top} & -\sigma_t^{1,u\top}-\lambda\sigma_t^{2\top} & -\tilde{\sigma}_t^{1,u\top}-\lambda\tilde{\sigma}_t^{2\top} \\
			b_t^{1,u}+\lambda b_t^2 & -b_t^{3,u}(R_t^u)^{-1}b_t^{3,u\top} & -b_t^{3,u}(R_t^u)^{-1}\sigma_t^{3,u\top} & -b_t^{3,u}(R_t^u)^{-1}\tilde{\sigma}_t^{3,u\top} \\
			\sigma_t^{1,u}+\lambda\sigma_t^2 & -\sigma_t^{3,u}(R_t^u)^{-1}b_t^{3,u\top} & -\sigma_t^{3,u}(R_t^u)^{-1}\sigma_t^{3,u\top} & -\sigma_t^{3,u}(R_t^u)^{-1}\tilde{\sigma}_t^{3,u\top} \\
			\tilde{\sigma}_t^{1,u}+\lambda\tilde{\sigma}_t^2 & -\tilde{\sigma}_t^{3,u}(R_t^u)^{-1}b_t^{3,u\top} & -\tilde{\sigma}_t^{3,u}(R_t^u)^{-1}\sigma_t^{3,u\top} & -\tilde{\sigma}_t^{3,u}(R_t^u)^{-1}\tilde{\sigma}_t^{3,u\top}
		\end{pmatrix}.
	\end{multline*}
	
	The general case follows from Theorem~\ref{Thm:02}. Here, we provide a direct matrix criterion for the case in which the coefficients are independent of $u$.
	
	\begin{thm}
		Suppose that Assumption~\ref{Ass:11} holds and that the coefficients of the linear terms in the state equation and the coefficients of the cost functional are independent of $u$. Then the Hamiltonian system (\ref{Eq:18}), (\ref{Eq:10}), (\ref{Eq:16}) admits a unique solution, and Problem~\ref{Pbm:01} admits a unique optimal control given by (\ref{Eq:16}).
	\end{thm}
	
	\begin{proof}
		When the coefficients are independent of $u$, set
		\begin{gather*}
			(B,D,\tilde{D})=(b_t^{3\top},\sigma_t^{3\top},\tilde{\sigma}_t^{3\top}),\\
			(\bar{b}^{(1)},\bar{b}^{(2)},\bar{\sigma}^{(1)},\bar{\sigma}^{(2)},\bar{\tilde{\sigma}}^{(1)},\bar{\tilde{\sigma}}^{(2)})=(-b_t^{3}R_t^{-1},0,-\sigma_t^3R_t^{-1},0,-\tilde{\sigma}_t^3R_t^{-1},0),\quad K_M\le R^{-1},
		\end{gather*}
		where $K_M\le R^{-1}$ means that $R_t^{-1}-K_MI_m\in\mathcal{S}_+^n$ for every $t\in[0,T]$. It can be verified that, for any $\theta\in\mathbb{R}^{4n}$,
		\begin{equation*}\begin{aligned}
				\theta^\top(\mathcal{A}_t^u+\lambda\mathcal{B}_t)\theta&=-x^\top(Q_t^1+\lambda Q_t^2)x\\
				&\quad -(b_t^{3\top}y+\sigma_t^{3\top}z+\tilde{\sigma}_t^{3\top}\tilde{z})^\top R_t^{-1}(b_t^{3\top}y+\sigma_t^{3\top}z+\tilde{\sigma}_t^{3\top}\tilde{z})\\
				&\le -K_M|b_t^{3\top}y+\sigma_t^{3\top}z+\tilde{\sigma}_t^{3\top}\tilde{z}|^2,\quad \mathrm{d}t\times P\text{-}a.e.,\\
                x^\top(G^1+\lambda G^2)x&\ge 0,\quad P\text{-}a.s..
		\end{aligned}\end{equation*}
		Thus, Assumption~\ref{Ass:09}(5) holds. The existence and uniqueness of the optimal control then follow from Theorem~\ref{Thm:03}.
	\end{proof}
	
	Suppose that all coefficients of the equation are independent of $u$ and that $G^2=0$ in the cost functional. We now examine the relationship with finite-player cooperative network games.
	
	\begin{pbm}\label{Pbm:03}
		Consider a cooperative network game with $N$ players whose states satisfy
		\begin{equation}\label{Eq:40}
			\begin{cases}
				\mathrm{d}X_t^{N,i}=(b_t^0+b_t^1X_t^{N,i}+b_t^2\upsilon_t^{X,N,i}+b_t^3\alpha_t^{N,i})\mathrm{d}t\\
				\qquad\qquad +(\sigma_t^0+\sigma_t^1X_t^{N,i}+\sigma_t^2\upsilon_t^{X,N,i}+\sigma_t^3\alpha_t^{N,i})\mathrm{d}W_t^{N,i}\\
				\qquad\qquad +(\tilde{\sigma}_t^0+\tilde{\sigma}_t^1X_t^{N,i}+\tilde{\sigma}_t^2\upsilon_t^{X,N,i}+\tilde{\sigma}_t^3\alpha_t^{N,i})\mathrm{d}\tilde{W}_t,\\
				X_0^{N,i}=x_0^{N,i},
			\end{cases}
		\end{equation}
		where $g^{N,i,j}$ denotes the interaction weight between players $i$ and $j$, with $g^{N,i,j}=g^{N,j,i}$. The finite aggregation terms are defined by
		\begin{equation*}
			\upsilon_t^{X,N,i}:=\frac{1}{N}\sum_{j=1}^N g^{N,i,j}X_t^{N,j}.
		\end{equation*}
		Let $\mathcal{F}^N=\{\mathcal{F}^N_t\}_{0\le t\le T}$ denote the natural filtration generated by all Brownian motions, augmented by all $P$-null sets. Over the centralized admissible control set $\mathcal{U}_c:=\{\alpha^N:\alpha^{N,i}\in L_{\mathcal{F}^N}^2(0,T;\mathbb{R}^m),i=1,\cdots,N\}$, minimize the cost functional
		\begin{equation}
			J(\alpha^N):=\frac{1}{2N}\sum_{i=1}^N\mathbb{E}\biggl[ \int_0^T\big\{ \|X_t^{N,i}\|_{Q_t^1}^2+X_t^{N,i\top}Q_t^2\upsilon_t^{X,N,i}+\|\alpha_t^{N,i}\|_{R_t}^2 \big\}\mathrm{d}t+\|X_T^{N,i}\|_{G^1}^2 \biggr].
		\end{equation}
	\end{pbm}
	
	Let $\mathcal{F}^{N,i}=\{\mathcal{F}_t^{N,i}\}_{0\le t\le T}$ denote the natural filtration generated by the Brownian motions $W^{N,i}$ and $\tilde{W}$, augmented by all $P$-null sets. Define the decentralized admissible control set by $\mathcal{U}_d:=\{\alpha^N:\alpha^{N,i}\in L_{\mathcal{F}^{N,i}}^2(0,T;\mathbb{R}^m),i=1,\cdots,N\}$.
	
	Using a duality argument analogous to that for the limiting problem and the symmetry condition $g^{N,i,j}=g^{N,j,i}$, we obtain the following characterization of the centralized optimal control for the finite $N$-player problem.
	
	\begin{prp}
		The centralized optimal control for the finite cooperative network game in Problem~\ref{Pbm:03} is characterized by the following system:
		\begin{equation}\label{Eq:41}
			\begin{cases}
				\mathrm{d}X_t^{*N,i}=(b_t^0+b_t^1X_t^{*N,i}+b_t^2\upsilon_t^{*X,N,i}+b_t^3\alpha_t^{*N,i})\mathrm{d}t\\
				\qquad\qquad +(\sigma_t^0+\sigma_t^1X_t^{*N,i}+\sigma_t^2\upsilon_t^{*X,N,i}+\sigma_t^3\alpha_t^{*N,i})\mathrm{d}W_t^{N,i}\\
				\qquad\qquad +(\tilde{\sigma}_t^0+\tilde{\sigma}_t^1X_t^{*N,i}+\tilde{\sigma}_t^2\upsilon_t^{*X,N,i}+\tilde{\sigma}_t^3\alpha_t^{*N,i})\mathrm{d}\tilde{W}_t,\\
				\mathrm{d}Y_t^{*N,i}=-(b_t^{1\top}Y_t^{*N,i}+\sigma_t^{1\top}Z_t^{*N,i,i}+\tilde{\sigma}_t^{1\top}\tilde{Z}_t^{*N,i}+Q_t^1X_t^{*N,i}\\
				\qquad\qquad +b_t^{2\top}\upsilon_t^{*Y,N,i}+\sigma_t^{2\top}\upsilon_t^{*Z,N,i}+\tilde{\sigma}_t^{2\top}\upsilon_t^{*\tilde{Z},N,i}+Q_t^2\upsilon_t^{*X,N,i})\mathrm{d}t\\
				\qquad\qquad +\sum_{j=1}^N Z_t^{*N,i,j}\mathrm{d}W_t^{N,j}+\tilde{Z}_t^{*N,i}\mathrm{d}\tilde{W}_t,\\
				X_0^{*N,i}=x_0^{N,i},\quad Y_T^{*N,i}=G^1X_T^{*N,i},\\
				\alpha_t^{*N,i}=-R_t^{-1}(b_t^{3\top}Y_t^{*N,i}+\sigma_t^{3\top}Z_t^{*N,i,i}+\tilde{\sigma}_t^{3\top}\tilde{Z}_t^{*N,i}),
			\end{cases}
		\end{equation}
		where
		\begin{equation*}
			(\upsilon_t^{*Y,N,i},\upsilon_t^{*Z,N,i},\upsilon_t^{*\tilde{Z},N,i}):=\frac{1}{N}\sum_{j=1}^Ng^{N,i,j}(Y_t^{*N,j},Z_t^{*N,j,j},\tilde{Z}_t^{*N,j}).
		\end{equation*}
	\end{prp}
	
	Denote the optimal state and adjoint variables and the corresponding aggregation terms for the finite network game in Problem~\ref{Pbm:03} by $\varTheta^{*N,i}=(X^{*N,i},Y^{*N,i},Z^{*N,i,i},\tilde{Z}^{*N,i})$ and $\upsilon^{*N,i}=(\upsilon^{*X,N,i},\upsilon^{*Y,N,i},\upsilon^{*Z,N,i},\upsilon^{*\tilde{Z},N,i})$, respectively.
	
	\begin{prp}\label{Prp:5.1}
		Suppose that the finite Hamiltonian system (\ref{Eq:41}) and the limiting Hamiltonian system (\ref{Eq:18}), (\ref{Eq:10}), (\ref{Eq:16}) satisfy Assumption~\ref{Ass:FBJOC}. Let $\varTheta^*$ denote the state and adjoint variables of the limiting system under the optimal control $\alpha^*$. Then there exists a constant $K$, independent of $N$, such that
		\begin{equation}\label{Eq:43}
			\max_{i=1,\cdots,N}\|\upsilon^{*N,i}-\bar{\varTheta}^{*N,i}\|_{\mathcal{M}^2}^2\le KK_N^2,
		\end{equation}
		where
		\begin{equation*}
			\bar{\varTheta}_t^{*N,i}=(\bar{\varTheta}^{*X,N,i},\bar{\varTheta}^{*Y,N,i},\bar{\varTheta}^{*Z,N,i},\bar{\varTheta}^{*\tilde{Z},N,i}):=N\int_{I^{N,i}}G\varTheta_t^{*u}\lambda(\mathrm{d}u).
		\end{equation*}
	\end{prp}
	
	Let $\check{\varTheta}^{N,i}=(\check{X}^{N,i},\check{Y}^{N,i},\check{Z}^{N,i},\check{\tilde{Z}}^{N,i})$ be the solution to the following auxiliary system:
	\begin{equation}\label{Eq:45}
		\begin{cases}
			\mathrm{d}\check{X}_t^{N,i}=(b_t^0+b_t^1\check{X}_t^{N,i}+b_t^2\bar{\varTheta}_t^{*X,N,i}+b_t^3\check{\alpha}_t^{N,i})\mathrm{d}t\\
			\qquad\qquad +(\sigma_t^0+\sigma_t^1\check{X}_t^{N,i}+\sigma_t^2\bar{\varTheta}_t^{*X,N,i}+\sigma_t^3\check{\alpha}_t^{N,i})\mathrm{d}W_t^{N,i}\\
			\qquad\qquad +(\tilde{\sigma}_t^0+\tilde{\sigma}_t^1\check{X}_t^{N,i}+\tilde{\sigma}_t^2\bar{\varTheta}_t^{*X,N,i}+\tilde{\sigma}_t^3\check{\alpha}_t^{N,i})\mathrm{d}\tilde{W}_t,\\
			\mathrm{d}\check{Y}_t^{N,i}=-(b_t^{1\top}\check{Y}_t^{N,i}+\sigma_t^{1\top}\check{Z}_t^{N,i,i}+\tilde{\sigma}_t^{1\top}\check{\tilde{Z}}_t^{N,i}+Q_t^1\check{X}_t^{N,i}\\
			\qquad\qquad +b_t^{2\top}\bar{\varTheta}_t^{*Y,N,i}+\sigma_t^{2\top}\bar{\varTheta}_t^{*Z,N,i}+\tilde{\sigma}_t^{2\top}\bar{\varTheta}_t^{*\tilde{Z},N,i}+Q_t^2\bar{\varTheta}_t^{*X,N,i})\mathrm{d}t\\
			\qquad\qquad +\check{Z}_t^{N,i}\mathrm{d}W_t^{N,i}+\check{\tilde{Z}}_t^{N,i}\mathrm{d}\tilde{W}_t,\\
			\check{X}_0^{N,i}=x_0^{N,i},\quad \check{Y}_T^{N,i}=G^1\check{X}_T^{N,i},\\
			\check{\alpha}_t^{N,i}=-R_t^{-1}(b_t^{3\top}\check{Y}_t^{N,i}+\sigma_t^{3\top}\check{Z}_t^{N,i}+\tilde{\sigma}_t^{3\top}\check{\tilde{Z}}_t^{N,i}).
		\end{cases}
	\end{equation}
	Then $\check{\alpha}^N=(\check{\alpha}^{N,1},\cdots,\check{\alpha}^{N,N})\in\mathcal{U}_d$. We show below that $\check{\alpha}^N$ is a decentralized approximately optimal control for Problem~\ref{Pbm:03}. By the stability estimate for the solutions and Proposition~\ref{Prp:5.1},
	\begin{equation}\label{Eq:44}
		\max_{i=1,\cdots,N}\biggl\{ \|\check{\varTheta}^{N,i}-\varTheta^{*N,i}\|_{\mathcal{M}^2}^2+\mathbb{E}\biggl[ \int_0^T|\check{\alpha}_t^{N,i}-\alpha_t^{*N,i}|^2\mathrm{d}t \biggr] \biggr\}\le KK_N^2.
	\end{equation}
	Set
	\begin{equation*}
		\check{J}(\check{\alpha}^N):=\frac{1}{2N}\sum_{i=1}^N\mathbb{E}\biggl[ \int_0^T\big\{ \|\check{X}_t^{N,i}\|_{Q_t^1}^2+\check{X}_t^{N,i\top}Q_t^2\bar{\varTheta}_t^{X,N,i}+\|\check{\alpha}_t^{N,i}\|_{R_t}^2 \big\}\mathrm{d}t+\|\check{X}_T^{N,i}\|_{G^1}^2 \biggr].
	\end{equation*}
	By the quadratic structure of the cost functional and estimates (\ref{Eq:43}) and (\ref{Eq:44}), for any $\beta^N\in\mathcal{U}_c$,
	\begin{equation*}
		J(\beta^N)\ge J(\alpha^N)\ge \check{J}(\check{\alpha}^N)-O(K_N)\ge J(\check{\alpha}^N)-O(K_N).
	\end{equation*}
	Therefore, for sufficiently large $N$, $\check{\alpha}^N$ is a decentralized approximately optimal control for the finite cooperative network game in Problem~\ref{Pbm:03}.
	
	\subsection{LQ-GMFG with common noise}
	
	This subsection establishes the existence and uniqueness of Nash equilibria for general limiting LQ-GMFG problems with common noise and examines the relationship between the graphon limits and the finite network games.
	
	\begin{pbm}\label{Pbm:02}
		Subject to the state equation
		\begin{equation}\label{Eq:19}
			\begin{cases}
				\mathrm{d}X_t^u=(b_t^{0,u}+b_t^{1}X_t^u+b_t^2GX_t^u+b_t^{3}\alpha_t^u)\mathrm{d}t\\
				\qquad\qquad +(\sigma_t^{0,u}+\sigma_t^{1}X_t^{u}+\sigma_t^2GX_t^u+\sigma_t^{3}\alpha_t^u)\mathrm{d}W_t^u\\
				\qquad\qquad +(\tilde{\sigma}_t^{0,u}+\tilde{\sigma}_t^{1}X_t^u+\tilde{\sigma}_t^2GX_t^u+\tilde{\sigma}_t^{3}\alpha_t^u)\mathrm{d}\tilde{W}_t,\\
				X_0^u=x_0^u,
			\end{cases}
		\end{equation}
		and with the admissible strategy profiles $\mathcal{U}=\mathbb{H}_{\boxtimes^0}^2(\mathbb{R}^m)$, each player $u\in I$ minimizes its own cost functional
		\begin{equation}
			J^u(\alpha^u)=\frac{1}{2}\mathbb{E}\biggl[ \int_0^T \big\{ \|X_t^u\|_{Q_t}^2+\|\alpha_t^u\|_{R_t}^2 \big\}\mathrm{d}t+\|X_T^u\|_{G^1}^2 \biggr].
		\end{equation}
	\end{pbm}
	
	\begin{asn}[Standard linear-quadratic structure]\label{Ass:12}
		For any $\varphi\in\{b,\sigma,\tilde{\sigma}\}$, the random coefficients satisfy $\varphi^0\in\mathbb{H}_{\boxtimes^0}^2(\mathbb{R}^n)$, $\varphi^1,\varphi^2\in L_{\tilde{\mathcal{F}}}^\infty(\mathbb{R}^{n\times n})$, $\varphi^3\in L_{\tilde{\mathcal{F}}}^\infty(\mathbb{R}^{n\times m})$, $Q\in L_{\tilde{\mathcal{F}}}^\infty(\hat{\mathcal{S}}_+^n)$, and $R\in L_{\tilde{\mathcal{F}}}^\infty(\hat{\mathcal{S}}_+^m)$, where $Q,R$ are continuous in $t$.
	\end{asn}
	
	We study Problem~\ref{Pbm:02} using a fixed-point method. We first consider the optimal control problem under a fixed flow $\mathcal{G}\in\bar{\mathbb{H}}_{\boxtimes^0}^{\infty,2}(\mathbb{R}^{n})$.
	
	\begin{thm}[Hamiltonian system characterization]
		Suppose that Assumption~\ref{Ass:12} holds. Under any fixed flow $\mathcal{G}\in\bar{\mathbb{H}}_{\boxtimes^0}^{\infty,2}(\mathbb{R}^n)$ and for any admissible control $\alpha\in\mathcal{U}$, the Hamiltonian system
		\begin{equation}\label{Eq:04}
			\begin{cases}
				\mathrm{d}X_t^u=(b_t^{0,u}+b_t^{1}X_t^u+b_t^2\mathcal{G}_t^u+b_t^{3}\alpha_t^u)\mathrm{d}t+(\sigma_t^{0,u}+\sigma_t^{1}X_t^{u}+\sigma_t^2\mathcal{G}_t^u+\sigma_t^{3}\alpha_t^u)\mathrm{d}W_t^u\\
				\qquad\qquad +(\tilde{\sigma}_t^{0,u}+\tilde{\sigma}_t^{1}X_t^u+\tilde{\sigma}_t^2\mathcal{G}_t^u+\tilde{\sigma}_t^{3}\alpha_t^u)\mathrm{d}\tilde{W}_t,\\
				\mathrm{d}p_t^u=-(b_t^{1\top}p_t^u+\sigma_t^{1\top}q_t^u+\tilde{\sigma}_t^{1\top}\tilde{q}_t^u+Q_tX_t^u)\mathrm{d}t+q_t^u\mathrm{d}W_t^u+\tilde{q}_t^u\mathrm{d}\tilde{W}_t,\\
				X_0^u=x_0^u,\quad p_T^u=G^1X_T^u,
			\end{cases}
		\end{equation}
		admits a unique solution $\varTheta=(X,p,q,\tilde{q})\in\mathcal{M}^2$. If the problem admits a Nash equilibrium $\alpha^*$, then $\alpha^*$ satisfies
		\begin{equation}\label{Eq:21}
			\alpha_t^{*u}=-R_t^{-1}(b_t^{3\top}p_t^{*u}+\sigma_t^{3\top}q_t^{*u}+\tilde{\sigma}_t^{3\top}\tilde{q}_t^{*u}),\quad P\text{-}a.s.,
		\end{equation}
		where $\varTheta^*=(X^*,p^*,q^*,\tilde{q}^*)$ is the solution to the Hamiltonian system (\ref{Eq:04}) under the Nash equilibrium $\alpha^*$.
	\end{thm}
	
	\begin{proof}
		By Propositions~\ref{Prp:01} and \ref{Prp:02}, the state equation and the adjoint equation admit a unique solution for any $\alpha\in\mathcal{U}$.
		
		Let $\alpha,\beta\in\mathcal{U}$, and consider the corresponding homogeneous forward-backward system
		\begin{equation}\label{Eq:05}
			\begin{cases}
				\mathrm{d}X_t^{0,u}=(b_t^1X_t^{0,u}+b_t^3\beta_t^u)\mathrm{d}t+(\sigma_t^1X_t^{0,u}+\sigma_t^3\beta_t^u)\mathrm{d}W_t^u+(\tilde{\sigma}_t^1X_t^{0,u}+\tilde{\sigma}_t^3\beta_t^u)\mathrm{d}\tilde{W}_t,\\
				\mathrm{d}p_t^{0,u}=-(b_t^{1\top}p_t^{0,u}+\sigma_t^{1\top}q_t^{0,u}+\tilde{\sigma}_t^{1\top}\tilde{q}_t^{0,u}+Q_tX_t^{0,u})\mathrm{d}t+q_t^{0,u}\mathrm{d}W_t^u+\tilde{q}_t^{0,u}\mathrm{d}\tilde{W}_t,\\
				X_0^{0,u}=0,\quad p_T^{0,u}=G^1X_T^{0,u}.
			\end{cases}
		\end{equation}
		Let $\varTheta,\varTheta^0$ denote the solutions to the forward-backward systems (\ref{Eq:04}) and (\ref{Eq:05}) under the controls $\alpha$ and $\beta$, respectively. Then, under the controls $\alpha,\alpha+\varepsilon\beta$, the corresponding state and adjoint variables are $\varTheta,\varTheta+\varepsilon\varTheta^0$, respectively.
		
		For any $u$,
		\begin{equation*}
			J^u(\alpha^u+\varepsilon\beta^u)-J^u(\alpha^u)=\frac{1}{2}\varepsilon^2\mathcal{J}^{1,u}+\varepsilon\mathcal{J}^{2,u},
		\end{equation*}
		where
		\begin{gather*}
			\mathcal{J}^{1,u}=\mathbb{E}\biggl[ \int_0^T\big\{ \|X_t^{0,u}\|_{Q_t}^2+\|\beta_t^u\|_{R_t}^2 \big\}\mathrm{d}t+\|X_T^{0,u}\|_{G^1}^2 \biggr]>0,\\
			\mathcal{J}^{2,u}=\mathbb{E}\biggl[ \int_0^T\big\{ X_t^{0,u\top}Q_tX_t^{u}+\beta_t^{u\top}R_t\alpha_t^u \big\}\mathrm{d}t+X_T^{0,u\top}G^1X_T^{u} \biggr].
		\end{gather*}
		
		Applying It\^o's formula to $X_t^{0,u\top}p_t^u$ gives
		\begin{equation*}
			\mathbb{E}[X_T^{0,u\top}G^1X_T^u]=\mathbb{E}\biggl[ \int_0^T\beta_t^\top(b_t^{3\top}p_t+\sigma_t^{3\top}q_t+\tilde{\sigma}_t^{3\top}\tilde{q}_t)\mathrm{d}t \biggr]-\mathbb{E}\biggl[ \int_0^T\big\{ X_t^{0\top}Q_tX_t \big\}\mathrm{d}t \biggr],
		\end{equation*}
		which simplifies $\mathcal{J}^2$ to
		\begin{equation*}
			\mathcal{J}^{2,u}=\mathbb{E}\biggl[ \int_0^T\beta_t^{u\top}(b_t^{3\top}p_t^u+\sigma_t^{3\top}q_t^u+\tilde{\sigma}_t^{3\top}\tilde{q}_t^u+R_t\alpha_t^u)\mathrm{d}t \biggr].
		\end{equation*}
		
		The control profile $\alpha$ is a Nash equilibrium if and only if $\mathcal{J}^{2,u}=0$ for every $u$, yielding the equilibrium condition (\ref{Eq:21}).
	\end{proof}
	
	Substituting the consistency condition $\mathcal{G}=GX^*$ yields the following proposition.
	
	\begin{prp}[Consistency condition]
		If the graphon-aggregated FBSDE
		\begin{equation}\label{Eq:17}
			\begin{cases}
				\mathrm{d}X_t^u=(b_t^{0,u}+b_t^{1}X_t^u+b_t^2GX_t^u+b_t^{3}\alpha_t^u)\mathrm{d}t\\
				\qquad\qquad +(\sigma_t^{0,u}+\sigma_t^{1}X_t^{u}+\sigma_t^2GX_t^u+\sigma_t^{3}\alpha_t^u)\mathrm{d}W_t^u\\
				\qquad\qquad +(\tilde{\sigma}_t^{0,u}+\tilde{\sigma}_t^{1}X_t^u+\tilde{\sigma}_t^2GX_t^u+\tilde{\sigma}_t^{3}\alpha_t^u)\mathrm{d}\tilde{W}_t,\\
				\mathrm{d}p_t^u=-(b_t^{1\top}p_t^u+\sigma_t^{1\top}q_t^u+\tilde{\sigma}_t^{1\top}\tilde{q}_t^u+Q_tX_t^u)\mathrm{d}t+q_t^u\mathrm{d}W_t^u+\tilde{q}_t^u\mathrm{d}\tilde{W}_t,\\
				X_0^u=x_0^u,\quad p_T^u=G^1X_T^u,
			\end{cases}
		\end{equation}
		admits a unique solution $(X,p,q,\tilde{q})\in\mathcal{M}^2$, then Problem~\ref{Pbm:02} admits a Nash equilibrium
		\begin{equation}\label{Eq:22}
			\alpha_t^{*u}=-R_t^{-1}(b_t^{3\top}p_t^{*u}+\sigma_t^{3\top}q_t^{*u}+\tilde{\sigma}_t^{3\top}\tilde{q}_t^{*u}),\quad P\text{-}a.s..
		\end{equation}
	\end{prp}
	
	\begin{prp}
		Suppose that Assumption~\ref{Ass:12} holds and that there exists $\bar{b}^{(3)}\in L_{\tilde{\mathcal{F}}}^\infty(\mathbb{R}^{n\times n})$ such that, for $\lambda\in\{\lambda_{\inf},\lambda_{\sup}\}$,
		\begin{gather*}
			(b_t^2,\sigma_t^2,\tilde{\sigma}_t^2)=\bar{b}_t^{(3)}(b_t^{3\top},\sigma_t^{3\top},\tilde{\sigma}_t^{3\top}),\quad \hat{R}_t:=R_t^{-1}-\lambda^2 \bar{b}^{(3)}Q_t^{-1}\bar{b}_t^{(3)\top}>0,\quad \mathrm{d}t\times P\text{-}a.e..
		\end{gather*}
		Then Problem~\ref{Pbm:02} admits a unique Nash equilibrium $\alpha^*$, characterized by the unique solution to the Hamiltonian system (\ref{Eq:17}), (\ref{Eq:22}).
	\end{prp}
	
	\begin{proof}
		The coefficient matrix of the linear graphon-aggregated FBSDE is
		\begin{equation*}
			\mathcal{A}_t+\lambda\mathcal{B}_t=\begin{pmatrix}
				-Q_t & -b_t^{1\top} & -\sigma_t^{1\top} & -\tilde{\sigma}_t^{1\top} \\
				b_t^1+\lambda b_t^2 & -b_t^3R_t^{-1}b_t^{3\top} & -b_t^3R_t^{-1}\sigma_t^{3\top} & -b_t^3R_t^{-1}\tilde{\sigma}_t^{3\top} \\
				\sigma_t^1+\lambda \sigma_t^2 & -\sigma_t^3R_t^{-1}b_t^{3\top} & -\sigma_t^3R_t^{-1}\sigma_t^{3\top} & -\sigma_t^3R_t^{-1}\tilde{\sigma}_t^{3\top} \\
				\tilde{\sigma}_t^1+\lambda \tilde{\sigma}_t^2 & -\tilde{\sigma}_t^3R_t^{-1}b_t^{3\top} & -\tilde{\sigma}_t^3R_t^{-1}\sigma_t^{3\top} & -\tilde{\sigma}_t^3R_t^{-1}\tilde{\sigma}_t^{3\top}
			\end{pmatrix}.
		\end{equation*}
		Set
		\begin{gather*}
			(B,D,\tilde{D})=(b_t^{3\top},\sigma_t^{3\top},\tilde{\sigma}_t^{3\top}),\\
			(\bar{b}^{(1)},\bar{b}^{(2)},\bar{\sigma}^{(1)},\bar{\sigma}^{(2)},\bar{\tilde{\sigma}}^{(1)},\bar{\tilde{\sigma}}^{(2)})=(-b_t^{3}R_t^{-1},0,-\sigma_t^3R_t^{-1},0,-\tilde{\sigma}_t^3R_t^{-1},0).
		\end{gather*}
		There exists $K_M>0$ such that, for any $\theta=(x,p,q,\tilde{q})\in\mathbb{R}^{4n}$,
		\begin{equation*}\begin{aligned}
			&\theta^\top(\mathcal{A}_t+\lambda\mathcal{B}_t)\theta\\
			&= -(\|x\|_{Q_t}^2-\lambda x^\top \bar{b}^{(3)}(b_t^{3\top}p+\sigma_t^{3\top}q+\tilde{\sigma}_t^{3\top}\tilde{q})+\|b_t^{3\top}p+\sigma_t^{3\top}q+\tilde{\sigma}_t^{3\top}\tilde{q}\|_{R_t^{-1}}^2)\\
			&\le -\|b_t^{3\top}p+\sigma_t^{3\top}q+\tilde{\sigma}_t^{3\top}\tilde{q}\|_{\hat{R_t}}^2\le -K_M|b_t^{3\top}p+\sigma_t^{3\top}q+\tilde{\sigma}_t^{3\top}\tilde{q}|^2,\quad \mathrm{d}t\times P\text{-}a.e..
		\end{aligned}\end{equation*}
		Thus, Assumption~\ref{Ass:09}(5) holds. The existence and uniqueness of the Nash equilibrium then follow from Theorem~\ref{Thm:03}.
	\end{proof}
	
	We now examine the relationship with finite-player network games.
	
	\begin{pbm}\label{Pbm:04}
		Consider a noncooperative game with $N$ players whose states satisfy
		\begin{equation*}
			\begin{cases}
				\mathrm{d}X_t^{N,i}=(b_t^0+b_t^1X_t^{N,i}+b_t^2\upsilon_t^{X,N,i}+b_t^3\alpha_t^{N,i})\mathrm{d}t\\
				\qquad\qquad +(\sigma_t^0+\sigma_t^1X_t^{N,i}+\sigma_t^2\upsilon_t^{X,N,i}+\sigma_t^3\alpha_t^{N,i})\mathrm{d}W_t^{N,i}\\
				\qquad\qquad +(\tilde{\sigma}_t^0+\tilde{\sigma}_t^1X_t^{N,i}+\tilde{\sigma}_t^2\upsilon_t^{X,N,i}+\tilde{\sigma}_t^{3}\alpha_t^{N,i})\mathrm{d}\tilde{W}_t,\\
				X_0^{N,i}=x_0^{N,i},
			\end{cases}
		\end{equation*}
		where $g^{N,i,j}$ denotes the interaction weight between players $i$ and $j$, with $g^{N,i,j}=g^{N,j,i}$. The finite aggregation terms are defined by
		\begin{equation*}
			\upsilon_t^{X,N,i}:=\frac{1}{N}\sum_{j=1}^N g^{N,i,j}X_t^{N,j}.
		\end{equation*}
		As in Problem~\ref{Pbm:02}, define the centralized and decentralized strategy profile sets $\mathcal{U}_c,\mathcal{U}_d$. Over $\mathcal{U}_c$, each player minimizes its individual cost functional
		\begin{equation*}
			J^{N,i}(\alpha^{N,i};\alpha^{N,-i}):=\frac{1}{2}\mathbb{E}\biggl[ \int_0^T\big\{ \|X_t^{N,i}\|_{Q_t}^2+\|\alpha_t^{N,i}\|_{R_t}^2 \big\}\mathrm{d}t+\|X_T^{N,i}\|_{G^1}^2 \biggr].
		\end{equation*}
	\end{pbm}
	
	For any positive integer $N$ and $i=1,\cdots,N$, construct the following auxiliary problem.
	
	\begin{pbm}[Auxiliary problem $N,i$]
		Subject to the state equation
		\begin{equation*}
			\begin{cases}
				\mathrm{d}\check{X}_t^{N,i}=(b_t^0+b_t^1\check{X}_t^{N,i}+b_t^2\bar{\varTheta}_t^{*X,N,i}+b_t^3\alpha_t^{N,i})\mathrm{d}t\\
				\qquad\qquad +(\sigma_t^0+\sigma_t^1\check{X}_t^{N,i}+\sigma_t^2\bar{\varTheta}_t^{*X,N,i}+\sigma_t^3\alpha_t^{N,i})\mathrm{d}W_t^{N,i}\\
				\qquad\qquad +(\tilde{\sigma}_t^0+\tilde{\sigma}_t^1\check{X}_t^{N,i}+\tilde{\sigma}_t^2\bar{\varTheta}_t^{*X,N,i}+\tilde{\sigma}_t^3\alpha_t^{N,i})\mathrm{d}\tilde{W}_t,\\
				\check{X}_0^{N,i}=x_0^{N,i},
			\end{cases}
		\end{equation*}
		where $\varTheta^*$ is the solution to the limiting problem and
		\begin{equation*}
			\bar{\varTheta}_t^{*X,N,i}:=N\int_{I^{N,i}}GX_t^{*u}\lambda(\mathrm{d}u),
		\end{equation*}
		minimize, over the admissible control set $\mathcal{U}^{N,i}_d:=L_{\mathcal{F}^{N,i}}^2(0,T;\mathbb{R}^m)$, the cost functional
		\begin{equation*}
			\check{J}^{N,i}(\alpha^{N,i}):=\frac{1}{2}\mathbb{E}\biggl[ \int_0^T \big\{ \|\check{X}_t^{N,i}\|_{Q_t}^2+\|\alpha_t^{N,i}\|_{R_t}^2 \big\}\mathrm{d}t+\|\check{X}_T^{N,i}\|_{G^1}^2 \biggr].
		\end{equation*}
	\end{pbm}
	
	Using the same duality argument as for the limiting problem with fixed aggregation terms, we obtain the following optimal Hamiltonian system for the auxiliary problem:
	\begin{equation*}
		\begin{cases}
			\mathrm{d}\check{X}_t^{*N,i}=(b_t^0+b_t^1\check{X}_t^{*N,i}+b_t^2\bar{\varTheta}_t^{*X,N,i}+b_t^3\check{\alpha}_t^{*N,i})\mathrm{d}t\\
			\qquad\qquad +(\sigma_t^0+\sigma_t^1\check{X}_t^{*N,i}+\sigma_t^2\bar{\varTheta}_t^{*X,N,i}+\sigma_t^3\check{\alpha}_t^{*N,i})\mathrm{d}W_t^{N,i}\\
			\qquad\qquad +(\tilde{\sigma}_t^0+\tilde{\sigma}_t^1\check{X}_t^{*N,i}+\tilde{\sigma}_t^2\bar{\varTheta}_t^{*X,N,i}+\tilde{\sigma}_t^3\check{\alpha}_t^{*N,i})\mathrm{d}\tilde{W}_t,\\
			\mathrm{d}\check{Y}_t^{*N,i}=-(b_t^{1\top}\check{Y}_t^{*N,i}+\sigma_t^{1\top}\check{Z}_t^{*N,i}+\tilde{\sigma}_t^{1\top}\check{\tilde{Z}}_t^{*N,i}+Q_t\check{X}_t^{*N,i})\mathrm{d}t\\
			\qquad\qquad +\check{Z}_t^{*N,i}\mathrm{d}W_t^{N,i}+\check{\tilde{Z}}_t^{*N,i}\mathrm{d}\tilde{W}_t,\\
			\check{X}_0^{*N,i}=x_0^{N,i},\quad \check{Y}_T^{*N,i}=G^1\check{X}_T^{*N,i},\\
			\check{\alpha}_t^{*N,i}=-R_t^{-1}(b_t^{3\top}\check{Y}_t^{*N,i}+\sigma_t^{3\top}\check{Z}_t^{*N,i}+\tilde{\sigma}_t^{3\top}\check{\tilde{Z}}_t^{*N,i}).
		\end{cases}
	\end{equation*}
	We show below that $\check{\alpha}^{*N}=(\check{\alpha}^{*N,1},\cdots,\check{\alpha}^{*N,N})$ is a decentralized approximate Nash equilibrium.
	
	Consider the following centralized strategy profile for the finite network game in Problem~\ref{Pbm:04}:
	\begin{equation*}
		\hat{\alpha}_t^{N,i}=-R_t^{-1}(b_t^{3\top}\hat{Y}_t^{N,i}+\sigma_t^{3\top}\hat{Z}_t^{N,i,i}+\tilde{\sigma}_t^{3\top}\hat{\tilde{Z}}_t^{N,i}),
	\end{equation*}
	where
	\begin{equation}\label{Eq:42}
		\begin{cases}
			\mathrm{d}\hat{X}_t^{N,i}=(b_t^0+b_t^1\hat{X}_t^{N,i}+b_t^2\hat{\upsilon}_t^{X,N,i}+b_t^3\hat{\alpha}_t^{N,i})\mathrm{d}t\\
			\qquad\qquad +(\sigma_t^0+\sigma_t^1\hat{X}_t^{N,i}+\sigma_t^2\hat{\upsilon}_t^{X,N,i}+\sigma_t^3\hat{\alpha}_t^{N,i})\mathrm{d}W_t^{N,i}\\
			\qquad\qquad +(\tilde{\sigma}_t^0+\tilde{\sigma}_t^1\hat{X}_t^{N,i}+\tilde{\sigma}_t^2\hat{\upsilon}_t^{X,N,i}+\tilde{\sigma}_t^{3}\hat{\alpha}_t^{N,i})\mathrm{d}\tilde{W}_t,\\
			\mathrm{d}\hat{Y}_t^{N,i}=-(b_t^{1\top}\hat{Y}_t^{N,i}+\sigma_t^{1\top}\hat{Z}_t^{N,i,i}+\tilde{\sigma}_t^{1\top}\hat{\tilde{Z}}_t^{N,i}+Q_t\hat{X}_t^{N,i})\mathrm{d}t\\
			\qquad\qquad +\sum_{j=1}^N\hat{Z}_t^{N,i,j}\mathrm{d}W_t^{N,j}+\hat{\tilde{Z}}_t^{N,i}\mathrm{d}\tilde{W}_t,\\
			\hat{X}_0^{N,i}=x_0^{N,i},\quad \hat{Y}_T^{N,i}=G^1\hat{X}_T^{N,i}.
		\end{cases}
	\end{equation}
	Set $\hat{\varTheta}^{N,i}=(\hat{X}^{N,i},\hat{Y}^{N,i},\hat{Z}^{N,i,i},\hat{\tilde{Z}}^{N,i})$.
	
	\begin{prp}
		Suppose that the finite Hamiltonian system (\ref{Eq:42}) and the limiting Hamiltonian system (\ref{Eq:17}) satisfy Assumption~\ref{Ass:FBJOC}. Then there exists a constant $K$, independent of $N$, such that
		\begin{equation*}
			\max_{i=1,\cdots,N}\mathbb{E}\biggl[ \sup_{0\le t\le T}|\hat{\upsilon}_t^{X,N,i}-\bar{\varTheta}_t^{*X,N,i}|^2 \biggr]\le KK_N^2.
		\end{equation*}
	\end{prp}
	
	The stability estimate yields
	\begin{equation*}
		\max_{i=1,\cdots,N}\mathbb{E}\biggl[ \|\check{\varTheta}^{*N,i}-\hat{\varTheta}^{N,i}\|_{\mathcal{M}^2}^2+\int_0^T |\check{\alpha}_t^{*N,i}-\hat{\alpha}_t^{N,i}|^2\mathrm{d}t \biggr]\le KK_N^2.
	\end{equation*}
	Fix a positive integer $N$ and $i=1,\cdots,N$. For any $\beta^{N,i}\in L_{\mathcal{F}^N}^2(0,T;\mathbb{R}^m)$, the stability estimate gives
	\begin{equation*}
		\max_{i=1,\cdots,N}|J^{N,i}(\check{\alpha}^{N,i}+\beta^{N,i};\check{\alpha}^{N,-i})-J^{N,i}(\hat{\alpha}^{N,i}+\beta^{N,i};\hat{\alpha}^{N,-i})|\le KK_N.
	\end{equation*}
	
	Let $\varTheta^N$ denote the state of the finite-player problem in Problem~\ref{Pbm:04} when player $i$ uses the perturbed control $\hat{\alpha}^{N,i}+\beta^{N,i}$. We shall prove that
	\begin{multline*}
		J^{N,i}(\check{\alpha}^{N,i}+\beta^{N,i};\check{\alpha}^{N,-i})\ge J^{N,i}(\hat{\alpha}^{N,i}+\beta^{N,i};\hat{\alpha}^{N,-i})-O(K_N)\\
		\ge J^{N,i}(\hat{\alpha}^{N,i};\hat{\alpha}^{N,-i})-O(K_N)\ge J^{N,i}(\check{\alpha}^{N,i};\check{\alpha}^{N,-i})-O(K_N),
	\end{multline*}
	where $O(K_N)$ denotes an error of order $K_N$ or smaller.
	
	Since the control weight matrix $R$ is uniformly positive definite,
	\begin{equation*}
		J^{N,i}(\hat{\alpha}^{N,i}+\beta^{N,i};\hat{\alpha}^{N,-i})\ge K\mathbb{E}\biggl[ \int_{0}^T|\hat{\alpha}_t^{N,i}+\beta_t^{N,i}|^2\mathrm{d}t \biggr].
	\end{equation*}
	There exists $M_0>0$ such that it suffices to consider the bounded set defined by
	\begin{equation*}
		\mathbb{E}\biggl[ \int_0^T |\beta_t^{N,i}|^2\mathrm{d}t \biggr]\le M_0.
	\end{equation*}
	
	Estimates for the perturbed states and aggregation terms give
	\begin{gather*}
		\|\hat{\varTheta}^{N,i}-\varTheta^{N,i}\|_{\mathcal{M}^2}^2\le K_{n,T,L}\mathbb{E}\biggl[ \int_0^T |\beta_t^{N,i}|^2\mathrm{d}t \biggr]\le K_{n,T,L,M_0},\\
		\max_{j=1,\cdots,N,j\neq i}\|\hat{\varTheta}^{N,j}-\varTheta^{N,j}\|_{\mathcal{M}^2}^2\le \frac{K_{n,T,L}}{N}\mathbb{E}\biggl[ \int_0^T |\beta_t^{N,i}|^2\mathrm{d}t \biggr]\le K_{n,T,L,M_0}K_N^2,\\
		\max_{j=1,\cdots,N}\|\hat{\upsilon}^{X,N,j}-\upsilon^{X,N,j}\|_{\mathcal{M}^2}^2\le K_{n,T,L,M_0}K_N^2.
	\end{gather*}
	
	\begin{prp}
		For any positive integer $N$ and $i=1,\cdots,N$,
		\begin{gather*}
			|J^{N,i}(\hat{\alpha}^{N,i}+\beta^{N,i};\hat{\alpha}^{N,-i})-\check{J}^{N,i}(\hat{\alpha}^{N,i}+\beta^{N,i})|\le K_{n,T,L,M_0}K_N,\\
			|\check{J}^{N,i}(\check{\alpha}^{N,i})-J^{N,i}(\hat{\alpha}^{N,i};\hat{\alpha}^{N,-i})|\le K_{n,T,L,M_0}K_N.
		\end{gather*}
	\end{prp}
	
	\begin{proof}
		Under the strategy profile $(\hat{\alpha}^{N,i}+\beta^{N,i};\hat{\alpha}^{N,-i})$, the preceding estimates yield
		\begin{multline*}
			\max_{j=1,\cdots,N}\|\upsilon^{X,N,j}-\bar{\varTheta}^{*X,N,j}\|_{\mathcal{M}^2}^2\\
			\le \max_{j=1,\cdots,N}\big\{ \|\upsilon^{X,N,j}-\hat{\upsilon}^{X,N,j}\|_{\mathcal{M}^2}^2+\|\hat{\upsilon}^{X,N,j}-\bar{\varTheta}^{*X,N,j}\|_{\mathcal{M}^2}^2 \big\}\le K_{n,T,L,M_0}K_N^2.
		\end{multline*}
		By the classical FBSDE estimate,
		\begin{equation*}
			\|(X^{N,i},Y^{N,i},Z^{N,i,i},\tilde{Z}^{N,i})-\check{\varTheta}^{N,i}\|_{\mathcal{M}^2}^2\le K_{n,T,L,M_0}K_N^2,
		\end{equation*}
		and the quadratic structure of the cost functional gives
		\begin{equation*}
			|J^{N,i}(\hat{\alpha}^{N,i}+\beta^{N,i};\hat{\alpha}^{N,-i})-\check{J}^{N,i}(\hat{\alpha}^{N,i}+\beta^{N,i})|\le K_{n,T,L,M_0}K_N.
		\end{equation*}
		
		The second estimate follows similarly from
		\begin{equation*}
			\max_{j=1,\cdots,N}\|\hat{\upsilon}^{X,N,j}-\bar{\varTheta}^{*X,N,j}\|_{\mathcal{M}^2}^2\le K_{n,T,L,M_0}K_N^2.\qedhere
		\end{equation*}
	\end{proof}
	
	For any $\beta\in L_{\mathcal{F}^N}^2(0,T;\mathbb{R}^m)$, we have
	\begin{equation*}\begin{aligned}
		&J^{N,i}(\check{\alpha}^{N,i}+\beta^{N,i};\check{\alpha}^{N,-i})\ge J^{N,i}(\hat{\alpha}^{N,i}+\beta^{N,i};\hat{\alpha}^{N,-i})-O(K_N)\\
		&\ge \check{J}^{N,i}(\hat{\alpha}^{N,i}+\beta^{N,i})-O(K_N)\ge \check{J}^{N,i}(\check{\alpha}^{N,i})-O(K_N)\\
		&\ge J^{N,i}(\hat{\alpha}^{N,i};\hat{\alpha}^{N,-i})-O(K_N)\ge J^{N,i}(\check{\alpha}^{N,i};\check{\alpha}^{N,-i})-O(K_N),
	\end{aligned}\end{equation*}
	which shows that the constructed profile $\check{\alpha}^N$ is a decentralized approximate Nash equilibrium.
	
	\section{Conclusions}
	\label{Sec:06}
	
	This paper studies graphon-aggregated FBSDEs with general random coefficients, common noise, and initial-terminal coupling. Based on the continuation method, we formulate the corresponding classical monotonicity conditions and nonlinear domination-monotonicity conditions, and establish the existence and uniqueness of solutions, together with $L^2$ estimates, within this framework. In the linear case, we use the spectral decomposition of the graphon operator to derive sufficient criteria for the monotonicity conditions that can be verified directly in terms of the graphon eigenvalues and coefficient matrices.
	
	Under monotonicity conditions, we establish propagation of chaos from finite $N$-player forward-backward systems to their graphon limits. We derive estimates for the rates at which the aggregation terms of the finite systems converge to those of the limiting systems, thereby connecting the finite systems with their graphon limits.
	
	As applications of the equation theory, we consider general LQ-GMFC and LQ-GMFG problems with common noise. Using a duality method, we establish the existence and uniqueness of optimal controls and Nash equilibria and derive their explicit representations. We also construct decentralized approximately optimal controls and approximate Nash equilibria for finite network games. The results encompass most existing results in this setting.

\end{document}